\documentclass[10pt]{article}

\usepackage{enumitem}
\usepackage{amsthm,amsfonts}
\usepackage{amsmath,amssymb,wasysym}
\usepackage{graphicx}
\usepackage{wrapfig}
\usepackage{comment}
\usepackage{caption}
\usepackage{subcaption}
\usepackage{tikz}
\usepackage{breqn}
\usepackage{booktabs}
\usepackage{authblk}
\usepackage{layout}
\usepackage[makeroom]{cancel}

\usepackage{pgfplots}
\pgfplotsset{compat=1.18}

\usepackage[%
  colorlinks=true,%
	linkcolor	=blue,%
	citecolor =blue,%
  urlcolor=blue%
]{hyperref}

\newcommand{\ControlC}{\textsf{\textup{\textbf{c}}}}
\newcommand{\ControlS}{\textsf{\textup{\textbf{s}}}}

\usepackage{hypcap}%importante
\usepackage{float}% Antes nofloat importante

\usepackage[left=2.8cm,right=2.8cm, top=3.1cm, bottom=2.8cm]{geometry}
\newtheorem{theo}{Theorem}[section]
\newtheorem{lemm}[theo]{Lemma}

\newtheorem{prop}[theo]{Proposition}

\newtheorem{defi}[theo]{Definition}
\newtheorem{remark}[theo]{Remark}
\usepackage{stackengine}%para hacer inmersión compacta
\newcommand{\R}{\hbox{\rm I \kern -5pt R}}     % simbolo de Reales
\newcommand{\p} {\hbox{\rm I \kern -5pt P}}
\numberwithin{equation}{section}
\definecolor{ao(english)}{rgb}{0.0, 0.5, 0.0}
\definecolor{aqua}{rgb}{0.0, 1.0, 1.0}
\definecolor{bazaar}{rgb}{0.6, 0.47, 0.48}
\definecolor{britishracinggreen}{rgb}{0.0, 0.26, 0.15}

\usepackage[normalem]{ulem}
\newcommand{\POS}[1]{{{[{\color{black}#1}]^{+}_{\varepsilon}}}} % regularizacion C^1 de la parte positiva agregada

\usepackage{placeins}                                   % \FloatBarrier antes de la bibliografia
\newcommand{\mapa}[1]{\includegraphics[width=3.45cm]{figuras/mapas/#1.png}}       % panel de un mapa (figuras/mapas)
\newcommand{\barra}[1]{\includegraphics{figuras/barras/#1.pdf}}                   % barra de colores del mismo alto que el panel
\newcommand{\etiq}[1]{\raisebox{2.07cm}{\rotatebox[origin=c]{90}{\footnotesize #1}}}   % etiqueta de fila (cerebro completo)
\newcommand{\etiqz}[1]{\raisebox{1.6cm}{\rotatebox[origin=c]{90}{\footnotesize #1}}}   % etiqueta de fila (panel ampliado)
\tikzset{
  curvaSC/.style={color={rgb,255:red,0;green,0;blue,255}, dash pattern=on 4pt off 1.5pt on 1pt off 1.5pt, line width=1.1pt},
  curvaAltoL1/.style={color={rgb,255:red,255;green,0;blue,0}, solid, line width=1pt},            % c_max = 0.09, l_j = 1
  curvaAltoL0/.style={color={rgb,255:red,255;green,0;blue,0}, dashed, line width=1pt},           % c_max = 0.09, l_j = 0
  curvaBajoL1/.style={color={rgb,255:red,240;green,135;blue,0}, solid, line width=1pt,           % c_max = 0.03, l_j = 1
    mark=*, mark size=1.25pt, mark repeat=50, mark phase=13, mark options={solid, fill=white, line width=0.7pt}},
  curvaBajoL0/.style={color={rgb,255:red,240;green,135;blue,0}, dashed, line width=1pt,          % c_max = 0.03, l_j = 0
    mark=*, mark size=1.25pt, mark repeat=50, mark phase=38, mark options={solid, fill=white, line width=0.7pt}},
  curvaI0/.style={color={rgb,255:red,255;green,0;blue,0}, solid, line width=1pt},
  curvaI1/.style={color={rgb,255:red,0;green,0;blue,255}, dashed, line width=1pt},
  curvaI2/.style={color={rgb,255:red,0;green,150;blue,70}, densely dashdotted, line width=1pt},
  curvaI3/.style={color={rgb,255:red,214;green,0;blue,252}, densely dotted, line width=1.1pt},
  curvaRef/.style={color=gray!70, dashed, line width=0.8pt},
}
\pgfplotsset{
  simu/.style={width=0.98\linewidth, height=0.6\linewidth, xmin=0, xmax=2, xlabel={Time},
    grid=both, grid style={gray!30}, legend cell align=left,
    legend style={font=\scriptsize, fill=white, fill opacity=0.92, text opacity=1, draw=gray!45, rounded corners=2pt, inner xsep=3pt, inner ysep=1.5pt},
    tick label style={font=\scriptsize}, label style={font=\footnotesize},
    scaled y ticks=false, yticklabel style={/pgf/number format/fixed, /pgf/number format/precision=3}},
  simuiter/.style={simu, xlabel={Iteration $k$}},
}

\title{Discretize-then-optimize approach of a glioblastoma model with tumortaxis}
 
\author[a]{Juan J. Forero-Hern\'andez\thanks{E-mail: \href{mailto:juan2258036@correo.uis.edu.co}{ juan2258036@correo.uis.edu.co}}}
\author[b]{Francisco Guill\'en-Gonz\'alez\thanks{E-mail: \href{mailto:guillen@us.es}{guillen@us.es}}}
\author[a]{\'Elder J. Villamizar-Roa\thanks{E-mail (Corresponding author) \href{mailto:jvillami@uis.edu.co}{jvillami@uis.edu.co}}}

\affil[a]{Universidad Industrial de Santander, Escuela de Matem\'{a}ticas,  Carrera 29 Calle 9, A.A. 678, CP 680002, Bucaramanga, Colombia.}
\affil[b]{Universidad de Sevilla, Dpto. Ecuaciones Diferenciales y Análisis Numérico and IMUS, Facultad de Matemáticas, C. Tarfia, s/n, 41012, Sevilla, España.}

\date{}

\begin{document}
\maketitle

%%%%%%%%%%%%%%%%%%%%%%%%%%%%%%%%%%%%%%%%%%%%%%%%%%%%%%%%%%%%%
%%%%%%%%%%%%%%%%%%%%%%%%%%%%%%%%%%%%%%%%%%%%%%%%%%%%%%%%%%%%%
% RESUMEN
%%%%%%%%%%%%%%%%%%%%%%%%%%%%%%%%%%%%%%%%%%%%%%%%%%%%%%%%%%%%%
%%%%%%%%%%%%%%%%%%%%%%%%%%%%%%%%%%%%%%%%%%%%%%%%%%%%%%%%%%%%%

\begin{abstract}
Based on the chemotaxis mechanism, we propose and analyze an optimal control problem to model the glioblastoma growth in a two-dimensional bounded domain. The model considers a strong interaction between tumor cells and oxygen, where the cell gradient attracts oxygen (tumortaxis). The controls operate following two alternatives: chemotherapy or control of tumortaxis. The model accounts for the random diffusion of tumor cells and oxygen, alongside reaction terms describing their interaction. We establish a rigorous mathematical framework to prove the existence and uniqueness of global strong-weak solutions, and subsequently address an optimal control problem featuring a cost functional that penalizes the tumor density, the deviation of the oxygen concentration from a desired level, and the amount of the therapies. We prove the existence of a global optimal solution and derive the first-order  necessary optimality conditions for local optimal controls. Moreover, we approximate the optimal control problem by following a discretize-then-optimize approach. We discretize the state system and the cost functional. Next, we obtain the sensitivity and adjoint systems of the resulting finite-dimensional problem, in order to derive the necessary conditions for first-order optimality of the discrete problem. Finally, we present some numerical experiments to demonstrate the effectiveness of the proposed scheme.
\vspace{0.3cm}

\vspace{0.3cm}

\end{abstract}

%%%%%%%%%%%%%%%%%%%%%%%%%%%%%%%%%%%%%%%%%%%%%%%%%%%%%%%%%%%%%
%%%%%%%%%%%%%%%%% %%%%%%%%%%%%%%%%%%%%%%%%%%%%%%%%%%%%%%%%%%%%
% CAPÍTULO 1: INTRODUCCIÓN
%%%%%%%%%%%%%%%%%%%%%%%%%%%%%%%%%%%%%%%%%%%%%%%%%%%%%%%%%%%%%
%%%%%%%%%%%%%%%%%%%%%%%%%%%%%%%%%%%%%%%%%%%%%%%%%%%%%%%%%%%%%
\section{Introduction}
In this paper, we propose and analyze a differential model describing the growth and control of brain tumors. The dynamics involve two main variables, namely, oxygen and tumor cells, interacting via a chemoattraction mechanism (tumortaxis), where oxygen moves in response to the cell gradient. Additionally, logistic, production, and consumption terms complement the interaction between the variables. In order to establish the mathematical formulation, let $\Omega \subset \mathbb{R}^2$ be a bounded domain with sufficiently smooth boundary, $0<T<\infty$ and set $Q:=\Omega\times (0,T)$ and $\Sigma := \partial\Omega \times (0,T)$. The state control system is given by the following coupled nonlinear parabolic system:
\begin{equation}
	\begin{cases}
		\partial_t u= \overbrace{D_u\Delta u}^{\mbox{\tiny{Random Diffusion}}}+ \overbrace{\rho(\sigma)u(\alpha-u)}^{\mbox{\tiny{Logistic Growth}}} - \overbrace{ \ControlC u \mu(\sigma)}^{\mbox{\tiny{Chemotherapy}}},& \text{in } Q,\\
		\partial_t \sigma= \overbrace{D_\sigma \Delta \sigma}^{\mbox{\tiny{Random Diffusion}}}+\overbrace{P_{er}S_{v}(\beta-\sigma)}^{\mbox{\tiny{Reaction-Production}}}-\overbrace{{\frac{A_{ox}u\sigma}{k_{ox}+\sigma}}}^{\mbox{\tiny{Consumption}}} - \overbrace{\chi \nabla \cdot \left((1-\ControlS) \sigma \nabla u\right)}^{\mbox{\tiny{Tumortaxis}}},& \text{in }Q, \\
        \partial_{\mathbf{n}}u=\partial_{\mathbf{n}}\sigma = 0, & \text{on }\Sigma, \\
        u(0)= u_0, \sigma(0)= \sigma_0, & \text{in }\Omega,
	\end{cases}
\label{eq:SistemaControlado}
\end{equation}
where $u(x,t)$ and $\sigma(x,t)$ are the unknowns denoting the tumor cell density and the oxygen concentration, respectively. The positive coefficients $D_u$ and $D_\sigma$ are the corresponding diffusion rates, and $\alpha$ is the carrying capacity of the tissue. The function $\rho(\sigma)$ modulates the proliferation rate according to the local oxygen level. The term $P_{er}S_v(\beta - \sigma)$ describes oxygen exchange with the vasculature, where $P_{er}$
is the vascular permeability rate —denoting the amount of oxygen that passes through the blood vessel walls— and $S_v$ is the vascular density, assumed to be constant. Additionally, the oxygen supply from the vasculature is modeled by a constant source term $\beta.$ Furthermore, a saturated oxygen consumption rate by the cells is assumed in the form  $\frac{A_{ox}u\sigma}{k_{ox}+\sigma},$
following Michaelis-Menten kinetics with parameters $A_{ox}$ and $k_{ox}.$ Finally, the tumortaxis term $-\chi \nabla \cdot ((1-\ControlS)\sigma\nabla u)$ in the oxygen equation describes directed transport along gradients of tumor cell density, where $\chi>0$ is the sensitivity parameter of the chemoattraction mechanism. System \eqref{eq:SistemaControlado} contains two distributed controls, namely, $\ControlS$ and $\ControlC.$ The control $\ControlS$ represents a therapy that reduces the tumortaxis mechanism, while the control $\ControlC$ represents chemotherapy and acts directly on the tumor population through the non-positive term $-\ControlC u \mu(\sigma)$. The non-negative function $\mu$ modulates the drug effect based on oxygen availability. \\

In recent years, several authors have proposed modified versions of the Keller–Segel model to capture the infiltrative behavior of glioblastoma and its interaction with the brain microenvironment (see, e.g., \cite{Leo,Leo2}. Concurrently, optimal control theory for Keller–Segel-type systems has attracted growing interest \cite{PerusatoKS,GuillenMalleaVillamizar,GuillenVianna}. These control problems seek to design optimal therapeutic strategies—such as targeted drug administration in tumor models—subject to constraints governed by partial differential equations (see \cite{ForeroOxytaxis}). In this work, we focus on optimizing two therapies: chemotherapy, which directly reduces the tumor, and a therapy that reduces the tumortaxis effect.\\

To formulate the optimal control problem, let $k_i(x,t) \in L^\infty(Q)$, $i=1,2,3,4$, and $l_j(x) \in L^\infty(\Omega)$, $j=1,2$, be non-negative weighting functions. We consider
\[
\begin{split}
J([u(\ControlC, \ControlS), \sigma(\ControlC, \ControlS), \ControlC, \ControlS]) = & \int_Q \left[\frac{k_1}{2}u^2 + \frac{k_2}{2}(\sigma-\sigma_Q)^2 + k_3 \ControlC + k_4 \ControlS\right](x,t) dxdt \\ 
&\quad +\int_\Omega \left[\frac{l_1(x)}{2}(u(x,T))^2 + \frac{l_2(x)}{2}(\sigma(x,T)-\sigma_\Omega(x))^2\right]dx,
\end{split}
\]
where $\sigma_Q \in L^2(Q)$ and $\sigma_\Omega \in L^2(\Omega)$ are desired oxygen functions, with $\sigma_Q, \sigma_\Omega \, \geq\, 0$. The admissible control set is
\[
\mathcal{U}_{ad} = \left\{[\ControlC,\ControlS] \in [L^\infty(Q)]^2 : 0 \leq \ControlC, \ControlS \leq 1 \text{ a.e. in }Q, \quad \int_Q \ControlC(x,t)\,dx\,dt \leq c_{max}\right\},
\]
where $0 \leq c_{max} < T|\Omega|$. We define the admissible state and control set
\[
\mathcal{P}_{ad} = \{[u,\sigma,\ControlC, \ControlS]:[u,\sigma] \text{ is the strong-weak solution of \eqref{eq:SistemaControlado} associated with }[\ControlC, \ControlS]\in \mathcal{U}_{ad}\}.
\]
Here, the sense of {\it strong-weak solution} in the admissible set $\mathcal{P}_{ad}$ will be  specified in Definition \ref{defSolFuerte} below.  Then, the optimal control problem is formulated as follows: Find $[u^*, \sigma^*, \ControlC^*, \ControlS^*] \in \mathcal{P}_{ad}$ such that
\begin{equation}\label{eq:OCP}
J([u^*, \sigma^*, \ControlC^*, \ControlS^*]) \leq J([u,\sigma,\ControlC, \ControlS]) \quad \text{for every }[u,\sigma,\ControlC, \ControlS] \in \mathcal{P}_{ad}.
\end{equation}
Biomedically, the primary objective is to restrict tumor invasion into healthy tissues, including chemotherapy and anti-angiogenic agents. Given that these interventions induce severe side effects—such as fatigue, nausea, alopecia, among others \cite{Joshi2009}—it is natural to formulate an optimal control framework. This approach seeks to minimize tumor growth and regulate oxygen levels toward a desired state, while minimizing total drug administration to reduce adverse effects. The first term of the cost functional $J$ aims to penalize and reduce the tumor cell density throughout the treatment period. The second term penalizes the deviation of the oxygen concentration $\sigma$ from a desired physiological profile $\sigma_Q,$ thereby preventing hypoxic conditions, which reduce the efficacy of the chemotherapy. The third and fourth terms quantify the dosage of the controls $\ControlC$ and $\ControlS$, respectively, striving to minimize side effects without compromising overall treatment effectiveness. Finally, the terminal terms evaluate the outcome at the final time $T$, penalizing both the end-time tumor burden and the oxygen deviation from $\sigma_\Omega.$ Although the controls are defined on the spatial domain, their efficacy is inherently localized: chemotherapy acts most effectively in well-oxygenated regions, whereas anti-angiogenic therapy is most potent in areas with higher tumor density.\\

The remainder of this paper is organized as follows: In Section \ref{sec2}, we present the main results related to the the existence, uniqueness and stability of a strong-weak solution of system (\ref{eq:SistemaControlado}). It also addresses the existence of optimal controls and the first-order necessary optimality conditions, the latter obtained by analyzing the differentiability of the control-to-state operator and solving the adjoint problem. In Section \ref{sec3}, we derive a fully discrete approximation of the optimal control problem introduced above. First, we discretize the state system and the cost functional. Then, we obtain the sensitivity and adjoint systems from the resulting finite-dimensional problem.  In Section \ref{sec4}, we present a numerical scheme to solve the proposed optimal control problem, including the projected gradient method with the Armijo rule. We also present several numerical results to illustrate the well behavior of the proposed algorithm.

\section{Main results for the continuous problem}\label{sec2}
In this section we present the main results for the continuous problem. First, we introduce the main notation and some preliminaries that will be employed in this paper. We denote by $W^{m,p}(\Omega)$ and $L^p(\Omega)$, $1\leq p\leq\infty$, the Sobolev and Lebesgue spaces with norms $\|\cdot\|_{W^{m,p}}$ and $\|\cdot\|_{L^p}$, respectively. In particular, we denote by $H^k(\Omega):=W^{k,2}(\Omega)$ the usual Hilbert--Sobolev space, and by $(H^1(\Omega))'$ the topological dual of $H^1(\Omega)$. On $L^2(\Omega)$, we denote by $(\cdot,\cdot)$ its inner product. We denote by $L^p(X)=L^p(0,T;X)$ the space of Bochner integrable functions defined on the interval $[0,T]$ with values in a Banach space $X$, endowed with the usual norm $\|\cdot\|_{L^p(X)}$; in particular, we denote by $L^p(Q):=L^p(0,T;L^p(\Omega))$, $Q\equiv\Omega\times(0,T)$. In general, for a Banach space $X$, we will denote the duality product by $\langle\cdot,\cdot\rangle$. Also, we consider the Banach space $C(X)=C([0,T];X)$ of continuous functions from $[0,T]$ into $X$, with norm $\|\cdot\|_{C(X)}$. In addition, frequently we will use the following Banach spaces:
\[
W_2 := \{s\in C(L^2) \cap L^2(H^1) : \partial_ts \in L^2((H^{1})')\},
\]
and
\[
X_p := \{s \in C(W^{2-2/p,p})\cap L^p(W^{2,p}):\partial_t s \in L^p(Q)\}, \quad p>1.
\]
Hereafter, we consider the space $L^{p+}(\Omega)$ for $p\in[1,\infty)$ that means $L^{p+\varepsilon}(\Omega)$ with $\varepsilon$ fixed small enough. Similarly, we use the space $L^{p-}(\Omega)$ for $p\in(1,\infty]$ that means $L^{p-\varepsilon}(\Omega)$ with $\varepsilon$ fixed small enough. In particular, $L^{\infty-}(\Omega)$ means $L^q(\Omega)$ with $q<+\infty$ fixed large enough. The same notation is used for the spaces defined on $Q$.
% ===================================================
% ============ DEFINICIÓN DE SOLUCIÓN ===============
% ===================================================
\begin{defi}\label{defSolFuerte}
    Consider $[\ControlC, \ControlS] \in [L^\infty(Q)]^2$ with $0\leq \ControlC$ and $0\leq \ControlS\leq 1$ a.e. in $Q$, $u_0 \in H^1 (\Omega)\cap L^\infty(\Omega)$, $\sigma_0 \in L^2(\Omega)$ with $u_0 \geq 0$ and $\sigma_0 \geq 0$ a.e. in $\Omega$. A pair $[u,\sigma]$ is called a strong-weak solution of problem \eqref{eq:SistemaControlado} in $[0,T]$ if
    \[
    u\in X_2, \qquad \sigma \in W_2, \qquad u\geq 0, \quad \sigma\geq 0\quad \text{a.e in }Q,
    \]
    the equation \eqref{eq:SistemaControlado}$_1$ is satisfied a.e. in $Q$ and the boundary condition for $u$ in the sense of traces, equation \eqref{eq:SistemaControlado}$_2$ and the boundary condition for $\sigma$ are satisfied in the variational sense, and the initial conditions \eqref{eq:SistemaControlado}$_4$ in the sense of $H^1(\Omega)$ and $L^2(\Omega)$, respectively.
\end{defi}

In this paper, we assume that the coefficient functions $\rho, \mu : [0,\infty) \to [0,\infty)$ are globally Lipschitz continuous functions satisfying the following square-root growth condition: there exist constants $r_0, C_\rho, C_\mu>0$ such that
\begin{equation}\label{eq:crecimiento}
\rho(r) \leq C_\rho \sqrt{r}, \qquad \mu(r) \leq C_\mu\sqrt{r} \qquad \text{for all } r \geq r_0.
\end{equation}
For the differentiability and adjoint analysis, we additionally assume that  $\rho, \mu$ are functions of class $C^2([0,+\infty))$, with bounded first and second derivatives. 

\subsection{Well-posedness}
 Our main result of existence and uniqueness of solutions of \eqref{eq:SistemaControlado}, for fixed bounded controls $[\ControlC,\ControlS]\in[L^\infty(Q)]^2$, is given by the following theorem.

\begin{theo}\label{teo:existencia}
    Let $u_0 \in H^1(\Omega)\cap L^\infty(\Omega)$ and $\sigma_0 \in L^2(\Omega)$ satisfy $u_0 \geq 0$ and $\sigma_0 \geq 0$ a.e. in $\Omega$. Let $[\ControlC, \ControlS] \in [L^\infty(Q)]^2$ satisfy $\ControlC \geq 0$ and $0\leq \ControlS \leq 1$ a.e. in $Q$. If $\rho$ and $\mu$ are non-negative, globally Lipschitz continuous, and satisfy the growth condition \eqref{eq:crecimiento}, then there exists a unique strong-weak solution $[u,\sigma]$ of the system \eqref{eq:SistemaControlado} in the sense of Definition \ref{defSolFuerte}. Moreover,
    \[
    0\leq u \leq M_u \qquad \sigma \geq 0 \qquad \text{a.e. in }Q,
    \]
    where $M_u:=\max\{\alpha,\|u_0\|_{L^\infty(\Omega)}\}$.
\end{theo}

% ==================================
% Estabilidad
% ==================================

We also present a stability result for the solutions with respect to the initial data and the controls, which will be relevant to get the differentiability of the control-to-state mapping.

\begin{theo}\label{teo:estabilidad}
    Let $[u_i,\sigma_i]$, $i=1,2$, be two solutions of \eqref{eq:SistemaControlado} corresponding to controls $[\ControlC_i,\ControlS_i]\in[L^\infty(Q)]^2$, with $\ControlC_i\geq0$ and $0\leq\ControlS_i\leq1$ a.e. in $Q$ and initial data $u_{0,i}\in H^1(\Omega)\cap L^\infty(\Omega)$, $\sigma_{0,i}\in L^2(\Omega)$, $u_{0,i}\geq0$, $\sigma_{0,i}\geq0$ a.e. in $\Omega$. Suppose that $\rho$ and $\mu$ are non-negative, globally Lipschitz continuous, and satisfy \eqref{eq:crecimiento}. Then the following estimate holds
    \[
    \|u_1-u_2\|_{X_2} + \|\sigma_1-\sigma_2\|_{W_{2}} \leq C(\|u_{0,1}-u_{0,2}\|_{H^1(\Omega)}+\|\sigma_{0,1}-\sigma_{0,2}\|_{L^2(\Omega)} + \|\ControlC_1 - \ControlC_2\|_{L^4(Q)} + \|\ControlS_1 - \ControlS_2\|_{L^{\infty}(Q)}),
    \]
    where $C>0$ is a constant depending on the norms of $u_1,u_2$ in $X_2$, $\sigma_1,\sigma_2$ in $W_2$, $u_{0,1},u_{0,2}$ in $L^\infty(\Omega)$, and $\ControlC_i,\ControlS_i$ in $L^\infty(Q)$, $i=1,2$.
\end{theo}

\subsection{Results for the optimal control problem}

Now we stablish the main results of the optimal control problem related to the state system \eqref{eq:SistemaControlado}. We first prove the existence of global optimal solution.

\begin{theo}\label{theo:continuous-optimal-existence}
    Under the hypotheses of Theorem \ref{teo:existencia}, there is at least one global optimal solution $[u^*, \sigma^*, \ControlC^*, \ControlS^*] \in \mathcal{P}_{ad}$ of problem \eqref{eq:OCP}.
\end{theo}

In order to obtain the first-order necessary optimality conditions, we introduce the control-to-state mapping
\[
G : \mathcal{U}_{ad} \subset [L^\infty (Q)]^2 \to X_2 \times W_{2},
\]
defined by $G([\ControlC, \ControlS]) = [u(\ControlC,\ControlS), \sigma(\ControlC, \ControlS)]$, where $[u(\ControlC,\ControlS), \sigma(\ControlC, \ControlS)]$ is the (unique) solution of the controlled system \eqref{eq:SistemaControlado} corresponding to the controls $[\ControlC, \ControlS]\in \mathcal{U}_{ad}$. From Theorem \ref{teo:existencia} it follows that the mapping $G$ is well-defined. Moreover, from Theorem \ref{teo:estabilidad}, since the initial data are fixed, $G$ is Lipschitz continuous from $\mathcal U_{ad}$, endowed with the norm of $L^4(Q)\times L^\infty(Q)$, into $X_2\times W_2$. The next theorem provides the directional derivative of the control-to-state mapping $G$ at any point $[\ControlC^*, \ControlS^*]\in \mathcal{U}_{ad}$ along any feasible direction towards the convex $[\bar \ControlC-\ControlC^*, \bar \ControlS -\ControlS^*]$, with $[\overline\ControlC, \overline\ControlS]\in \mathcal{U}_{ad}$. This directional derivative is identified with the sensitivity variables $[w,z]$, the solution of the following problem
\begin{equation}\label{eq:sensitivity}
    \begin{cases}
        \partial_t w - D_u \Delta w = \rho(\sigma^*)(\alpha-2u^*)w + \rho'(\sigma^*)u^*(\alpha - u^*)z - \ControlC^*\mu(\sigma^*) w - \ControlC^* u^* \mu'(\sigma^*)z \\ \hspace{3cm} - (\bar \ControlC -\ControlC^*)u^*\mu (\sigma^*), & \text{in } Q, \\
        \partial_tz - D_\sigma \Delta z + P_{er}S_v z + \frac{A_{ox}\sigma^*}{k_{ox}+\sigma^*} w + \frac{A_{ox}k_{ox}u^*}{(k_{ox}+\sigma^*)^2}z + \chi\nabla \cdot ((1-\ControlS^*)(z\nabla u^* + \sigma^*\nabla w)) \\ \hspace{3cm}= \chi \nabla \cdot ((\bar\ControlS-\ControlS^*) \sigma^* \nabla u^*), & \text{in }Q, \\
        \partial_{\mathbf{n}} w = \partial_{\mathbf{n}}z = 0, & \text{on }\Sigma,\\
        w(0) = z(0) = 0, & \text{in }\Omega.
    \end{cases}
\end{equation}

\begin{theo}\label{theo:directional-differentiability}
    Assume, in addition to the hypotheses of Theorem \ref{teo:existencia}, that $\rho, \mu \in C^2([0,\infty))$ and that their first and second derivatives are bounded. For $0 < \varepsilon \leq 1$, define
    \[
    [\ControlC^\varepsilon, \ControlS^\varepsilon] := [\ControlC^*, \ControlS^*]+\varepsilon[\bar \ControlC-\ControlC^*, \bar \ControlS- \ControlS^*] \in \mathcal{U}_{ad},
    \]
    and let $[u^\varepsilon, \sigma^\varepsilon] = G(\ControlC^\varepsilon, \ControlS^\varepsilon)$. Then, the following limits hold
    \[
    \frac{u^\varepsilon-u^*}{\varepsilon} \longrightarrow w \text{ in }X_2, \qquad \frac{\sigma^\varepsilon - \sigma^*}{\varepsilon} \longrightarrow z \text{ in }W_2
    \]
    as $\varepsilon \to 0^+$, where $[w,z]\in X_2\times W_2$ is the unique strong-weak solution of \eqref{eq:sensitivity}. Hence, $G$ is directionally differentiable along every feasible direction, and $G'(\ControlC^*, \ControlS^*)[\bar \ControlC-\ControlC^*, \bar\ControlS-\ControlS^*] = [w,z]$.
\end{theo}

Now we introduce the adjoint system associated to the sensitivity one, which allows us to express the derivative of the reduced cost functional $\mathcal J:\mathcal U_{ad}\to\mathbb R$, defined by $\mathcal J(\ControlC,\ControlS):=J([u(\ControlC,\ControlS),\sigma(\ControlC,\ControlS),\ControlC,\ControlS])$, where $[u(\ControlC,\ControlS),\sigma(\ControlC,\ControlS)]=G([\ControlC,\ControlS])$. Let $[u^*,\sigma^*]$ be the solution of system \eqref{eq:SistemaControlado} associated with a local optimal control $[\ControlC^*,\ControlS^*]\in\mathcal U_{ad}$. Then the adjoint variables $[p_1,p_2]$ satisfy the following system
\begin{equation}\label{eq:adjunto}
\begin{cases}
    -\partial_t p_1 - D_u \Delta p_1 - \rho(\sigma^*)(\alpha-2u^*)p_1 + \ControlC^*\mu(\sigma^*)p_1 + \frac{A_{ox}\sigma^*}{k_{ox}+\sigma^*}p_2 + \chi\nabla \cdot((1-\ControlS^*)\sigma^* \nabla p_2) = k_1u^*, & \text{in }Q,\\
    -\partial_t p_2 - D_\sigma \Delta p_2 - \rho'(\sigma^*)u^*(\alpha-u^*)p_1 + \ControlC^* u^* \mu'(\sigma^*)p_1 + \left(P_{er}S_v + \frac{A_{ox}k_{ox}u^*}{(k_{ox}+\sigma^*)^2}\right)p_2 \\ \hspace{3cm}- \chi(1-\ControlS^*)\nabla u^* \cdot \nabla p_2= k_2(\sigma^*-\sigma_Q), & \text{in }Q,\\
    \partial_{\mathbf{n}}p_1 = \partial_{\mathbf{n}}p_2 = 0, & \text{on }\Sigma,\\
    p_1(x,T) = l_1(x)u^*(x,T), & \text{in }\Omega,\\
    p_2(x,T) = l_2(x)(\sigma^*(x,T) - \sigma_\Omega(x)), & \text{in }\Omega.
\end{cases}
\end{equation}
where $k_i$ ($i=1,2$) and $l_j$ ($j=1,2$) are the nonnegative bounded weighting functions of the cost functional $J$.

\begin{defi}\label{def:very-weak-adjoint}
A pair $[p_1,p_2]\in L^2(Q)\times L^2(H^1)$ is a solution of \eqref{eq:adjunto} in the very weak sense if
\begin{equation}\label{eq:vw-1}
\begin{split}
&\int_Qp_1\big(\partial_t\varphi-D_u\Delta\varphi\big)-\int_Q\rho(\sigma^*)(\alpha-2u^*)p_1\varphi+\int_Q\ControlC^*\mu(\sigma^*)p_1\varphi+\int_Q\frac{A_{ox}\sigma^*}{k_{ox}+\sigma^*}p_2\varphi\\
&\qquad-\chi\int_Q(1-\ControlS^*)\sigma^*\nabla p_2\cdot\nabla\varphi=\int_Qk_1u^*\varphi+\int_\Omega l_1u^*(T)\varphi(T),
\end{split}
\end{equation}
for every $\varphi\in X_2$ with $\partial_{\mathbf n}\varphi=0$ on $\Sigma$ and $\varphi(0)=0$, and
\begin{equation}\label{eq:vw-2}
\begin{split}
&\int_0^T\langle\partial_t\psi,p_2\rangle+D_\sigma\int_Q\nabla p_2\cdot\nabla\psi-\int_Q\rho'(\sigma^*)u^*(\alpha-u^*)p_1\psi+\int_Q\ControlC^*u^*\mu'(\sigma^*)p_1\psi\\
&\qquad+\int_Q\Big(P_{er}S_v+\frac{A_{ox}k_{ox}u^*}{(k_{ox}+\sigma^*)^2}\Big)p_2\psi-\chi\int_Q(1-\ControlS^*)(\nabla u^*\cdot\nabla p_2)\psi\\
&\qquad=\int_Qk_2(\sigma^*-\sigma_Q)\psi+\int_\Omega l_2\big(\sigma^*(T)-\sigma_\Omega\big)\psi(T),
\end{split}
\end{equation}
for every $\psi\in W_2$ with $\psi(0)=0$.
\end{defi}

With respect to the existence of solution for the adjoint system \eqref{eq:adjunto} we have the following result. Since, in general, $\sigma^*(\cdot,T)\in L^2(\Omega)$ only, we distinguish two cases.

\begin{theo}\label{theo:adjoint}
Assume the hypotheses of Theorem \ref{theo:directional-differentiability}, and let $[u^*,\sigma^*]\in X_2\times W_2$ be the state associated with $[\ControlC^*,\ControlS^*]\in\mathcal U_{ad}$. Then:
\begin{enumerate}[label=(\roman*)]
\item If $l_2=0$, there exists a unique solution $[p_1,p_2]\in W_2\times X_2$ of the adjoint system \eqref{eq:adjunto}, where the first equation holds in the variational sense and the second one holds a.e. in $Q$.
\item If $l_2\neq0$, there exists a unique solution $[p_1,p_2]\in\big(L^2(Q)\cap L^\infty((H^1)')\big)\times\big(L^\infty(L^2)\cap L^2(H^1)\big)$ of the adjoint system \eqref{eq:adjunto} in the very weak sense.
\end{enumerate}
Moreover, in both cases $[p_1,p_2]$ is the unique solution of \eqref{eq:adjunto} in the very weak sense of Definition \ref{def:very-weak-adjoint}.
\end{theo}

Now, we are in conditions to establish the first-order optimality conditions. This is the content of the following result. 

\begin{theo}[First-order necessary optimality conditions]\label{theo:first-order}
    Assume the hypotheses of Theorem \ref{theo:directional-differentiability}. Let $[\ControlC^*, \ControlS^*] \in \mathcal{U}_{ad}$ be a local optimal control, let $[u^*, \sigma^*]$ be its associated state, and let $[p_1, p_2]$ be the solution of \eqref{eq:adjunto} given by Theorem \ref{theo:adjoint}. Then
    \[
    \int_Q \Big[(k_3 - u^* \mu(\sigma^*)p_1) (\ControlC - \ControlC^*) + (k_4 - \chi \sigma^* \nabla u^* \cdot \nabla p_2)(\ControlS-\ControlS^*)\Big](x,t) \,dx \,dt \geq 0
    \]
    for every $[\ControlC, \ControlS]\in \mathcal{U}_{ad}$. This variational inequality characterizes the  first-order necessary optimality condition for the reduced cost functional in the convex set of admissible controls $\mathcal{U}_{ad}$.
\end{theo}

The constraint $\int_Q\ControlC\,dx\,dt\leq c_{max}$ in $\mathcal U_{ad}$ is not of pointwise type. Since this constraint is global, it is convenient to incorporate it by means of a Lagrange multiplier, which is obtained from the Kuhn--Tucker theorem (Lemma~\ref{teo:luenberger}), in order to pass to an optimization problem without global constraints, that is, only with pointwise constraints. For this purpose, we write
\begin{equation}\label{eq:continuous-gradients}
g_{\ControlC}:=k_3-u^*\mu(\sigma^*)p_1,\qquad g_{\ControlS}:=k_4-\chi\sigma^*\nabla u^*\cdot\nabla p_2,
\end{equation}
for the two components of the gradient of the reduced cost functional. By the regularity of $[u^*,\sigma^*]$ and of $[p_1,p_2]$, both functions $g_{\ControlC}$ and $g_{\ControlS}$ belong to $L^1(Q)$. In the next theorem, we use the projection (truncation) function $\operatorname{Proj}_{[0,1]}(r):=\min\{\max\{r,0\},1\}$, $r\in\mathbb R$.

\begin{theo}[Optimality system with a Lagrange multiplier]\label{theo:continuous-kkt}
Assume the hypotheses of Theorem \ref{theo:first-order} and that $0<c_{max}<T|\Omega|$. Let $[\ControlC^*,\ControlS^*]\in\mathcal U_{ad}$ be a local optimal control, let $[u^*,\sigma^*]$ and $[p_1,p_2]$ be the associated state and adjoint state, and let $g_{\ControlC},g_{\ControlS}$ be given by \eqref{eq:continuous-gradients}. Then there exists $\lambda^*\in\mathbb R$, with $\lambda^*\geq0$, such that:
\begin{enumerate}[label=(\alph*)]
\item $\displaystyle\lambda^*\Big(\int_Q\ControlC^*\,dx\,dt-c_{max}\Big)=0$;
\item for a.e. $(x,t)\in Q$, and for all $\zeta\in[0,1]$ and $\tau>0$,
\[
\big(g_{\ControlC}+\lambda^*\big)\big(\zeta-\ControlC^*\big)\geq0,\quad\text{or, equivalently,}\quad\ControlC^*=\operatorname{Proj}_{[0,1]}\Big(\ControlC^*-\tau\big(g_{\ControlC}+\lambda^*\big)\Big);
\]
\item for a.e. $(x,t)\in Q$, and for all $\zeta\in[0,1]$ and $\tau>0$,
\[
g_{\ControlS}\big(\zeta-\ControlS^*\big)\geq0,\quad\text{or, equivalently,}\quad\ControlS^*=\operatorname{Proj}_{[0,1]}\big(\ControlS^*-\tau\,g_{\ControlS}\big).
\]
\end{enumerate}
Explicitly, in terms of the state and the adjoint state, for a.e. $(x,t)\in Q$,
\begin{equation}\label{eq:continuous-bangbang-c}
\ControlC^*=\begin{cases}0,&\text{if }u^*\mu(\sigma^*)p_1<k_3+\lambda^*,\\[1mm]1,&\text{if }u^*\mu(\sigma^*)p_1>k_3+\lambda^*,\\[1mm]\text{any value in }[0,1],&\text{if }u^*\mu(\sigma^*)p_1=k_3+\lambda^*,\end{cases}
\end{equation}
\begin{equation}\label{eq:continuous-bangbang-s}
\ControlS^*=\begin{cases}0,&\text{if }\chi\sigma^*\nabla u^*\cdot\nabla p_2<k_4,\\[1mm]1,&\text{if }\chi\sigma^*\nabla u^*\cdot\nabla p_2>k_4,\\[1mm]\text{any value in }[0,1],&\text{if }\chi\sigma^*\nabla u^*\cdot\nabla p_2=k_4.\end{cases}
\end{equation}
\end{theo}

The proofs of the results of this section are analogous to those of the corresponding results in \cite{ForeroOxytaxis}. Since here the taxis term appears in the oxygen equation and not in the tumor equation, the roles of $u$ and $\sigma$ can be interchanged (strong-weak solutions in place of weak-strong solutions). Consequently, we omit the proofs and only point out the main differences. In the proof of Theorem \ref{teo:existencia}, since the equation for $u$ has no taxis term, the bound $u\leq M_u$, which gives $u\in L^\infty(Q)$, is obtained by testing the equation satisfied by $M_u-u$ by $\min\{M_u-u,0\}$. Moreover, taking $\varphi=1$ in the oxygen equation, where the tumortaxis term vanishes, we get $\sigma\in L^\infty(L^1)$, and then hypothesis \eqref{eq:crecimiento} gives $\rho(\sigma),\mu(\sigma)\in L^\infty(L^2)$. With these bounds, we estimate $u$ in $X_2$ first and then $\sigma$ in $W_2$. In Theorem \ref{teo:estabilidad}, in addition to the interchange of the norms of the solutions and the initial data, the dependence on the controls $\ControlC_1-\ControlC_2$ appears in $L^4(Q)$ instead of $L^4(L^{4/3+})$, because the equation for $u_1-u_2$ is tested by $(u_1-u_2)-\Delta(u_1-u_2)$ and, by \eqref{eq:crecimiento}, $\mu(\sigma_1)$ is only bounded in $L^\infty(L^4)$; and $\ControlS_1-\ControlS_2$ appears in $L^\infty(Q)$ instead of $L^4(Q)$, because it is multiplied by $\sigma_2\nabla u_2$, which only belongs to $L^2(Q)$.\\

In the proof of Theorem \ref{theo:continuous-optimal-existence}, the minimizing sequence is bounded in $X_2\times W_2$, and then $u_n\to u^*$ in $L^{\infty-}(Q)$ and $\sigma_n\to\sigma^*$, $\nabla u_n\to\nabla u^*$ in $L^{4-}(Q)$. Since the control $\ControlS$ appears in the tumortaxis term and $\ControlS_n$ only converges weak-$*$ in $L^\infty(Q)$, the passage to the limit in $(1-\ControlS_n)\sigma_n\nabla u_n$ uses the strong convergence of $\sigma_n\nabla u_n$ in $L^{2-}(Q)$. Finally, in Theorem \ref{theo:adjoint} the two cases depend on $l_2$ and not on $l_1$, because the term $\chi\nabla\cdot((1-\ControlS^*)\sigma^*\nabla p_2)$ of the first adjoint equation requires $p_2\in X_2$, and the uniqueness of the very weak solution follows by duality with the sensitivity system.

\begin{remark}
The saturation of the oxygen consumption term $\frac{A_{ox}u\sigma}{k_{ox}+\sigma}$ of \eqref{eq:SistemaControlado} is not necessary in the analysis. Since $u\in L^\infty(Q)$ and $\sigma\in W_2\hookrightarrow L^4(Q)$, the results of this section and of Section \ref{sec3} also hold for the non-saturated (linear) consumption term $A_{ox}u\sigma$, with analogous proofs and the corresponding changes in the sensitivity and adjoint systems.
\end{remark}

%%%%%%%%%%%%%%%%%%%%%%%%%%%%%%%%%%%%%%%%%%%%%%%%%%%%%%%%%%%%%
% FULLY DISCRETE OPTIMAL CONTROL PROBLEM
%%%%%%%%%%%%%%%%%%%%%%%%%%%%%%%%%%%%%%%%%%%%%%%%%%%%%%%%%%%%%

\section{A fully discrete optimal control problem: the discretize-then-optimize approach}
\label{sec3}

In this section, we derive a fully discrete approximation of the optimal control problem introduced above. First, we discretize the state system and the cost functional. Then, we obtain the sensitivity and adjoint systems from the resulting finite-dimensional problem. Finally, we derive the first-order necessary optimality conditions of the fully discrete problem, including a Lagrange multiplier for the integral constraint on $\ControlC$.

\subsection{Space-time discretization}
\label{subsec:dto-space-time}
To approximate the state system \eqref{eq:SistemaControlado}, we propose a linear, decoupled, fully discrete numerical scheme, based on the (centred) finite element method for spatial discretization and first-order finite differences for temporal discretization. We consider a partition of $[0,T]$ with time step $\Delta t=T/N$, $N\in\mathbb N$, and $t_n=n\Delta t$, and $\{\mathcal T_h\}_{h>0}$ a regular and quasi-uniform family of non-obtuse triangulations of $\overline\Omega$, formed by triangles $K$, with
\[
h=\max_{K\in\mathcal T_h}\operatorname{diam}(K).
\]
We define the $\mathbb{P}_1$ continuous finite element space
\[
\mathcal X_h =\left\{ v_h\in C(\overline\Omega): v_h|_K\in\mathbb P_1(K) \quad\text{for all }K\in\mathcal T_h \right\} \subset H^1(\Omega).
\]
We denote the nodes of $\mathcal T_h$ by $\mathcal N_h=\{a_i\}_{i=1,\ldots,M}$ and the standard nodal basis of $\mathcal X_h$ by $\{\varphi_i\}_{i=1,\ldots,M}$. We also set
\[
m_i:=\int_\Omega\varphi_i(x)\,dx>0,
\qquad i=1,\ldots,M.
\]
The nodal interpolation operator $I_h:C(\overline\Omega)\to\mathcal X_h$ is defined by
\[
I_hu=\sum_{i=1}^M u(a_i)\varphi_i.
\]
For $u_1,u_2\in C(\overline\Omega)$, we introduce the \textit{mass-lumping} product
\[
(u_1,u_2)^h:=\int_\Omega I_h(u_1u_2)\,dx, \qquad |u|_h:=\sqrt{(u,u)^h}.
\]
This expression defines an inner product when restricted to $\mathcal X_h$, and the induced norm $|\cdot|_h$ is equivalent to the $L^2(\Omega)$-norm on $\mathcal X_h$, with constants independent of $h$; more precisely, $\|v_h\|_{L^2(\Omega)}\leq|v_h|_h\leq2\|v_h\|_{L^2(\Omega)}$ for all $v_h\in\mathcal X_h$. Likewise, we consider the projection operator $\mathcal Q^h:L^2(\Omega)\to\mathcal X_h$, defined by
\[
(\mathcal Q^hu,\overline u_h)^h =(u,\overline u_h) \qquad \text{for all }\overline u_h\in\mathcal X_h,
\]
where $(\cdot,\cdot)$ denotes the usual inner product in $L^2(\Omega)$.

\subsection{Discrete admissible controls}\label{subsec:dto-controls}

The controls are approximated by functions of $\mathcal X_h$ that are constant on each time interval. More precisely, for $t\in(t_{n-1},t_n]$ and $n=1,\ldots,N$, we set
\[
\ControlC_h(x,t)=\ControlC_h^n(x) =\sum_{i=1}^M\ControlC_i^n\varphi_i(x), \qquad \ControlS_h(x,t)=\ControlS_h^n(x) =\sum_{i=1}^M\ControlS_i^n\varphi_i(x).
\]
Therefore, the fully discrete admissible set is given by
\[
\begin{split}
\mathcal U_{\mathrm{ad}}^{h,\Delta t} =\Big\{\{(\ControlC_i^n,\ControlS_i^n)\}\in\mathbb R^{2MN}:\;& 0\leq\ControlC_i^n,\ControlS_i^n\leq1, \quad i=1,\ldots,M,\quad n=1,\ldots,N, \quad\Delta t\sum_{n=1}^N\sum_{i=1}^M m_i\ControlC_i^n\leq c_{\max} \Big\}.
\end{split}
\]
Indeed,
\[
\int_Q\ControlC_h(x,t)\,dx\,dt =\Delta t\sum_{n=1}^N\int_\Omega\ControlC_h^n(x)\,dx =\Delta t\sum_{n=1}^N\sum_{i=1}^Mm_i\ControlC_i^n.
\]

\subsection{Discrete cost functional}
\label{subsec:dto-functional}

For the state terms, we use the trapezoidal rule. Let
\[
\omega_n:=
\begin{cases}
1, & n=0\text{ or }n=N,\\
2, & n=1,\ldots,N-1.
\end{cases}
\]
Thus,
\[
\int_0^TF(t)\,dt \approx \frac{\Delta t}{2}\sum_{n=0}^N\omega_nF(t_n).
\]
The weights of the functional $k_\varsigma$, $l_j$ and the desired states $\sigma_Q$, $\sigma_\Omega$ are approximated by functions of $\mathcal{X}_h$ that are constant on each time interval. Thus, for $t \in (t_{n-1}, t_n]$ for $n=1,\dots,N$, we set
\[
k_{\varsigma,h}^{\Delta t}(x,t)= k_{\varsigma,h}^n(x) = \sum_{i=1}^M k_{\varsigma,i}^n\varphi_i(x) \geq 0, \qquad \text{and}\qquad
l_{j,h}(x)= \sum_{i=1}^M l_{j,i}\varphi_i(x) \geq 0,
\]
for $\varsigma = 1,\dots, 4$ and $j=1,2$, as the weights of the functional, and similarly we set
\[
\sigma_{Q,h}^{\Delta t}(x,t)= \sigma_{Q,h}^n(x) = \sum_{i=1}^M \sigma_{Q,i}^n\varphi_i(x) \geq 0, \qquad \text{and}\qquad
\sigma_{\Omega,h}(x)= \sum_{i=1}^M \sigma_{\Omega,i}\varphi_i(x) \geq 0.
\]
Since the controls are constant on each interval $(t_{n-1},t_n]$, their contributions to the cost are approximated by the rectangular rule. Hence, the fully discrete cost functional is defined as
\begin{equation}\label{eq:dto-cost}
\begin{aligned}
J_{h,\Delta t}(u,\sigma,\ControlC,\ControlS) =& \frac{\Delta t}{2}\sum_{n=0}^N\omega_n \left[ \frac12(k_{1,h}^nu_h^n,u_h^n) + \frac12 \bigl( k_{2,h}^n(\sigma_h^n-\sigma_{Q,h}^n), \sigma_h^n-\sigma_{Q,h}^n \bigr) \right] \\
& +\Delta t\sum_{n=1}^N \left[ (k_{3,h}^n,\ControlC_h^n) + (k_{4,h}^n,\ControlS_h^n) \right] + \frac12(l_{1,h}u_h^N,u_h^N) + \frac12 \bigl( l_{2,h}(\sigma_h^N - \sigma_{\Omega,h}), \sigma_h^N-\sigma_{\Omega,h} \bigr).
\end{aligned}
\end{equation}

\subsection{Discrete state system}
\label{subsec:dto-state}

\begin{figure}[ht]
\centering
\begin{tikzpicture}
\begin{axis}[
    width=0.62\textwidth, height=5.6cm,
    xmin=-2.3, xmax=2.3, ymin=-0.35, ymax=2.3,
    axis x line=middle, axis y line=left, axis on top,
    xlabel={$r$},
    xtick={-1,0,1}, xticklabels={$-\varepsilon$,$0$,$\varepsilon$},
    ytick={0.25,1}, yticklabels={$\varepsilon/4$,$\varepsilon$},
    legend pos=north west, legend cell align=left,
    every axis x label/.style={at={(ticklabel* cs:1)},anchor=west},
]
\fill[blue!7] (axis cs:-1,-0.35) rectangle (axis cs:1,2.3);
\draw[gray, dotted] (axis cs:-2.3,0.25) -- (axis cs:0,0.25) -- (axis cs:0,0);
\draw[gray, dotted] (axis cs:-2.3,1) -- (axis cs:1,1) -- (axis cs:1,0);
\addplot[black, dashed, thick, domain=-2.3:2.3, samples=3] {max(x,0)};
\addlegendentry{$[r]^{+}$}
\addplot[blue, very thick, domain=-2.3:2.3, samples=241]
    {(x<=-1)*0 + (x>-1)*(x<1)*(x+1)^2/4 + (x>=1)*x};
\addlegendentry{$[r]^{+}_{\varepsilon}$}
\fill[blue] (axis cs:0,0.25) circle (1.6pt);
\end{axis}
\end{tikzpicture}
\caption[Regularization of the positive part]{Positive part $[r]^+$ (dashed line) and its $C^1$ regularization $[r]^{+}_{\varepsilon}$ (solid line). Both functions coincide outside the shaded interval $(-\varepsilon,\varepsilon)$, and the largest difference, $\varepsilon/4$, is attained at $r=0$.}
\label{fig:regularizacion}
\end{figure}
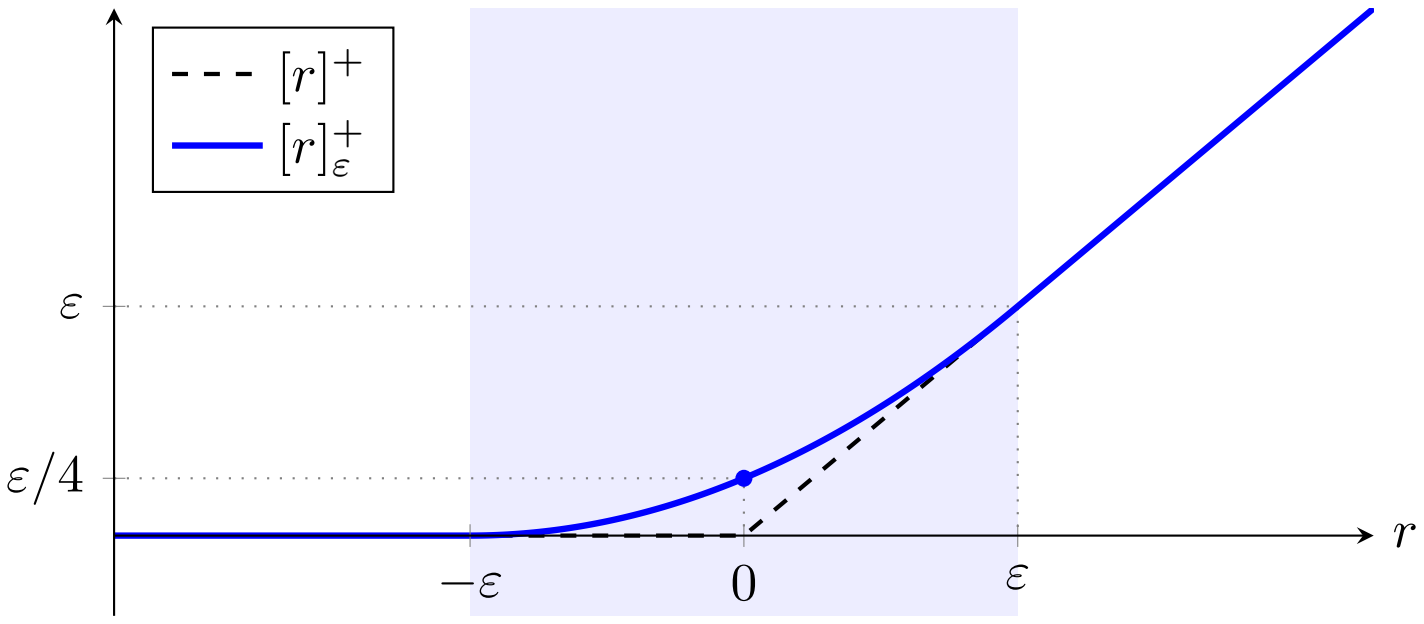

We take $u_h^0,\sigma_h^0 \in\mathcal{X}_h$ such that 
\[
0 \leq u_h^0(a_i) \leq M_u, \qquad \sigma_h^0(a_i) \geq 0, \qquad \qquad i = 1,\dots,M,
\]
where, as in Theorem \ref{teo:existencia}, $M_u=\max\{\alpha,\|u_0\|_{L^\infty(\Omega)}\}$. The scheme below does not guarantee the non-negativity of $\sigma_h^n$. For this reason, $\rho$, $\mu$ and the denominator of the Michaelis-Menten term are evaluated at a $C^1$ regularization of the positive part of $\sigma_h^{n-1}$. More precisely, for a fixed parameter $\varepsilon>0$, we define
\[
[r]^{+}_{\varepsilon}:=
\begin{cases}
0, & r\leq-\varepsilon,\\
\dfrac{(r+\varepsilon)^2}{4\varepsilon}, & -\varepsilon<r<\varepsilon,\\
r, & r\geq\varepsilon.
\end{cases}
\]
In this way, these coefficients $\rho([r]^{+}_{\varepsilon})$, $\mu([r]^{+}_{\varepsilon})$ are always well defined (recall that $\rho$ and $\mu$ are only defined on $[0,\infty)$), the denominator $[r]^{+}_{\varepsilon}+k_{ox}$ is bounded from below by $k_{ox}>0$, the scheme is not modified at the nodes where $\sigma_h^{n-1}\geq\varepsilon$, and the scheme depends differentiably on $\sigma_h^{n-1}$, which will be used in Subsection \ref{subsec:dto-sensitivity}. Therefore, we consider the following linear and decoupled numerical scheme:
\begin{itemize}
\item \textbf{Initialization:} let $[u^0_h, \sigma_h^0] = [\mathcal{Q}^h u_0, \mathcal{Q}^h\sigma_0] \in \mathcal{X}_h \times \mathcal{X}_h$.
\item \textbf{Time step $n$:} Given the vector $[u_h^{n-1}, \sigma_h^{n-1}] \in \mathcal{X}_h \times \mathcal{X}_h$, compute $[u_h^n, \sigma_h^n] \in \mathcal{X}_h \times \mathcal{X}_h$ by solving the following linear and decoupled problem
\end{itemize}
\begin{equation}\label{eq:esquema_estados}
\begin{cases}
    (\delta_t u_h^n, \bar u_h)^h + D_u(\nabla u_h^n, \nabla \bar u_h)
    = (\rho(\POS{\sigma^{n-1}_h})u^{n-1}_h(\alpha - u_h^n), \bar u_h)^h
    -(\ControlC^n_h u^n_h\mu(\POS{\sigma^{n-1}_h}), \bar u_h)^h, \\
    (\delta_t \sigma^n_h, \bar \sigma_h)^h + D_\sigma(\nabla \sigma^n_h, \nabla \bar \sigma_h) = \gamma(\beta - \sigma_h^n, \bar \sigma_h)^h-\displaystyle A_{ox}\left(\frac{u^n_h\sigma^n_h}{k_{ox}+\POS{\sigma_h^{n-1}}}, \bar \sigma_h\right)^h \\ \hspace{6.6cm} + \chi((1-\ControlS^n_h)\sigma^{n-1}_h \nabla u_h^{n}, \nabla \bar \sigma_h),
\end{cases}
\end{equation}
for all $[\overline{u}_h, \overline{\sigma}_h]\in\mathcal{X}_h\times \mathcal{X}_h$ and where $\delta_t z_h^n := (z_h^n-z_h^{n-1})/\Delta t$ and $\gamma:=P_{er}S_v$.\\
For $r \in \mathbb{R},$ we use the convention
\[
[r]^+ := \max\{r,0\}, \qquad [r]^- := \min\{r,0\}, \qquad r=[r]^+ + [r]^-.
\]
The function $[\cdot]^{+}_{\varepsilon}$ belongs to $C^1(\mathbb R)$, coincides with $[\cdot]^+$ outside $(-\varepsilon,\varepsilon)$ and satisfies $0\leq[r]^{+}_{\varepsilon}-[r]^+\leq\varepsilon/4$ for all $r\in\mathbb R$ (see Figure \ref{fig:regularizacion}).

\begin{prop}[Positivity of the approximated initial data]
    If $u_0\in L^\infty(\Omega)$, $u_0 \geq 0$ and $\sigma_0 \geq 0$ a.e. in $\Omega$, then $0\leq u_h^0 \leq M_u$ and $\sigma_h^0 \geq 0$ at the nodes of $\mathcal{T}_h$.
\end{prop}
\begin{proof}
    By definition of $\mathcal{Q}^h$, we have
    \[
    (u_h^0, \overline{u}_h)^h = (u_0, \overline{u}_h) \qquad \text{for all }\overline{u}_h\in \mathcal{X}_h.
    \]
    Taking $\overline{u}_h = I_h([u_h^0]^-) \in \mathcal{X}_h$, we obtain
    \[
    |I_h([u^0_h]^-)|^2_h = (u_0, I_h([u_h^0]^-)) \leq 0.
    \]
    Therefore, $I_h([u_h^0]^-) = 0$ and $u_h^0 \geq 0$ at the nodes. The non-negativity of $\sigma_h^0$ follows in the same way.

    Now, let $v^0_h = u_h^0 -M_u$. Since $\mathcal{Q}^hM_u = M_u$, it follows that
    \[
    (v^0_h, \overline{u}_h)^h = (u_0-M_u, \overline{u}_h) \qquad \text{for all }\overline{u}_h \in \mathcal{X}_h.
    \]
    Taking $\overline{u}_h = I_h([v_h^0]^+) \geq 0$, we get
    \[
    |I_h([v_h^0]^+)|^2_h = (u_0-M_u, I_h([v_h^0]^+))\leq 0.
    \]
    Thus, $v_h^0 \leq 0$ at the nodes, and hence $u_h^0 \leq M_u$.
\end{proof}

\begin{prop}[Existence, uniqueness and discrete maximum principle for $u_h^n$]\label{prop:existence-u-discrete}
    Assume that $0\leq u_h^{n-1} \leq M_u$ at the nodes. Then the first equation in \eqref{eq:esquema_estados} determines a unique solution $u_h^n \in \mathcal{X}_h$, and $0\leq u_h^n \leq M_u$ at the nodes.
\end{prop}
\begin{proof}
    To prove non-negativity, we take $\overline{u}_h = I_h([u_h^n]^-)$ in the first equality of \eqref{eq:esquema_estados}. By the definition of $I_h$ and of the \textit{mass-lumping} product, and using
    \[
    u_h^n = I_h([u_h^n]^+) + I_h([u_h^n]^-),
    \]
    we obtain
    \begin{equation}\label{eq:u_esquema_aux_1}
    (\delta_t u_h^n, I_h([u_h^n]^-))^h = \frac{1}{\Delta t}\int_\Omega I_h(([u_h^n]^-)^2)dx - \frac{1}{\Delta t}\int_\Omega I_h(u_h^{n-1}[u_h^n]^-)dx \geq \frac{1}{\Delta t}|I_h([u_h^n]^-)|^2_h.
    \end{equation}
    Since the triangulation is non-obtuse, then $(\nabla I_h([u^n_h]^+), \nabla I_h([u_h^n]^-))\geq 0,$ and therefore
    \begin{equation}\label{eq:u_esquema_aux_2}
    (\nabla u_h^n, \nabla I_h([u_h^n]^-)) \geq \|\nabla I_h([u_h^n]^-)\|^2_{L^2(\Omega)}.
    \end{equation}
    Using $\rho(\POS{\sigma_h^{n-1}}) \geq 0$, $u_h^{n-1} \geq 0$, $\ControlC^n_h \geq 0$, $\mu(\POS{\sigma_h^{n-1}}) \geq 0$ (the first and the last inequalities hold because $\rho$ and $\mu$ are non-negative on $[0,\infty)$), and by \eqref{eq:u_esquema_aux_1} and \eqref{eq:u_esquema_aux_2}, we arrive at
    \[
    \frac{1}{\Delta t}|I_h([u_h^n]^-)|^2_h + D_u\|\nabla I_h([u^n_h]^-)\|^2_{L^2(\Omega)}\leq 0.
    \]
    Hence, $u^n_h \geq 0$ at the nodes. Now, to prove that $u_h^n \leq M_u$, let $v_h^n = u_h^n - M_u$. The equation of $v_h^n$ is obtained from the first equation of the state scheme as:
    \begin{equation}\label{eq:PrincipioMaximo}
    \begin{split}
    (\delta_t v_h^n,\overline{u}_h)^h + D_u(\nabla v_h^n, \nabla \overline{u}_h) ={}& -(\rho(\POS{\sigma_h^{n-1}})u_h^{n-1}v_h^n,\overline{u}_h)^h - ((M_u-\alpha)\rho(\POS{\sigma_h^{n-1}})u_h^{n-1},\overline{u}_h)^h\\
    &- (\ControlC_h^n(v_h^n+M_u)\mu(\POS{\sigma_h^{n-1}}), \overline{u}_h)^h.
    \end{split}
    \end{equation}
    Since $v_h^{n-1}\leq 0$, taking $\overline{u}_h = I_h([v_h^n]^+) \geq 0$, we obtain, similarly,
    \[
    (\delta_t v_h^n, I_h([v_h^n]^+))^h \geq \frac{1}{\Delta t}|I_h([v_h^n]^+)|^2_h\qquad \text{and}\qquad (\nabla v_h^n, \nabla I_h([v_h^n]^+)) \geq \|\nabla I_h([v_h^n]^+)\|^2_{L^2}.
    \]
     Since $M_u\geq\alpha$, the three terms on the right-hand side of \eqref{eq:PrincipioMaximo} are non-positive when $\overline{u}_h = I_h([v_h^n]^+)$. Consequently,
    \[
    \frac{1}{\Delta t}|I_h([v_h^n]^+)|^2_h + D_u \|\nabla I_h([v_h^n]^+)\|^2_{L^2}\leq 0.
    \]
    Therefore, $v_h^n \leq 0$, that is, $u^n_h \leq M_u$.
    
    It remains to prove existence and uniqueness of $u_h^n$. The first equation in \eqref{eq:esquema_estados} is equivalent to
    \[
    a_n(u^n_h, \overline{u}_h) = \frac{1}{\Delta t}(u_h^{n-1},\overline{u}_h)^h + (\alpha \rho(\POS{\sigma_h^{n-1}})u_h^{n-1}, \overline{u}_h)^h,
    \]
    where
    \[
    a_n(v_h, \overline{u}_h) := \frac{1}{\Delta t}(v_h, \overline{u}_h)^h + D_u (\nabla v_h, \nabla \overline{u}_h) + (\rho(\POS{\sigma^{n-1}_h})u^{n-1}_h v_h, \overline{u}_h)^h + (\ControlC^n_h\mu(\POS{\sigma^{n-1}_h}) v_h, \overline{u}_h)^h.
    \]
    All coefficients in the last two terms are non-negative. Hence,
    \[
    a_n(v_h,v_h) \geq \frac{1}{\Delta t}|v_h|^2_h + D_u\|\nabla v_h\|^2_{L^2(\Omega)}.
    \]
    Thus, the bilinear form $a_n$ is coercive on the finite-dimensional space $\mathcal{X}_h$, and the existence and uniqueness of $u_h^n$ follow from the Lax-Milgram Theorem.
\end{proof}

\begin{prop}[Existence and uniqueness of $\sigma_h^n$]\label{prop:existence-uniqueness-sigma-discrete}
    Assume that $u_h^n\geq0$ at the nodes of $\mathcal T_h$. Then, for every $\ControlS_h^n\in\mathcal X_h$ such that $0\leq\ControlS_h^n\leq1$ at the nodes, the second equation in \eqref{eq:esquema_estados} determines a unique solution $\sigma_h^n\in\mathcal X_h$.
\end{prop}
\begin{proof}
    Once $u_h^n$ has been computed, the second equation in \eqref{eq:esquema_estados} can be written as
    \[
    b_n(\sigma_h^n,\overline{\sigma}_h)=L_n(\overline{\sigma}_h)
    \qquad\text{for all }\overline{\sigma}_h\in\mathcal X_h,
    \]
    where
    \[
    \begin{split}
    b_n(v_h,\overline{\sigma}_h):={}&\frac{1}{\Delta t}(v_h,\overline{\sigma}_h)^h
    +D_\sigma(\nabla v_h,\nabla\overline{\sigma}_h)
    +\gamma(v_h,\overline{\sigma}_h)^h
    +A_{ox}\left(\frac{u_h^n}{k_{ox}+\POS{\sigma_h^{n-1}}}v_h,\overline{\sigma}_h\right)^h
    \end{split}
    \]
    and
    \[
    \begin{split}
    L_n(\overline{\sigma}_h):={}&\frac{1}{\Delta t}(\sigma_h^{n-1},\overline{\sigma}_h)^h
    +\gamma(\beta,\overline{\sigma}_h)^h
    +\chi\bigl((1-\ControlS_h^n)\sigma_h^{n-1}\nabla u_h^n,
    \nabla\overline{\sigma}_h\bigr).
    \end{split}
    \]
    Since $[\sigma_h^{n-1}]^{+}_{\varepsilon}\geq0$, we have $k_{ox}+[\sigma_h^{n-1}]^{+}_{\varepsilon}\geq k_{ox}>0$ at the nodes. Moreover, $u_h^n\geq0$. Hence, the coefficient in the last term of $b_n$ is non-negative and
    \[
    b_n(v_h,v_h)\geq
    \left(\frac{1}{\Delta t}+\gamma\right)|v_h|_h^2
    +D_\sigma\|\nabla v_h\|_{L^2(\Omega)}^2
    \qquad\text{for all }v_h\in\mathcal X_h.
    \]
    The bilinear form $b_n$ is therefore continuous and coercive on $\mathcal X_h$ and the functional $L_n$ is linear and continuous on $\mathcal X_h$. The existence and uniqueness of $\sigma_h^n$ now follow from the Lax--Milgram Theorem.
\end{proof}

As a consequence of the three previous propositions, arguing by induction on $n$, the scheme \eqref{eq:esquema_estados} determines a unique sequence $\{[u_h^n,\sigma_h^n]\}_{n=0}^N\subset\mathcal X_h\times\mathcal X_h$ such that $0\leq u_h^n\leq M_u$, for $n=0,\ldots,N$.

\subsection{Discrete sensitivity systems}
\label{subsec:dto-sensitivity}

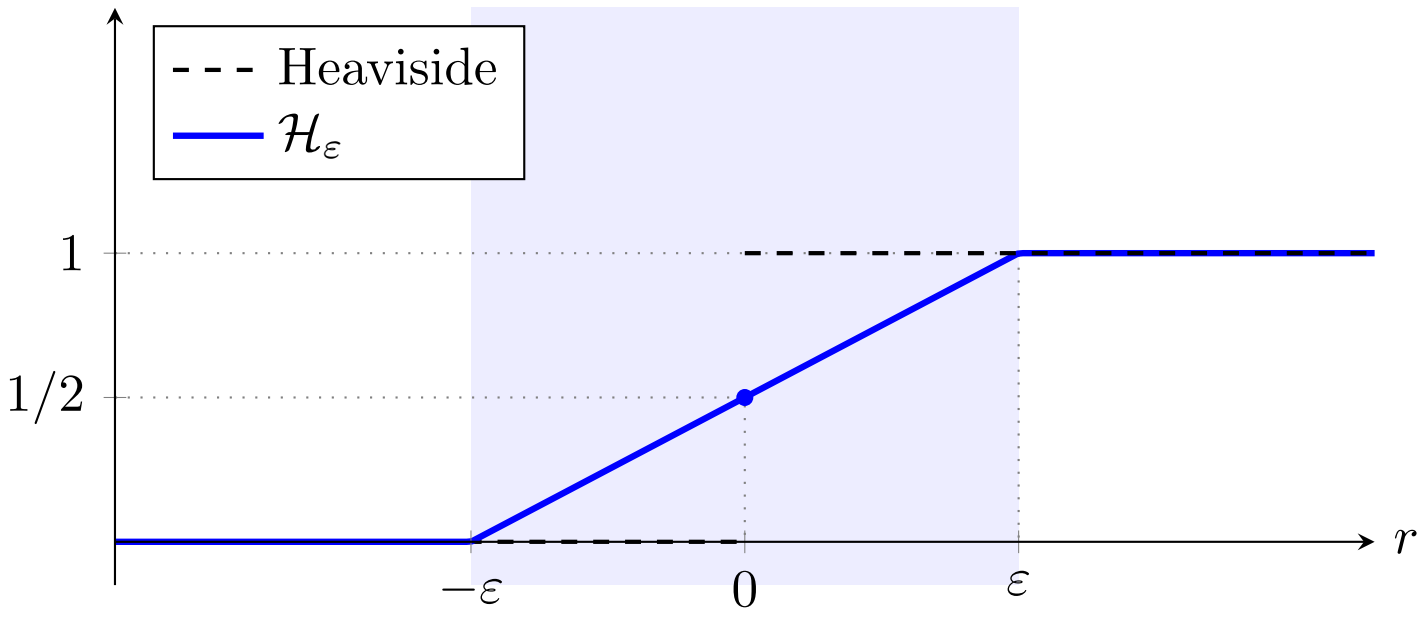
\begin{figure}[ht]
\centering
\begin{tikzpicture}
\begin{axis}[
    width=0.62\textwidth, height=5.4cm,
    xmin=-2.3, xmax=2.3, ymin=-0.15, ymax=1.85,
    axis x line=middle, axis y line=left, axis on top,
    xlabel={$r$},
    xtick={-1,0,1}, xticklabels={$-\varepsilon$,$0$,$\varepsilon$},
    ytick={0.5,1}, yticklabels={$1/2$,$1$},
    legend pos=north west, legend cell align=left,
    every axis x label/.style={at={(ticklabel* cs:1)},anchor=west},
]
\fill[blue!7] (axis cs:-1,-0.15) rectangle (axis cs:1,1.85);
\draw[gray, dotted] (axis cs:-2.3,0.5) -- (axis cs:0,0.5) -- (axis cs:0,0);
\draw[gray, dotted] (axis cs:-2.3,1) -- (axis cs:1,1) -- (axis cs:1,0);
\addplot[black, dashed, thick, domain=-2.3:0, samples=2] {0};
\addlegendentry{Heaviside}
\addplot[blue, very thick, domain=-2.3:2.3, samples=241]
    {(x<=-1)*0 + (x>-1)*(x<1)*(x+1)/2 + (x>=1)*1};
\addlegendentry{$\mathcal H_\varepsilon$}
\addplot[black, dashed, thick, domain=0:2.3, samples=2, forget plot] {1};
\fill[blue] (axis cs:0,0.5) circle (1.6pt);
\end{axis}
\end{tikzpicture}
\caption[Regularization of the Heaviside function]{Heaviside function (dashed line) and its regularization $\mathcal H_\varepsilon=\frac{d}{dr}[\cdot]^{+}_{\varepsilon}$ (solid line). Both functions coincide outside the shaded interval $(-\varepsilon,\varepsilon)$, where $\mathcal H_\varepsilon$ is linear and $\mathcal H_\varepsilon(0)=1/2$.}
\label{fig:heaviside}
\end{figure}

The derivative of the regularization $[\cdot]^{+}_{\varepsilon}$ introduced in Subsection \ref{subsec:dto-state} is the regularized Heaviside function
\[
\mathcal H_\varepsilon(r):=\frac{d}{dr}[r]^{+}_{\varepsilon}=
\begin{cases}
0, & r\leq-\varepsilon,\\
\dfrac{r+\varepsilon}{2\varepsilon}, & -\varepsilon<r<\varepsilon,\\
1, & r\geq\varepsilon,
\end{cases}
\]
which is continuous, takes values in $[0,1]$ and coincides with the Heaviside function outside $(-\varepsilon,\varepsilon)$ (see Figure \ref{fig:heaviside}). Since $\rho,\mu\in C^2([0,\infty))$ and $[r]^{+}_{\varepsilon}\geq0$, the chain rule gives, for every $r\in\mathbb R$,
\[
\frac{d}{dr}\rho([r]^{+}_{\varepsilon})=\rho'([r]^{+}_{\varepsilon})\mathcal H_\varepsilon(r),
\qquad
\frac{d}{dr}\mu([r]^{+}_{\varepsilon})=\mu'([r]^{+}_{\varepsilon})\mathcal H_\varepsilon(r),
\qquad
\frac{d}{dr}\frac{1}{k_{ox}+[r]^{+}_{\varepsilon}}=-\frac{\mathcal H_\varepsilon(r)}{(k_{ox}+[r]^{+}_{\varepsilon})^2}.
\]
These derivatives are continuous in $r$.

Fix $m\in\{1,\ldots,N\}$ and $i\in\{1,\ldots,M\}$. We introduce the
sensitivities with respect to the nodal components
$\ControlC_i^m$ and $\ControlS_i^m$:
\[
U_{\ControlC,h}^n
:=
\frac{\partial u_h^n}{\partial\ControlC_i^m},
\qquad
\Sigma_{\ControlC,h}^n
:=
\frac{\partial\sigma_h^n}{\partial\ControlC_i^m},
\qquad
U_{\ControlS,h}^n
:=
\frac{\partial u_h^n}{\partial\ControlS_i^m},
\qquad
\Sigma_{\ControlS,h}^n
:=
\frac{\partial\sigma_h^n}{\partial\ControlS_i^m}.
\]
Note that $u_h^n$ and $\sigma_h^n$ depend only on the values of the controls at the first $n$ time levels, so that all these sensitivities vanish for $n<m$. Since
\[
\frac{\partial\ControlC_h^n}{\partial\ControlC_i^m}
=\delta_{nm}\varphi_i,
\qquad
\frac{\partial\ControlS_h^n}{\partial\ControlS_i^m}
=\delta_{nm}\varphi_i,
\]
where $\delta_{nm}$ is the Kronecker delta, the following systems are
obtained:

\paragraph*{Scheme of the sensitivity problem for $\ControlC$:}
\begin{itemize}
\item \textbf{Initialization:} let $[U_{\ControlC,h}^0, \Sigma_{\ControlC,h}^0] = [0,0] \in \mathcal{X}_h \times \mathcal{X}_h$.

\item \textbf{Time step $n = 1,\dots, N$:} given the vector $[U_{\ControlC,h}^{n-1}, \Sigma_{\ControlC,h}^{n-1}] \in \mathcal{X}_h \times \mathcal{X}_h$, compute $[U_{\ControlC,h}^n, \Sigma_{\ControlC,h}^n] \in \mathcal{X}_h \times \mathcal{X}_h$  solving the following linear problem
\end{itemize}
\[
\begin{cases}
    (\delta_t U^n_{\ControlC,h}, \overline{u}_h)^h + D_u(\nabla U^n_{\ControlC,h}, \nabla \overline{u}_h) = (\rho'(\POS{\sigma^{n-1}_h})\mathcal H_\varepsilon(\sigma^{n-1}_h)u^{n-1}_h(\alpha -u^n_h)\Sigma^{n-1}_{\ControlC,h}, \overline{u}_h)^h \\ \hspace{4cm} + (\rho(\POS{\sigma^{n-1}_h})(\alpha -u_h^n) U_{\ControlC,h}^{n-1},\overline{u}_h)^h - (\rho(\POS{\sigma_h^{n-1}})u_h^{n-1}U_{\ControlC,h}^n,\overline{u}_h)^h \\ \hspace{4cm}- (\ControlC_h^n u_h^n \mu'(\POS{\sigma_h^{n-1}})\mathcal H_\varepsilon(\sigma^{n-1}_h)\Sigma^{n-1}_{\ControlC,h},\overline{u}_h)^h - (\ControlC^n_h \mu(\POS{\sigma^{n-1}_h})U^n_{\ControlC,h},\overline{u}_h)^h \\ \hspace{4cm}- (u^n_h\mu(\POS{\sigma^{n-1}_h})\delta_{nm}\varphi_i, \overline{u}_h)^h,\\
    (\delta_t \Sigma^n_{\ControlC,h}, \overline{\sigma}_h)^h + D_\sigma(\nabla \Sigma_{\ControlC,h}^n, \nabla \overline{\sigma}_h) = -\gamma(\Sigma_{\ControlC,h}^n, \overline{\sigma}_h)^h - A_{ox}\left(\frac{\sigma^n_h}{k_{ox}+\POS{\sigma_h^{n-1}}}U_{\ControlC,h}^n, \overline{\sigma}_h\right)^h \\ \hspace{4cm} - A_{ox}\left(\frac{u^n_h}{k_{ox}+\POS{\sigma^{n-1}_h}}\Sigma_{\ControlC,h}^n, \overline{\sigma}_h\right)^h + A_{ox}\left(\frac{u^n_h\sigma^n_h\mathcal H_\varepsilon(\sigma^{n-1}_h)}{(k_{ox}+\POS{\sigma_h^{n-1}})^2}\Sigma_{\ControlC,h}^{n-1}, \overline{\sigma}_h\right)^h \\ \hspace{4cm} + \chi((1-\ControlS^n_h)\sigma^{n-1}_h\nabla U^n_{\ControlC,h}, \nabla \overline{\sigma}_h) + \chi((1-\ControlS_h^n)\Sigma_{\ControlC,h}^{n-1}\nabla u^n_h, \nabla \overline{\sigma}_h),
\end{cases}
\]
for all $[\overline{u}_h, \overline{\sigma}_h] \in\mathcal{X}_h\times \mathcal{X}_h$.\\ 
\paragraph*{Scheme of the sensitivity problem for $\ControlS$:}
\begin{itemize}
\item \textbf{Initialization:} let $[U_{\ControlS,h}^0, \Sigma_{\ControlS,h}^0] = [0,0] \in \mathcal{X}_h \times \mathcal{X}_h$.
\item \textbf{Time step $n = 1,\dots,N$:} given the vector $[U_{\ControlS,h}^{n-1}, \Sigma_{\ControlS,h}^{n-1}] \in \mathcal{X}_h \times \mathcal{X}_h$, compute $[U_{\ControlS,h}^n, \Sigma_{\ControlS,h}^n] \in \mathcal{X}_h \times \mathcal{X}_h$ solving the following linear problem
\end{itemize}
\[
\begin{cases}
    (\delta_t U^n_{\ControlS,h}, \overline{u}_h)^h + D_u(\nabla U^n_{\ControlS,h}, \nabla \overline{u}_h) = (\rho'(\POS{\sigma^{n-1}_h})\mathcal H_\varepsilon(\sigma^{n-1}_h)u^{n-1}_h(\alpha -u^n_h)\Sigma^{n-1}_{\ControlS,h}, \overline{u}_h)^h \\ \hspace{4cm} + (\rho(\POS{\sigma^{n-1}_h})(\alpha -u_h^n) U_{\ControlS,h}^{n-1},\overline{u}_h)^h - (\rho(\POS{\sigma_h^{n-1}})u_h^{n-1}U_{\ControlS,h}^n,\overline{u}_h)^h \\ \hspace{4cm}- (\ControlC_h^n u_h^n\mu'(\POS{\sigma_h^{n-1}})\mathcal H_\varepsilon(\sigma^{n-1}_h)\Sigma^{n-1}_{\ControlS,h},\overline{u}_h)^h - (\ControlC^n_h \mu(\POS{\sigma^{n-1}_h})U^n_{\ControlS,h},\overline{u}_h)^h,\\
    (\delta_t \Sigma^n_{\ControlS,h}, \overline{\sigma}_h)^h + D_\sigma(\nabla \Sigma_{\ControlS,h}^n, \nabla \overline{\sigma}_h) = -\gamma(\Sigma_{\ControlS,h}^n, \overline{\sigma}_h)^h - A_{ox}\left(\frac{\sigma^n_h}{k_{ox}+\POS{\sigma_h^{n-1}}}U_{\ControlS,h}^n, \overline{\sigma}_h\right)^h \\ \hspace{4cm} - A_{ox}\left(\frac{u^n_h}{k_{ox}+\POS{\sigma^{n-1}_h}}\Sigma_{\ControlS,h}^n, \overline{\sigma}_h\right)^h + A_{ox}\left(\frac{u^n_h\sigma^n_h\mathcal H_\varepsilon(\sigma^{n-1}_h)}{(k_{ox}+\POS{\sigma_h^{n-1}})^2}\Sigma_{\ControlS,h}^{n-1}, \overline{\sigma}_h\right)^h \\ \hspace{4cm} + \chi((1-\ControlS^n_h)\sigma^{n-1}_h\nabla U^n_{\ControlS,h}, \nabla \overline{\sigma}_h) + \chi((1-\ControlS_h^n)\Sigma_{\ControlS,h}^{n-1} \nabla u^n_h, \nabla \overline{\sigma}_h) \\ \hspace{4cm} - \chi(\delta_{nm}\varphi_i \sigma^{n-1}_h \nabla u^n_h, \nabla \overline{\sigma}_h),
\end{cases}
\]
for all $[\overline{u}_h, \overline{\sigma}_h] \in\mathcal{X}_h\times \mathcal{X}_h$.\\

Note that both sensitivity schemes have the same structure as the state scheme \eqref{eq:esquema_estados}, so that both schemes are uniquely solvable. However, solving them for each $i=1,\ldots,M$ and $m=1,\ldots,N$ would require $2MN$ additional solutions of linear schemes of the same size as the state scheme. This is precisely what the discrete adjoint system, introduced below, allows us to avoid.

\subsection{Discrete adjoint system}
\label{subsec:dto-adjoint}

Let $\{u_h^n,\sigma_h^n\}_{n=0}^N$ be the state variables associated
with a discrete control
$\{\ControlC_h^n,\ControlS_h^n\}_{n=1}^N$. We introduce the discrete
adjoint variables
\[
\{p_{1,h}^n,p_{2,h}^n\}_{n=1}^N
\subset\mathcal X_h\times\mathcal X_h.
\]
Since the state equations are semi-implicit, the values of the adjoint variables at $t_N$ are determined by the transpose of the last discrete state step. Therefore, we consider the following backward linear and decoupled scheme:

\begin{itemize}
\item \textbf{Initialization:} Compute $p_{1,h}^N\in\mathcal{X}_h,$ and $p_{2,h}^N\in\mathcal{X}_h$ by solving
\[
\begin{cases}
    (p_{2,h}^N,\overline{\sigma}_h)^h
    +\Delta t D_\sigma(\nabla p_{2,h}^N,\nabla\overline{\sigma}_h)
    +\Delta t\gamma(p_{2,h}^N,\overline{\sigma}_h)^h
    +\Delta t A_{ox}
    \left(
    \dfrac{u_h^N}{k_{ox}+\POS{\sigma_h^{N-1}}}p_{2,h}^N,
    \overline{\sigma}_h
    \right)^h\\
    \hspace{1.5cm}
    =\dfrac{\Delta t}{2}\omega_N
    \bigl(k_{2,h}^N(\sigma_h^N-\sigma_{Q,h}^N),\overline{\sigma}_h\bigr)
    +\bigl(l_{2,h}(\sigma_h^N-\sigma_{\Omega,h}),\overline{\sigma}_h\bigr),
    \\[0.2cm]
    (p_{1,h}^N,\overline{u}_h)^h
    +\Delta t D_u(\nabla p_{1,h}^N,\nabla\overline{u}_h)
    +\Delta t
    \bigl(
    \rho(\POS{\sigma_h^{N-1}})u_h^{N-1}p_{1,h}^N,
    \overline{u}_h
    \bigr)^h\\
    \hspace{1.5cm}
    +\Delta t
    \bigl(
    \ControlC_h^N\mu(\POS{\sigma_h^{N-1}})p_{1,h}^N,
    \overline{u}_h
    \bigr)^h
    +\Delta t A_{ox}
    \left(
    \dfrac{\sigma_h^N}{k_{ox}+\POS{\sigma_h^{N-1}}}p_{2,h}^N,
    \overline{u}_h
    \right)^h\\
    \hspace{1.5cm}
    -\Delta t\chi\bigl((1-\ControlS_h^N)\sigma_h^{N-1}\nabla\overline{u}_h,
    \nabla p_{2,h}^N\bigr)\\
    \hspace{1.5cm}
    =\dfrac{\Delta t}{2}\omega_N(k_{1,h}^Nu_h^N,\overline{u}_h)
    +(l_{1,h}u_h^N,\overline{u}_h).
\end{cases}
\]
for all $[\overline{\sigma}_h, \overline{u}_h]\in \mathcal{X}_h\times \mathcal{X}_h$. The equation for $p_{2,h}^N$ is solved first, and its solution is then used in the equation for $p_{1,h}^N$.

\item \textbf{Backward time step $n = N-1,\dots,1$:} given the vector $[p_{1,h}^{n+1}, p_{2,h}^{n+1}] \in \mathcal{X}_h \times \mathcal{X}_h$, compute $[p_{1,h}^n, p_{2,h}^n] \in \mathcal{X}_h \times \mathcal{X}_h$ solving the following linear problem
\end{itemize}
\[
\begin{cases}
    (\hat \delta_t p_{2,h}^n, \overline{\sigma}_h)^h + D_\sigma (\nabla p_{2,h}^n, \nabla \overline{\sigma}_h) + \gamma (p_{2,h}^n, \overline{\sigma}_h)^h + A_{ox}\Big(\frac{u_h^n}{k_{ox}+\POS{\sigma_h^{n-1}}}p_{2,h}^n, \overline{\sigma}_h\Big)^h \\
    \hspace{1.5cm}- (\rho'(\POS{\sigma_h^n}){\mathcal H_\varepsilon(\sigma_h^n)}u_h^n(\alpha - u^{n+1}_h)p_{1,h}^{n+1}, \overline{\sigma}_h)^h + (\ControlC^{n+1}_h u_h^{n+1}\mu'(\POS{\sigma_h^n}){\mathcal H_\varepsilon(\sigma_h^n)}p_{1,h}^{n+1}, \overline{\sigma}_h)^h \\
    \hspace{1.5cm}- A_{ox}\left(\frac{u_h^{n+1}\sigma_h^{n+1}{\mathcal H_\varepsilon(\sigma_h^n)}}{(k_{ox}+\POS{\sigma_h^n})^2}p_{2,h}^{n+1}, \overline{\sigma}_h\right)^h - \chi\bigl((1-\ControlS_h^{n+1})\overline{\sigma}_h \nabla u^{n+1}_h, \nabla p_{2,h}^{n+1}\bigr) \\
    \hspace{1.5cm}= \frac{\omega_n}{2}(k_{2,h}^n(\sigma_h^n-\sigma_{Q,h}^n), \overline{\sigma}_h), \\
    (\hat \delta_t p_{1,h}^n, \overline{u}_h)^h + D_u(\nabla p_{1,h}^n, \nabla \overline{u}_h) + (\rho(\POS{\sigma_h^{n-1}})u_h^{n-1}p_{1,h}^n, \overline{u}_h)^h + (\ControlC_h^n \mu(\POS{\sigma_h^{n-1}})p_{1,h}^n, \overline{u}_h)^h \\
    \hspace{1.5cm}+ A_{ox}\left(\frac{\sigma_h^n}{k_{ox}+\POS{\sigma_h^{n-1}}}p_{2,h}^n, \overline{u}_h\right)^h - \chi((1-\ControlS_h^n)\sigma_h^{n-1} \nabla \overline{u}_h, \nabla p_{2,h}^n) \\
    \hspace{1.5cm}- (\rho(\POS{\sigma_h^n})(\alpha-u_h^{n+1})p_{1,h}^{n+1}, \overline{u}_h)^h \\
    \hspace{1.5cm}= \frac{\omega_n}{2}(k_{1,h}^nu_h^n, \overline{u}_h).
\end{cases}
\]
for all $[\overline{u}_h, \overline{\sigma}_h] \in\mathcal{X}_h\times \mathcal{X}_h$, and where $\hat \delta_t z_h^n := (z_h^n-z_h^{n+1})/\Delta t$. As in the initialization, the equation for $p_{2,h}^n$ is solved first. Here, $p_{1,h}^n$ and $p_{2,h}^n$ are the discrete adjoint variables associated with the tumor cell density and the oxygen concentration, respectively. As in the continuous case, the adjoint scheme is solved backward in time. Note that it has a unique solution and, like the state scheme, it is decoupled.

\subsection{Derivative of the reduced functional and discrete gradients}
\label{subsec:dto-gradients}

As in Subsection \ref{subsec:dto-controls}, each pair of discrete controls is identified with the vector of its nodal values, $[\ControlC,\ControlS]=\big[\{\ControlC_i^n\},\{\ControlS_i^n\}\big]\in\mathbb R^{MN}\times\mathbb R^{MN}$. For $[\ControlC,\ControlS]$ and $[\bar\ControlC,\bar\ControlS]$ in $\mathbb R^{MN}\times\mathbb R^{MN}$, we introduce the discrete $L^2(Q)$ inner product
\begin{equation}\label{eq:dto-inner-product}
\big([\ControlC,\ControlS],[\bar\ControlC,\bar\ControlS]\big)_{h,\Delta t}:=\Delta t\sum_{n=1}^N\sum_{i=1}^M m_i\,\big(\ControlC_i^n\bar\ControlC_i^n+\ControlS_i^n\bar\ControlS_i^n\big).
\end{equation}
The discrete admissible set of Subsection \ref{subsec:dto-controls}, which is a non-empty, convex and compact subset of $\mathbb R^{2MN}$, can be written as the Cartesian product
\begin{equation}\label{eq:dto-cartesian}
\begin{aligned}
&\mathcal U_{\mathrm{ad}}^{h,\Delta t}=\mathcal K_{\ControlC}\times\mathcal K_{\ControlS},\qquad\mathcal K:=[0,1]^{MN},\\
&\mathcal K_{\ControlC}:=\Big\{\xi\in\mathcal K:\ \Delta t\sum_{n=1}^N\sum_{i=1}^M m_i\,\xi_i^n\leq c_{\max}\Big\},\qquad\mathcal K_{\ControlS}:=\mathcal K.
\end{aligned}
\end{equation}

We define the reduced discrete functional by
\[
\mathcal{J}_{h,\Delta t}(\ControlC,\ControlS) := J_{h,\Delta t} \bigl( u_h(\ControlC,\ControlS), \sigma_h(\ControlC,\ControlS), \ControlC,\ControlS \bigr).
\]
Then, we consider the discrete problem
\begin{equation}\label{eq:dto-OCP}
(P_{h,\Delta t})\qquad\min_{[\ControlC,\ControlS]\in\mathcal U_{\mathrm{ad}}^{h,\Delta t}}\mathcal J_{h,\Delta t}(\ControlC,\ControlS).
\end{equation}
Since $\mathcal U_{\mathrm{ad}}^{h,\Delta t}$ is a non-empty compact set and $\mathcal J_{h,\Delta t}$ is continuous on it, by the Weierstrass theorem, the problem $(P_{h,\Delta t})$ admits at least one global solution.\\

Fix $m \in \{1,\dots,N\}$ and $i\in \{1,\dots,M\}$. Since the initial data do not depend on the controls, all the sensitivities vanish at $n=0$. Consequently, the term with $n=0$ in the trapezoidal rule does not contribute to the derivative. By the chain rule,
\begin{equation}\label{eq:regla_cadena_grad_c}
\begin{split}
\frac{\partial \mathcal{J}_{h,\Delta t}}{\partial\ControlC_i^m} =& \frac{\Delta t}{2}\sum_{n=1}^N\omega_n \left[ (k_{1,h}^nu_h^n,U_{\ControlC,h}^n) +\bigl(k_{2,h}^n(\sigma_h^n-\sigma_{Q,h}^n), \Sigma_{\ControlC,h}^n\bigr) \right]\\
&+(l_{1,h}u_h^N,U_{\ControlC,h}^N) +\bigl(l_{2,h}(\sigma_h^N- \sigma_{\Omega,h}), \Sigma_{\ControlC,h}^N\bigr) +\Delta t(k_{3,h}^m,\varphi_i),
\end{split}
\end{equation}
and
\begin{equation}\label{eq:regla_cadena_grad_s}
\begin{split}
\frac{\partial \mathcal{J}_{h,\Delta t}}{\partial\ControlS_i^m} =& \frac{\Delta t}{2}\sum_{n=1}^N\omega_n \left[ (k_{1,h}^nu_h^n,U_{\ControlS,h}^n) +\bigl(k_{2,h}^n(\sigma_h^n-\sigma_{Q,h}^n), \Sigma_{\ControlS,h}^n\bigr) \right]\\
&+(l_{1,h}u_h^N,U_{\ControlS,h}^N) +\bigl(l_{2,h}(\sigma_h^N-\sigma_{\Omega,h}), \Sigma_{\ControlS,h}^N\bigr) +\Delta t(k_{4,h}^m,\varphi_i).
\end{split}
\end{equation}

The following result shows that the discrete adjoint system eliminates the sensitivities from \eqref{eq:regla_cadena_grad_c} and \eqref{eq:regla_cadena_grad_s}, and provides a closed expression for the discrete reduced gradient.

\begin{prop}[Discrete reduced gradient]\label{prop:dto-gradient}
Let $[\ControlC,\ControlS]\in\mathcal U_{\mathrm{ad}}^{h,\Delta t}$, let $\{[u_h^n,\sigma_h^n]\}_{n=0}^N$ be the solution of the state scheme \eqref{eq:esquema_estados}, and let $\{[p_{1,h}^n,p_{2,h}^n]\}_{n=1}^N$ be the solution of the discrete adjoint system of Subsection \ref{subsec:dto-adjoint}. Then, for all $i=1,\ldots,M$ and $m=1,\ldots,N$,
\begin{align}
&\frac{\partial\mathcal J_{h,\Delta t}}{\partial\ControlC_i^m}=\Delta t\Big[(k_{3,h}^m,\varphi_i)-\big(u_h^m\,\mu([\sigma_h^{m-1}]^{+}_{\varepsilon})\,p_{1,h}^m,\varphi_i\big)^h\Big],\label{eq:dto-gradient-c}\\
&\frac{\partial\mathcal J_{h,\Delta t}}{\partial\ControlS_i^m}=\Delta t\Big[(k_{4,h}^m,\varphi_i)-\chi\big(\varphi_i\,\sigma_h^{m-1}\nabla u_h^m,\nabla p_{2,h}^m\big)\Big].\label{eq:dto-gradient-s}
\end{align}
Consequently, the gradient of $\mathcal J_{h,\Delta t}$ with respect to the inner product \eqref{eq:dto-inner-product} is given componentwise, for $i=1,\ldots,M$ and $n=1,\ldots,N$, by
\begin{equation}\label{eq:dto-riesz}
\begin{aligned}
&\big(\nabla\mathcal J_{h,\Delta t}(\ControlC,\ControlS)\big)_{\ControlC,i}^n=\widehat k_{3,i}^n-u_h^n(a_i)\,\mu\big([\sigma_h^{n-1}(a_i)]^{+}_{\varepsilon}\big)\,p_{1,h}^n(a_i),\\
&\big(\nabla\mathcal J_{h,\Delta t}(\ControlC,\ControlS)\big)_{\ControlS,i}^n=\widehat k_{4,i}^n-\frac{\chi}{m_i}\big(\sigma_h^{n-1}\nabla u_h^n\cdot\nabla p_{2,h}^n,\varphi_i\big),
\end{aligned}
\end{equation}
where $\widehat k_{3,i}^n:=(k_{3,h}^n,\varphi_i)/m_i$ and $\widehat k_{4,i}^n:=(k_{4,h}^n,\varphi_i)/m_i$.
\end{prop}

\begin{proof}
In the two equations of the sensitivity system for $\ControlC$, we take $\overline u_h=p_{1,h}^n$ and $\overline\sigma_h=p_{2,h}^n$, respectively, multiply by $\Delta t$, and sum from $n=1$ to $n=N$. Adding the two resulting equalities, we obtain
\begin{equation}\label{eq:dto-suma-partes}
\begin{split}
&\Delta t\sum_{n=1}^N\Big[(\delta_tU_{\ControlC,h}^n,p_{1,h}^n)^h+D_u(\nabla U_{\ControlC,h}^n,\nabla p_{1,h}^n)+(\delta_t\Sigma_{\ControlC,h}^n,p_{2,h}^n)^h+D_\sigma(\nabla\Sigma_{\ControlC,h}^n,\nabla p_{2,h}^n)\Big]\\
&\quad=\Delta t\sum_{n=1}^N\Big[\big(\rho'(\POS{\sigma_h^{n-1}})\mathcal H_\varepsilon(\sigma_h^{n-1})u_h^{n-1}(\alpha-u_h^n)\Sigma_{\ControlC,h}^{n-1},p_{1,h}^n\big)^h\\
&\qquad+\big(\rho(\POS{\sigma_h^{n-1}})(\alpha-u_h^n)U_{\ControlC,h}^{n-1},p_{1,h}^n\big)^h-\big(\rho(\POS{\sigma_h^{n-1}})u_h^{n-1}U_{\ControlC,h}^n,p_{1,h}^n\big)^h\\
&\qquad-\big(\ControlC_h^nu_h^n\mu'(\POS{\sigma_h^{n-1}})\mathcal H_\varepsilon(\sigma_h^{n-1})\Sigma_{\ControlC,h}^{n-1},p_{1,h}^n\big)^h-\big(\ControlC_h^n\mu(\POS{\sigma_h^{n-1}})U_{\ControlC,h}^n,p_{1,h}^n\big)^h\\
&\qquad-\big(u_h^n\mu(\POS{\sigma_h^{n-1}})\delta_{nm}\varphi_i,p_{1,h}^n\big)^h-\gamma(\Sigma_{\ControlC,h}^n,p_{2,h}^n)^h\\
&\qquad-A_{ox}\Big(\frac{\sigma_h^n}{k_{ox}+\POS{\sigma_h^{n-1}}}U_{\ControlC,h}^n,p_{2,h}^n\Big)^h-A_{ox}\Big(\frac{u_h^n}{k_{ox}+\POS{\sigma_h^{n-1}}}\Sigma_{\ControlC,h}^n,p_{2,h}^n\Big)^h\\
&\qquad+A_{ox}\Big(\frac{u_h^n\sigma_h^n\mathcal H_\varepsilon(\sigma_h^{n-1})}{(k_{ox}+\POS{\sigma_h^{n-1}})^2}\Sigma_{\ControlC,h}^{n-1},p_{2,h}^n\Big)^h+\chi\big((1-\ControlS_h^n)\sigma_h^{n-1}\nabla U_{\ControlC,h}^n,\nabla p_{2,h}^n\big)\\
&\qquad+\chi\big((1-\ControlS_h^n)\Sigma_{\ControlC,h}^{n-1}\nabla u_h^n,\nabla p_{2,h}^n\big)\Big].
\end{split}
\end{equation}
Since $U_{\ControlC,h}^0=0$ and $\Sigma_{\ControlC,h}^0=0$, a summation by parts gives
\[
\Delta t\sum_{n=1}^N(\delta_tU_{\ControlC,h}^n,p_{1,h}^n)^h=(U_{\ControlC,h}^N,p_{1,h}^N)^h+\sum_{n=1}^{N-1}(U_{\ControlC,h}^n,p_{1,h}^n-p_{1,h}^{n+1})^h,
\]
and
\[
\Delta t\sum_{n=1}^N(\delta_t\Sigma_{\ControlC,h}^n,p_{2,h}^n)^h=(\Sigma_{\ControlC,h}^N,p_{2,h}^N)^h+\sum_{n=1}^{N-1}(\Sigma_{\ControlC,h}^n,p_{2,h}^n-p_{2,h}^{n+1})^h.
\]
Moreover, the terms of the right-hand side of \eqref{eq:dto-suma-partes} containing $U_{\ControlC,h}^{n-1}$ and $\Sigma_{\ControlC,h}^{n-1}$ can be reindexed, using again $U_{\ControlC,h}^0=\Sigma_{\ControlC,h}^0=0$, as
\[
\Delta t\sum_{n=1}^N \bigl(\rho(\POS{\sigma_h^{n-1}})(\alpha-u_h^n) U_{\ControlC,h}^{n-1},p_{1,h}^n\bigr)^h=\Delta t\sum_{n=1}^{N-1} \bigl(\rho(\POS{\sigma_h^n})(\alpha-u_h^{n+1}) p_{1,h}^{n+1},U_{\ControlC,h}^n\bigr)^h,
\]
\[
\begin{split}
&\Delta t\sum_{n=1}^N \Bigl( \bigl[ \rho'(\POS{\sigma_h^{n-1}})u_h^{n-1}(\alpha-u_h^n) -\ControlC_h^nu_h^n\mu'(\POS{\sigma_h^{n-1}}) \bigr]\mathcal H_\varepsilon(\sigma_h^{n-1})\Sigma_{\ControlC,h}^{n-1}, p_{1,h}^n \Bigr)^h\\
&\qquad =\Delta t\sum_{n=1}^{N-1} \Bigl( \bigl[ \rho'(\POS{\sigma_h^n})u_h^n(\alpha-u_h^{n+1}) -\ControlC_h^{n+1}u_h^{n+1}\mu'(\POS{\sigma_h^n}) \bigr]\mathcal H_\varepsilon(\sigma_h^n)p_{1,h}^{n+1}, \Sigma_{\ControlC,h}^n \Bigr)^h,
\end{split}
\]
\[
\Delta t\sum_{n=1}^N A_{ox} \left( \frac{u_h^n\sigma_h^n\mathcal H_\varepsilon(\sigma_h^{n-1})}{(k_{ox}+\POS{\sigma_h^{n-1}})^2} \Sigma_{\ControlC,h}^{n-1},p_{2,h}^n \right)^h =\Delta t\sum_{n=1}^{N-1} A_{ox} \left( \frac{u_h^{n+1}\sigma_h^{n+1}\mathcal H_\varepsilon(\sigma_h^n)} {(k_{ox}+\POS{\sigma_h^n})^2}p_{2,h}^{n+1}, \Sigma_{\ControlC,h}^n \right)^h,
\]
\[
\Delta t\sum_{n=1}^N\chi\bigl((1-\ControlS_h^n)\Sigma_{\ControlC,h}^{n-1}\nabla u_h^n,\nabla p_{2,h}^n\bigr)=\Delta t\sum_{n=1}^{N-1}\chi\bigl((1-\ControlS_h^{n+1})\Sigma_{\ControlC,h}^{n}\nabla u_h^{n+1},\nabla p_{2,h}^{n+1}\bigr),
\]
while, by the definition of the Kronecker delta,
\[
\Delta t\sum_{n=1}^N\big(u_h^n\mu(\POS{\sigma_h^{n-1}})\delta_{nm}\varphi_i,p_{1,h}^n\big)^h=\Delta t\big(u_h^m\mu(\POS{\sigma_h^{m-1}})p_{1,h}^m,\varphi_i\big)^h.
\]
Collecting now, in \eqref{eq:dto-suma-partes}, the terms that contain $U_{\ControlC,h}^n$ and $\Sigma_{\ControlC,h}^n$ for $n=1,\ldots,N-1$, and those that contain $U_{\ControlC,h}^N$ and $\Sigma_{\ControlC,h}^N$, and substituting the backward adjoint equations, multiplied by $\Delta t$ and tested with $\overline u_h=U_{\ControlC,h}^n$ and $\overline\sigma_h=\Sigma_{\ControlC,h}^n$ for $n=1,\ldots,N-1$, and the initialization of the adjoint system, tested with $\overline u_h=U_{\ControlC,h}^N$ and $\overline\sigma_h=\Sigma_{\ControlC,h}^N$, we obtain
\[
\begin{split}
0={}&\frac{\Delta t}{2}\sum_{n=1}^N\omega_n
\left[
(k_{1,h}^nu_h^n,U_{\ControlC,h}^n) +\bigl( k_{2,h}^n(\sigma_h^n-\sigma_{Q,h}^n), \Sigma_{\ControlC,h}^n \bigr) \right] +(l_{1,h}u_h^N,U_{\ControlC,h}^N) +\bigl( l_{2,h}(\sigma_h^N-\sigma_{\Omega,h}), \Sigma_{\ControlC,h}^N \bigr)\\
&+\Delta t \bigl( u_h^m\mu(\POS{\sigma_h^{m-1}})p_{1,h}^m,\varphi_i \bigr)^h.
\end{split}
\]
Consequently, all the terms of \eqref{eq:regla_cadena_grad_c} which contain sensitivities add up to $-\Delta t\big(u_h^m\mu(\POS{\sigma_h^{m-1}})p_{1,h}^m,\varphi_i\big)^h$, and substituting this identity into \eqref{eq:regla_cadena_grad_c} we get \eqref{eq:dto-gradient-c}.

For the sensitivity with respect to $\ControlS_i^m$ the argument is identical, the only difference being that the term containing the Kronecker delta now appears in the second equation of the sensitivity system for $\ControlS$ and satisfies
\[
\Delta t\sum_{n=1}^N\chi \bigl( \delta_{nm}\varphi_i\sigma_h^{n-1}\nabla u_h^n, \nabla p_{2,h}^n \bigr)=\Delta t\chi\bigl(\varphi_i\sigma_h^{m-1}\nabla u_h^m,\nabla p_{2,h}^m\bigr).
\]
Repeating the previous procedure, we obtain
\[
\begin{split}
0={}&\frac{\Delta t}{2}\sum_{n=1}^N\omega_n \left[ (k_{1,h}^nu_h^n,U_{\ControlS,h}^n) +\bigl( k_{2,h}^n(\sigma_h^n-\sigma_{Q,h}^n), \Sigma_{\ControlS,h}^n \bigr)
\right] +(l_{1,h}u_h^N,U_{\ControlS,h}^N) +\bigl(
l_{2,h}(\sigma_h^N-\sigma_{\Omega,h}), \Sigma_{\ControlS,h}^N
\bigr)\\
&+\Delta t\chi \bigl( \varphi_i\sigma_h^{m-1}\nabla u_h^m, \nabla p_{2,h}^m \bigr),
\end{split}
\]
and substituting into \eqref{eq:regla_cadena_grad_s} yields \eqref{eq:dto-gradient-s}. Finally, since $I_h(v\varphi_i) = v(a_i)\varphi_i$, we have
\[
(v, \varphi_i)^h = m_i v(a_i) \quad \text{for every } v \in C(\overline \Omega), \qquad (\varphi_i \sigma_h^{n-1} \nabla u_h^n, \nabla p_{2,h}^n) = (\sigma_h^{n-1} \nabla u_h^n \cdot \nabla p_{2,h}^n, \varphi_i).
\]
Hence, by the Riesz representation with respect to \eqref{eq:dto-inner-product}, whose weights are $\Delta t\,m_i$, \eqref{eq:dto-gradient-c} and \eqref{eq:dto-gradient-s} give the expression in \eqref{eq:dto-riesz} for $\nabla\mathcal J_{h,\Delta t}$.
\end{proof}

\subsection[Discrete first-order necessary optimality conditions]{\texorpdfstring{{Discrete first-order necessary optimality conditions}}{Discrete first-order necessary optimality conditions}}
\label{subsec:dto-optimality}

To obtain the first-order necessary optimality conditions for the discrete problem \eqref{eq:dto-OCP}, we proceed in three parts: first, we derive a discrete variational inequality; next, we formulate it component by component; and finally, we incorporate the integral constraint on $\ControlC$ by means of a Lagrange multiplier.

\subsubsection*{{Part 1: discrete variational inequality}}

\begin{lemm}[Discrete variational inequality]\label{lem:dto-vi}
Let $[\ControlC^*,\ControlS^*]=\big[\{\ControlC_i^{n,*}\},\{\ControlS_i^{n,*}\}\big]\in\mathcal U_{\mathrm{ad}}^{h,\Delta t}$ be a local optimal control of $(P_{h,\Delta t})$. Then
\begin{equation}\label{eq:dto-variational-inequality}
\big(\nabla\mathcal J_{h,\Delta t}(\ControlC^*,\ControlS^*),[\ControlC,\ControlS]-[\ControlC^*,\ControlS^*]\big)_{h,\Delta t}\geq0\qquad\text{for all }[\ControlC,\ControlS]\in\mathcal U_{\mathrm{ad}}^{h,\Delta t},
\end{equation}
that is, by defining the two components of $\nabla\mathcal J_{h,\Delta t}(\ControlC^*,\ControlS^*)$ given by \eqref{eq:dto-riesz} as
\begin{equation}\label{eq:dto-nodal-gradients}
g_{\ControlC,i}^{n,*}:=\widehat k_{3,i}^n-u_h^n(a_i)\,\mu\big([\sigma_h^{n-1}(a_i)]^{+}_{\varepsilon}\big)\,p_{1,h}^n(a_i),\qquad g_{\ControlS,i}^{n,*}:=\widehat k_{4,i}^n-\frac{\chi}{m_i}\big(\sigma_h^{n-1}\nabla u_h^n\cdot\nabla p_{2,h}^n,\varphi_i\big),
\end{equation}
for $i=1,\ldots,M$ and $n=1,\ldots,N$, the variational inequality is obtained
\begin{equation}\label{eq:dto-vi-explicit}
\Delta t\sum_{n=1}^N\sum_{i=1}^M m_i\,g_{\ControlC,i}^{n,*}\big(\ControlC_i^n-\ControlC_i^{n,*}\big)+\Delta t\sum_{n=1}^N\sum_{i=1}^M m_i\,g_{\ControlS,i}^{n,*}\big(\ControlS_i^n-\ControlS_i^{n,*}\big)\geq0\qquad\text{for all }[\ControlC,\ControlS]\in\mathcal U_{\mathrm{ad}}^{h,\Delta t},
\end{equation}
where $\{[u_h^n,\sigma_h^n]\}_{n=0}^N$ and $\{[p_{1,h}^n,p_{2,h}^n]\}_{n=1}^N$ are the discrete state and adjoint state associated with $[\ControlC^*,\ControlS^*]$. Furthermore, \eqref{eq:dto-vi-explicit} can be split into two independent inequalities
\begin{equation}\label{eq:dto-vi-split}
\begin{aligned}
&\Delta t\sum_{n=1}^N\sum_{i=1}^M m_i\,g_{\ControlC,i}^{n,*}\big(\xi_i^n-\ControlC_i^{n,*}\big)\geq0\qquad\text{for all }\xi\in\mathcal K_{\ControlC},\\
&\Delta t\sum_{n=1}^N\sum_{i=1}^M m_i\,g_{\ControlS,i}^{n,*}\big(\xi_i^n-\ControlS_i^{n,*}\big)\geq0\qquad\text{for all }\xi\in\mathcal K_{\ControlS}.
\end{aligned}
\end{equation}
\end{lemm}
\begin{proof}
Let $[\ControlC,\ControlS]\in\mathcal U_{\mathrm{ad}}^{h,\Delta t}$, and let us define $q_\theta:=[\ControlC^*,\ControlS^*]+\theta\big([\ControlC,\ControlS]-[\ControlC^*,\ControlS^*]\big)$ for $\theta\in(0,1]$. Note that $q_\theta\in\mathcal U_{\mathrm{ad}}^{h,\Delta t}$, since this set is convex, and $q_\theta\to[\ControlC^*,\ControlS^*]$ as $\theta\to0^+$. Furthermore, since $[\ControlC^*,\ControlS^*]$ is a local optimum, we have $\mathcal J_{h,\Delta t}(q_\theta)\geq\mathcal J_{h,\Delta t}(\ControlC^*,\ControlS^*)$ for $\theta$ small enough. Since $\mathcal J_{h,\Delta t}$ is of class $C^1$ in an open neighbourhood of $\mathcal U_{\mathrm{ad}}^{h,\Delta t}$, dividing by $\theta>0$ and letting $\theta\to0^+$ yields
\[
0\leq\lim_{\theta\to0^+}\frac{\mathcal J_{h,\Delta t}(q_\theta)-\mathcal J_{h,\Delta t}(\ControlC^*,\ControlS^*)}{\theta}=\big(\nabla\mathcal J_{h,\Delta t}(\ControlC^*,\ControlS^*),[\ControlC,\ControlS]-[\ControlC^*,\ControlS^*]\big)_{h,\Delta t}.
\]
Therefore, \eqref{eq:dto-variational-inequality} is proven. The inequality \eqref{eq:dto-vi-explicit} follows from \eqref{eq:dto-inner-product} and \eqref{eq:dto-riesz}. Finally, since $\mathcal U_{\mathrm{ad}}^{h,\Delta t}$ is the Cartesian product \eqref{eq:dto-cartesian}, we have \eqref{eq:dto-vi-split}.
\end{proof}

\subsubsection*{Part 2: component-by-component formulation}

\begin{lemm}\label{lem:dto-projection}
Let $\mathcal C\subset\mathbb R^d$ be a non-empty, closed and convex set, let $\langle\cdot,\cdot\rangle$ be an inner product on $\mathbb R^d$, and let $\operatorname{Proj}_{\mathcal C}$ be the orthogonal projection onto $\mathcal C$ with respect to $\langle\cdot,\cdot\rangle$. For $a\in\mathcal C$ and $r\in\mathbb R^d$, the following statements are equivalent:
\begin{enumerate}[label=(\roman*)]
\item $\langle r,\xi-a\rangle\geq0$ for all $\xi\in\mathcal C$;
\item $a=\operatorname{Proj}_{\mathcal C}(a-\tau r)$ for all $\tau>0$.
\end{enumerate}
\end{lemm}
\begin{proof}
For $y\in\mathbb R^d$, $p=\operatorname{Proj}_{\mathcal C}(y)$ is the unique element of $\mathcal C$ such that $\langle y-p,\xi-p\rangle\leq0$ for all $\xi\in\mathcal C$. With $y=a-\tau r$ and $p=a\in\mathcal C$, this condition reads $-\tau\langle r,\xi-a\rangle\leq0$ for all $\xi\in\mathcal C$, which, since $\tau>0$, is equivalent to (i). As (i) does not depend on $\tau$, both statements are equivalent.
\end{proof}

\begin{remark}\label{rem:dto-box}
When $\mathcal C=\mathcal K=[0,1]^{MN}$ and $\langle\cdot,\cdot\rangle$ is the discrete inner product with mass lumping, $\langle\xi,\eta\rangle=\Delta t\sum_{n=1}^N\sum_{i=1}^M m_i\,\xi_i^n\eta_i^n$, condition (i) of Lemma \ref{lem:dto-projection} can be separated component by component. In fact, setting $\xi$ equal to $a$ except at the component $(i,n)$ and dividing by $\Delta t\,m_i>0$ yields
\[
r_i^n\,(\zeta-a_i^n)\geq0\quad\text{for all }\zeta\in[0,1],\qquad i=1,\ldots,M,\quad n=1,\ldots,N,
\]
and, therefore, $a_i^n=\operatorname{Proj}_{[0,1]}(a_i^n-\tau r_i^n)$ for every $\tau>0$, with $\operatorname{Proj}_{[0,1]}(r):=\min\{\max\{r,0\},1\}$. Equivalently,
\begin{equation}\label{eq:dto-signs}
a_i^n=\begin{cases}0,&\text{if }r_i^n>0,\\1,&\text{if }r_i^n<0,\\\text{any value in }[0,1],&\text{if }r_i^n=0.\end{cases}
\end{equation}
\end{remark}

\subsubsection*{Part 3: existence of the multiplier and optimality conditions}

\begin{theo}[Discrete first-order necessary optimality conditions]\label{theo:dto-optimality}
Let $0<c_{\max}<T|\Omega|$, let $[\ControlC^*,\ControlS^*]\in\mathcal U_{\mathrm{ad}}^{h,\Delta t}$ be a local optimal control of $(P_{h,\Delta t})$, let $\{[u_h^n,\sigma_h^n]\}_{n=0}^N$ and $\{[p_{1,h}^n,p_{2,h}^n]\}_{n=1}^N$ be the associated discrete state and adjoint state, and let $g_{\ControlC}^{*},g_{\ControlS}^{*}\in\mathbb R^{MN}$ be given by \eqref{eq:dto-nodal-gradients}. Then there exists $\lambda^*\in\mathbb R$, with $\lambda^*\geq0$, such that:
\begin{enumerate}[label=(\alph*)]
\item $\displaystyle\lambda^*\Big(\Delta t\sum_{n=1}^N\sum_{i=1}^M m_i\,\ControlC_i^{n,*}-c_{\max}\Big)=0$;
\item for all $i=1,\ldots,M$, $n=1,\ldots,N$, $\zeta\in[0,1]$ and $\tau>0$,
\[
\big(g_{\ControlC,i}^{n,*}+\lambda^*\big)\big(\zeta-\ControlC_i^{n,*}\big)\geq0,\quad\text{or, equivalently,}\quad\ControlC_i^{n,*}=\operatorname{Proj}_{[0,1]}\Big(\ControlC_i^{n,*}-\tau\big(g_{\ControlC,i}^{n,*}+\lambda^*\big)\Big);
\]
\item for all $i=1,\ldots,M$, $n=1,\ldots,N$, $\zeta\in[0,1]$ and $\tau>0$,
\[
g_{\ControlS,i}^{n,*}\big(\zeta-\ControlS_i^{n,*}\big)\geq0,\quad\text{or, equivalently,}\quad\ControlS_i^{n,*}=\operatorname{Proj}_{[0,1]}\big(\ControlS_i^{n,*}-\tau\,g_{\ControlS,i}^{n,*}\big).
\]
\end{enumerate}
Explicitly, in terms of the discrete state and adjoint state, for all $i=1,\ldots,M$ and $n=1,\ldots,N$,
\begin{equation}\label{eq:dto-bangbang-c}
\ControlC_i^{n,*}=\begin{cases}0,&\text{if }u_h^n(a_i)\,\mu\big([\sigma_h^{n-1}(a_i)]^{+}_{\varepsilon}\big)\,p_{1,h}^n(a_i)<\widehat k_{3,i}^n+\lambda^*,\\[1mm]1,&\text{if }u_h^n(a_i)\,\mu\big([\sigma_h^{n-1}(a_i)]^{+}_{\varepsilon}\big)\,p_{1,h}^n(a_i)>\widehat k_{3,i}^n+\lambda^*,\\[1mm]\text{any value in }[0,1],&\text{if }u_h^n(a_i)\,\mu\big([\sigma_h^{n-1}(a_i)]^{+}_{\varepsilon}\big)\,p_{1,h}^n(a_i)=\widehat k_{3,i}^n+\lambda^*,\end{cases}
\end{equation}
\begin{equation}\label{eq:dto-bangbang-s}
\ControlS_i^{n,*}=\begin{cases}0,&\text{if }\chi\big(\sigma_h^{n-1}\nabla u_h^n\cdot\nabla p_{2,h}^n,\varphi_i\big)<(k_{4,h}^n,\varphi_i),\\[1mm]1,&\text{if }\chi\big(\sigma_h^{n-1}\nabla u_h^n\cdot\nabla p_{2,h}^n,\varphi_i\big)>(k_{4,h}^n,\varphi_i),\\[1mm]\text{any value in }[0,1],&\text{if }\chi\big(\sigma_h^{n-1}\nabla u_h^n\cdot\nabla p_{2,h}^n,\varphi_i\big)=(k_{4,h}^n,\varphi_i).\end{cases}
\end{equation}
\end{theo}
\begin{proof}
\textit{Step 1 (the multiplier).} By Lemma \ref{lem:dto-vi}, the two inequalities \eqref{eq:dto-vi-split} hold. We apply Lemma~\ref{teo:luenberger} below with
\[
\begin{gathered}
X:=\mathbb R^{MN},\qquad\mathcal C:=\mathcal K=[0,1]^{MN},\\
f(\xi):=\Delta t\sum_{n=1}^N\sum_{i=1}^M m_i\,g_{\ControlC,i}^{n,*}\,\xi_i^n,\qquad G(\xi):=\Delta t\sum_{n=1}^N\sum_{i=1}^M m_i\,\xi_i^n-c_{\max}.
\end{gathered}
\]
Indeed, $\mathcal K$ is convex; $f$ is linear and $G$ is affine, so both are convex real-valued functionals on $\mathcal K$; the null vector $\xi_1:=0\in\mathcal K$ satisfies $G(\xi_1)=-c_{\max}<0$, because $c_{\max}>0$; and $\mathfrak m:=\inf\{f(\xi):\ \xi\in\mathcal K,\ G(\xi)\leq0\}$, which equals $\inf_{\xi\in\mathcal K_{\ControlC}}f(\xi)$, is finite, since $f$ is continuous and $\mathcal K_{\ControlC}$ is non-empty and compact. Moreover, the first inequality in \eqref{eq:dto-vi-split} states precisely that $f(\ControlC^*)\leq f(\xi)$ for all $\xi\in\mathcal K_{\ControlC}=\{\xi\in\mathcal K:\ G(\xi)\leq0\}$, so the infimum $\mathfrak m$ is attained at $\ControlC^*$, which satisfies $G(\ControlC^*)\leq0$. Therefore, there exists $\lambda^*\geq0$ such that $\lambda^*G(\ControlC^*)=0$, which is (a), and such that $\ControlC^*$ minimizes $f+\lambda^*G$ on $\mathcal K$, that is,
\begin{equation}\label{eq:dto-lagrangian}
\Delta t\sum_{n=1}^N\sum_{i=1}^M m_i\,\big(g_{\ControlC,i}^{n,*}+\lambda^*\big)\big(\xi_i^n-\ControlC_i^{n,*}\big)\geq0\qquad\text{for all }\xi\in\mathcal K.
\end{equation}
\textit{Step 2 (componentwise formulation).} Inequality \eqref{eq:dto-lagrangian} is condition (i) of Lemma \ref{lem:dto-projection} with $\mathcal C=\mathcal K$, $a=\ControlC^*$ and $r=g_{\ControlC}^{*}+\lambda^*\mathbf 1$. By Remark \ref{rem:dto-box}, it decouples component by component and is equivalent to (b) and to \eqref{eq:dto-bangbang-c}, since $g_{\ControlC,i}^{n,*}+\lambda^*>0$ if and only if $u_h^n(a_i)\mu([\sigma_h^{n-1}(a_i)]^{+}_{\varepsilon})p_{1,h}^n(a_i)<\widehat k_{3,i}^n+\lambda^*$. Applying the same argument to the second inequality in \eqref{eq:dto-vi-split}, with $\mathcal C=\mathcal K_{\ControlS}=\mathcal K$, $a=\ControlS^*$ and $r=g_{\ControlS}^{*}$, and using that, since $m_i>0$, $g_{\ControlS,i}^{n,*}>0$ if and only if $\chi(\sigma_h^{n-1}\nabla u_h^n\cdot\nabla p_{2,h}^n,\varphi_i)<(k_{4,h}^n,\varphi_i)$, we obtain (c) and \eqref{eq:dto-bangbang-s}.
\end{proof}

\begin{remark}[Structure of the discrete optimal controls]\label{rem:dto-bangbang}
Formulas \eqref{eq:dto-bangbang-c}--\eqref{eq:dto-bangbang-s} show that $\ControlC^{n,*}_i$, $\ControlS^{n,*}_i$, take value $0$ or $1$ at every node where the corresponding inequality is strict, that is, the optimal controls have a bang-bang structure, except at the nodes where equality holds, where they can take intermediate values. This structure is induced by the terms $k_3\ControlC$ and $k_4\ControlS$, which are linear in the controls.
\end{remark}

\begin{lemm}[{\cite[Section 8.3, Theorem 1]{luenberger}}]\label{teo:luenberger}
Let $X$ be a linear vector space, let $\mathcal C\subset X$ be a convex set, and let $f,G:\mathcal C\to\mathbb R$ be convex functionals. Assume that there exists $x_1\in\mathcal C$ such that $G(x_1)<0$, and that
\[
\mathfrak m:=\inf\big\{f(x):\ x\in\mathcal C,\ G(x)\leq0\big\}
\]
is finite. Then there exists $\lambda_0\geq0$ such that
\[
\mathfrak m=\inf_{x\in\mathcal C}\big\{f(x)+\lambda_0G(x)\big\}.
\]
Furthermore, if the first infimum $\mathfrak m$ is attained at some $x_0\in\mathcal C$ with $G(x_0)\leq0$, then $x_0$ also attains the second infimum, and $\lambda_0G(x_0)=0$.
\end{lemm}

\section{Numerical simulations}\label{sec4}
This section describes the numerical strategy used to approximate the discrete optimal control problem \eqref{eq:dto-OCP}. We show some numerical simulations, demonstrating the effectiveness of the proposed scheme, and we analyze the effect of the initial control on the computed optimum and the influence of the terms at the final time $T$ in the cost functional.

\subsection{Optimal control algorithm}\label{subsec:num-algorithm}

To approximate the solutions of \eqref{eq:dto-OCP}, we propose a gradient descent type method, namely, the projected gradient method with the Armijo rule \cite{Armijo1966,Hinze2009}. The optimal controls are obtained by building a sequence $\{[\ControlC_k,\ControlS_k]\}_{k\geq0}\subset\mathcal U_{\mathrm{ad}}^{h,\Delta t}$, starting from given initial controls $[\ControlC_0,\ControlS_0]\in\mathcal U_{\mathrm{ad}}^{h,\Delta t}$. This sequence is computed using the following iterative scheme:\\

\noindent
\textbf{Step 1.} Compute $\{[u_{h,k}^n,\sigma_{h,k}^n]\}_{n=0}^N$ by solving the state scheme \eqref{eq:esquema_estados} with the controls $[\ControlC_k,\ControlS_k]$.\\

\noindent
\textbf{Step 2.} Compute $\{[p_{1,h,k}^n,p_{2,h,k}^n]\}_{n=1}^N$ by solving, backward in time, the discrete adjoint system of Subsection \ref{subsec:dto-adjoint} with $[\ControlC_k,\ControlS_k]$ and $\{[u_{h,k}^n,\sigma_{h,k}^n]\}_{n=0}^N$.\\

\noindent
\textbf{Step 3.} Compute the gradient $g_k=[g_{\ControlC,k},g_{\ControlS,k}]:=\nabla\mathcal J_{h,\Delta t}(\ControlC_k,\ControlS_k)$ by using \eqref{eq:dto-riesz}.\\

\noindent
\textbf{Step 4.} Compute the value of the cost functional at the current iterate, $J_k:=\mathcal J_{h,\Delta t}(\ControlC_k,\ControlS_k)$.\\

\noindent
\textbf{Step 5. (Stopping criterion).} Given a tolerance ${\bf tol}>0$ and an integer $\mathcal N\geq2$, the algorithm stops if
\[
|J_{k-j}-J_{k-j-1}|\leq{\bf tol},\qquad j=0,\dots,\mathcal N-2,
\]
that is, if $\mathcal N$ consecutive values of the functional coincide up to the tolerance. Otherwise, go to Step 6.\\

\noindent
\textbf{Step 6. (Projection onto the admissible set).} Given $\tau_0>0$ and $\theta\in(0,1)$, set $\tau_{k,j}=\tau_0\theta^j$ and define, for $j=0,1,\dots$, the tentative controls
\[
\tilde\ControlC^{(j)}:=\ControlC_k-\tau_{k,j}\,g_{\ControlC,k},\qquad\tilde\ControlS^{(j)}:=\ControlS_k-\tau_{k,j}\,g_{\ControlS,k},
\]
and compute their projections $\ControlC^{(j)}:=\operatorname{Proj}_{\mathcal K_{\ControlC}}(\tilde\ControlC^{(j)})$ and $\ControlS^{(j)}:=\operatorname{Proj}_{\mathcal K_{\ControlS}}(\tilde\ControlS^{(j)})$ onto the admissible set. For the pointwise bounds, the projection is the truncation $\operatorname{Proj}_{[0,1]}(r)=\min\{\max\{r,0\},1\}$, applied component by component (see Remark \ref{rem:dto-box}), so that
\[
\ControlS^{(j)}=\operatorname{Proj}_{[0,1]}\big(\tilde\ControlS^{(j)}\big).
\]
In the case of $\ControlC^{(j)}$, we must also apply the integral constraint that defines $\mathcal K_{\ControlC}$ in \eqref{eq:dto-cartesian}. If the truncated control already satisfies this constraint, that is, if
\[
\Delta t\sum_{n=1}^N\sum_{i=1}^M m_i\operatorname{Proj}_{[0,1]}\big(\tilde\ControlC_i^{n,(j)}\big)\leq c_{\max},
\]
then $\ControlC^{(j)}=\operatorname{Proj}_{[0,1]}(\tilde\ControlC^{(j)})$, and no further correction is required. Otherwise, arguing as in the proof of Theorem \ref{theo:dto-optimality}, there exists a multiplier $\bar\lambda>0$ such that
\[
\ControlC^{(j)}=\operatorname{Proj}_{[0,1]}\big(\tilde\ControlC^{(j)}-\bar\lambda\mathbf 1\big)\qquad\text{and}\qquad\Delta t\sum_{n=1}^N\sum_{i=1}^M m_i\operatorname{Proj}_{[0,1]}\big(\tilde\ControlC_i^{n,(j)}-\bar\lambda\big)=c_{\max}.
\]
Since the left-hand side of the last equality is a continuous and non-increasing function of $\bar\lambda$, which is larger than $c_{\max}$ for $\bar\lambda=0$ and vanishes for $\bar\lambda=\max_{i,n}\tilde\ControlC_i^{n,(j)}$, we compute $\bar\lambda$ using the bisection method. This step was based on the results obtained in \cite{Fernandez-RestriccionGlobalControl}.\\

\noindent
\textbf{Step 7. (Armijo rule).} Given $\eta\in(0,1)$, the projected controls of Step 6 are computed for $j=0,1,\dots$ until the following condition holds for the first time:
\[
\mathcal J_{h,\Delta t}\big(\ControlC^{(j)},\ControlS^{(j)}\big)\leq J_k+\eta\,\big(g_k,[\ControlC^{(j)},\ControlS^{(j)}]-[\ControlC_k,\ControlS_k]\big)_{h,\Delta t}.
\]
Then set $[\ControlC_{k+1},\ControlS_{k+1}]=[\ControlC^{(j)},\ControlS^{(j)}]$ and $k\leftarrow k+1$, and repeat Steps 1--7. The algorithm allows at most $j_{\max}$ tentative controls in each iteration; if none of them satisfies this condition, the algorithm stops.

\subsection{Computational setup}\label{subsec:num-setup}

\begin{figure}[!htbp]
\centering\color{blue}
\begin{subfigure}[t]{4.1cm}\centering\includegraphics[width=4cm]{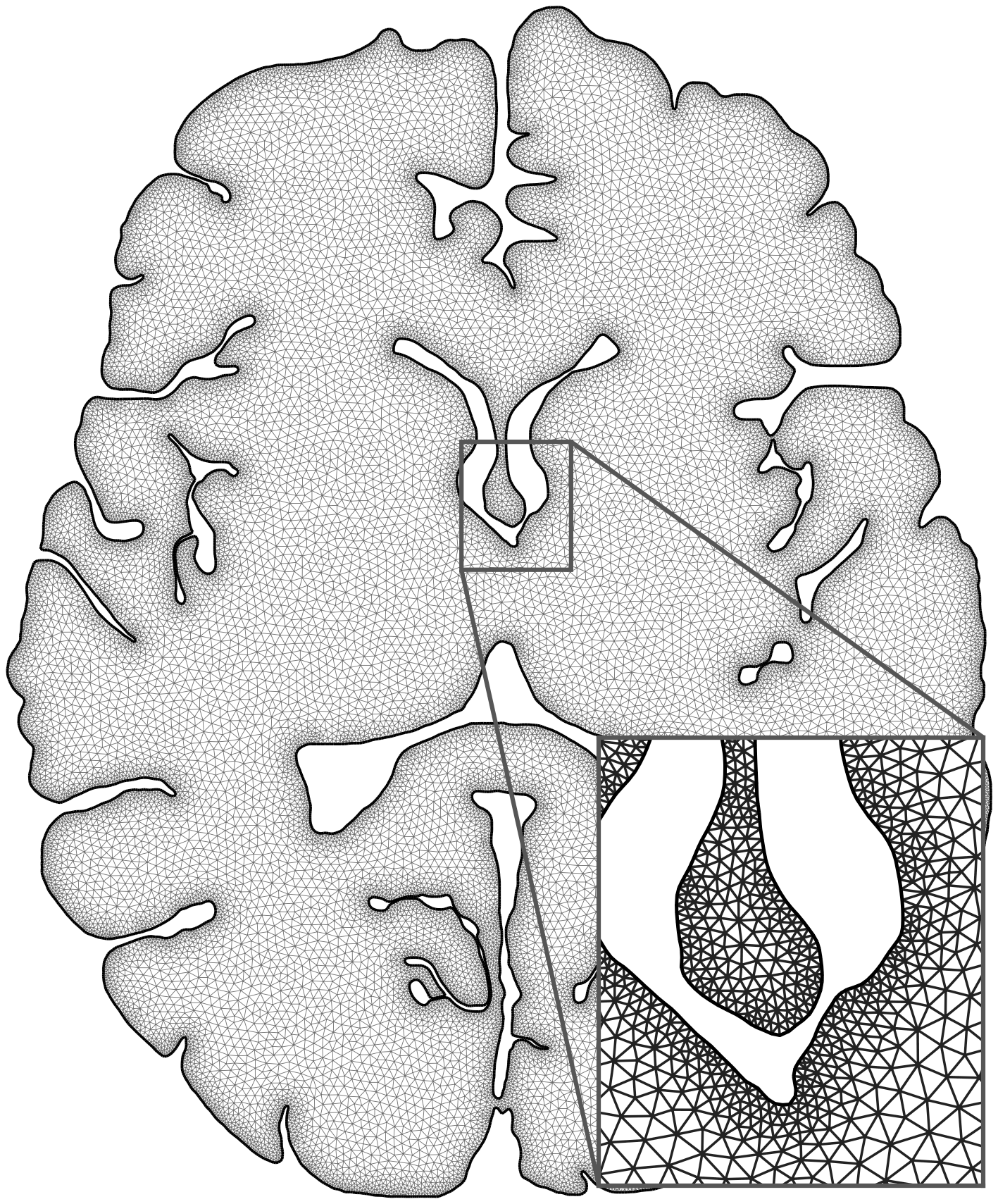}\caption{Domain mesh.}\label{fig:dominio}\end{subfigure}\hfill
\begin{subfigure}[t]{5.2cm}\centering\includegraphics[width=4cm]{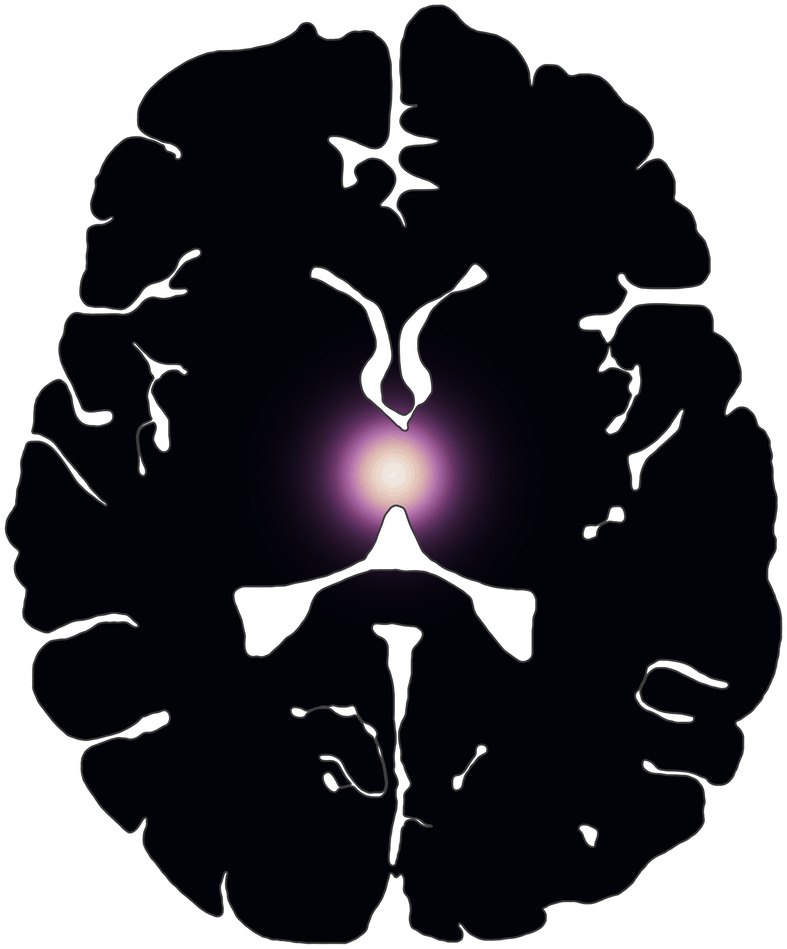}\hspace{1pt}\includegraphics{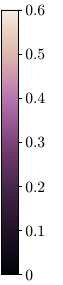}\caption{Initial tumor density.}\label{fig:u0}\end{subfigure}\hfill
\begin{subfigure}[t]{5.2cm}\centering\includegraphics[width=4cm]{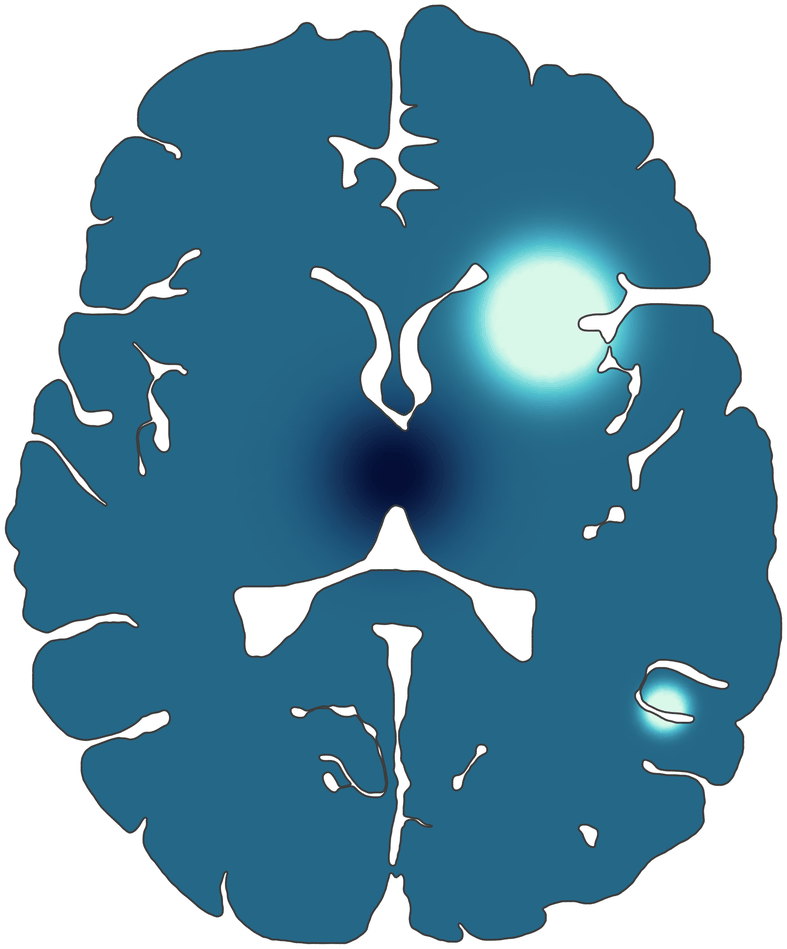}\hspace{1pt}\includegraphics{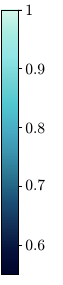}\caption{Initial oxygen concentration.}\label{fig:s0}\end{subfigure}
\caption{Initial settings for the simulations.}
\label{fig:confInitial}
\end{figure}

The numerical simulations are performed on the two-dimensional normalized domain of \cite{ForeroOxytaxis}, with $|\Omega|=1$, representing the axial section of a brain (see Figure \ref{fig:dominio}); this domain was constructed from a radiographic image by extracting its external and internal boundaries, and it excludes the voids of the image. For the temporal discretization, we consider a final time $T=N\Delta t$ with $N=250$ and time step $\Delta t=0.008$; therefore, the total simulated time is $T=2$, and the discrete problem has $2MN\approx1.47\times10^7$ control variables unknowns. In any case, the spatial domain has been designed to approximate a real-world context, without claiming to represent it in full detail. Following \cite{Leo,Leo2}, the brain tissue is treated as a homogeneous medium, with constant diffusion coefficients.

\noindent
We define the initial condition for the tumor density $u$ as a Gaussian distribution localized at the center $(x_c,y_c)\approx(0.661,0.665)$ of the box that contains the domain, whose horizontal and vertical lengths are $L_x\approx1.077$ and $L_y\approx1.302$ (see Figure \ref{fig:u0}). More precisely, setting $w=0.06\min\{L_x,L_y\}$, we consider
\[
u_0(x,y)=0.6\exp\Big(-\frac{(x-x_c)^2+(y-y_c)^2}{2w^2}\Big).
\]
The initial condition for the oxygen $\sigma$ was constructed using $u_0$ and two nearby Gaussians in order to generate nearby gradients (see Figure \ref{fig:s0}), and it is truncated at the level $\beta$, that is,
\[
\begin{split}
\sigma_0(x,y)=\min\Big\{\beta,\ &0.7\beta(1-0.3u_0(x,y))+\beta\exp\Big(-\frac{(x-x_1)^2+(y-y_1)^2}{2(0.8w)^2}\Big)\\
&+\beta\exp\Big(-\frac{(x-x_2)^2+(y-y_2)^2}{2(0.25w)^2}\Big)\Big\},
\end{split}
\]
with $(x_1,y_1)\approx(0.877,0.880)$ and $(x_2,y_2)\approx(1.038,0.339)$. The functions of the model are
\[
\rho(\sigma)=\frac{\hat\rho}{\alpha}\Big(\frac{\sigma}{\beta}+b\Big(1-\frac{\sigma}{\beta}\Big)\Big),\qquad\mu(\sigma)=\frac{\psi\,\sigma}{1+\sigma},
\]
where $\rho$ is the proliferation function of \cite{ForeroOxytaxis}. For $b=1$, the function $\rho$ is constant, and $\rho,\mu$ satisfy the assumptions of Section 2. The parameters used for the state equations are shown in Table \ref{tab:Parametros}, and the parameters of the algorithm are presented in Table \ref{tab:ParametrosArmijo}. The experiments below are in silico tests designed to validate the proposed optimization algorithm and to explore the behavior of the proposed model, rather than to reproduce a specific clinical situation. Selecting these parameters from real patient data presents a different problem, which is beyond the scope of this paper. Therefore, the values in Table \ref{tab:Parametros} were heuristically selected as a reference set to ensure the numerical stability of the differential system, as well as to illustrate the performance of the control algorithm.

\begin{table}[!htbp]
\centering
\begin{minipage}{0.54\textwidth}
\centering
\begin{tabular}{cc|cc}
\hline
\multicolumn{2}{c|}{\textbf{Tumor equation}} & \multicolumn{2}{c}{\textbf{Oxygen equation}} \\ \hline
\textbf{Parameter} & \textbf{Value} & \textbf{Parameter} & \textbf{Value} \\ \hline
$D_u$ & $0.002$ & $D_\sigma$ & $0.02$ \\
$\alpha$ & $1$ & $A_{ox}$ & $0.15$ \\
$\hat\rho$ & $2$ & $k_{ox}$ & $0.1$ \\
$b$ & $1$ & $\beta$ & $1$ \\
$\psi$ & $2$ & $\chi$ & $0.05$ \\
$\varepsilon$ & $0.01$ & $P_{er}S_v$ & $0.1$ \\ \hline
\end{tabular}
\caption{Parameters for the state equations.}
\label{tab:Parametros}
\end{minipage}
\hspace{0.02\textwidth}
\begin{minipage}{0.4\textwidth}
\centering
\begin{tabular}{cc}
\hline
\textbf{Parameter} & \textbf{Value} \\ \hline
$\tau_0$ & $1$ \\
$\theta$ & $0.5$ \\
$\eta$ & $10^{-4}$ \\
$j_{\max}$ & $20$ \\
${\bf tol}$ & $10^{-8}$ \\
$\mathcal N$ & $5$ \\ \hline
\end{tabular}
\caption{Parameters of the algorithm.}
\label{tab:ParametrosArmijo}
\end{minipage}
\end{table}

Finally, for the cost functional, we consider the desired oxygen as the constant capacity $\beta=\sigma_Q=\sigma_\Omega$, and we take constant weights with $k_1=k_2=1$. The remaining weights and the bound $c_{\max}$ are specified in each experiment. We allow a maximum of $2000$ control iterations. In all the runs reported here, the algorithm stopped by the stability criterion of Step 5 before reaching this maximum.\\

The state and adjoint schemes were implemented in FEniCSx (DOLFINx 0.11.0) \cite{Baratta2023}. Each run used a single thread of an AMD EPYC 7542 processor and took between $2.2$ and $3.3$ hours. Moreover, in all the iterates of the $7$ runs reported below we have $0<u_h^n<\alpha$ (the maximum value is $0.921$) and $\sigma_h^n\geq0.388$ at the nodes. In particular, $\sigma_h^n>\varepsilon$, so $[\sigma_h^n]^+_\varepsilon=\sigma_h^n$ and the regularization of Figure \ref{fig:regularizacion} is never activated in these experiments.

\subsection{Experiment 1: independence of the initial control}\label{subsec:num-exp2}

\begin{figure}[!htbp]
\centering
\setlength{\tabcolsep}{1pt}
\resizebox{\textwidth}{!}{%
\begin{tabular}{ccccccc}
& {\footnotesize $\ControlC_0$, $t=0.4$} & {\footnotesize $\ControlC_0$, $t=1.6$} & & {\footnotesize $\ControlS_0$, $t=0.4$} & {\footnotesize $\ControlS_0$, $t=1.6$} & \\
\etiq{Near-tumor discs} & \mapa{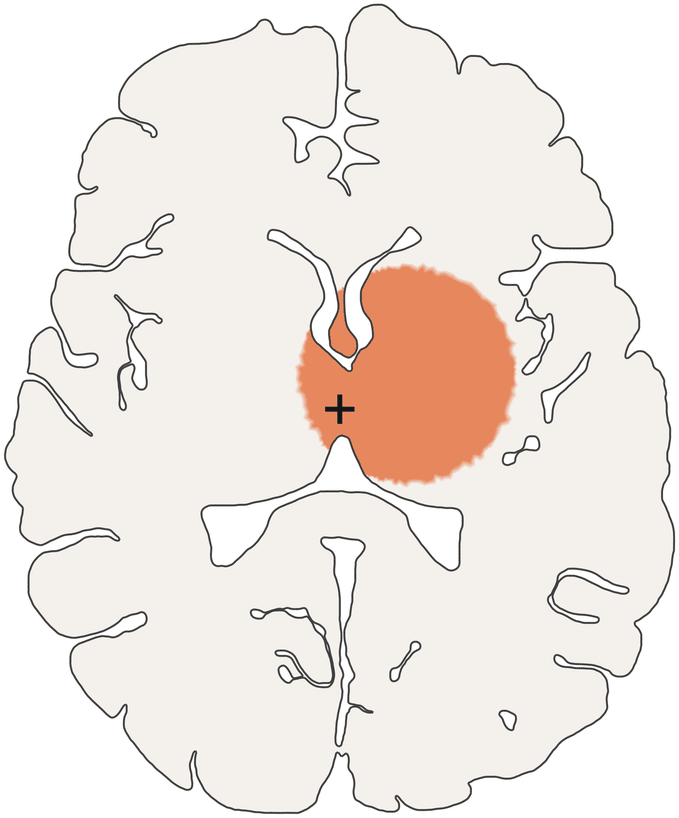} & \mapa{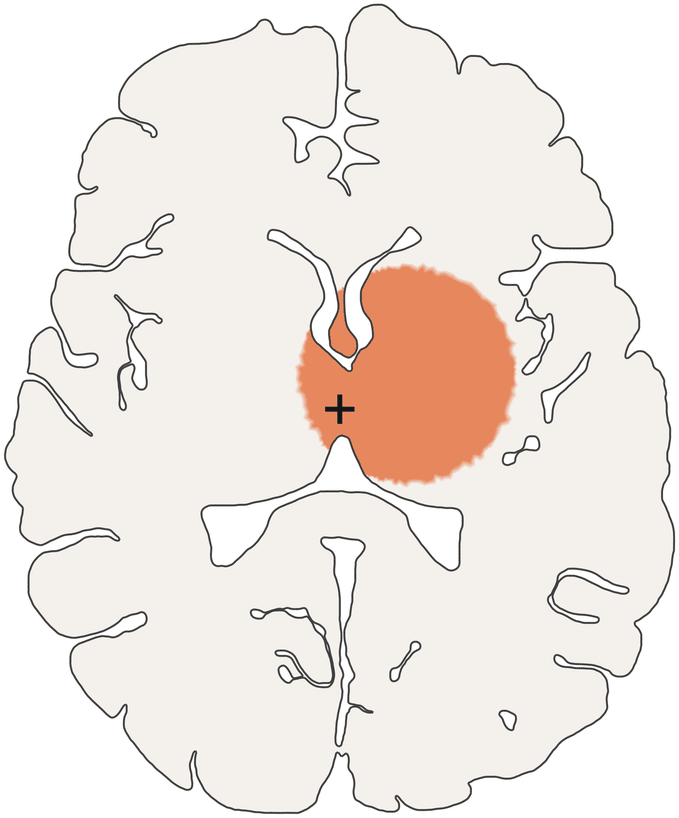} & \barra{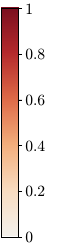} & \mapa{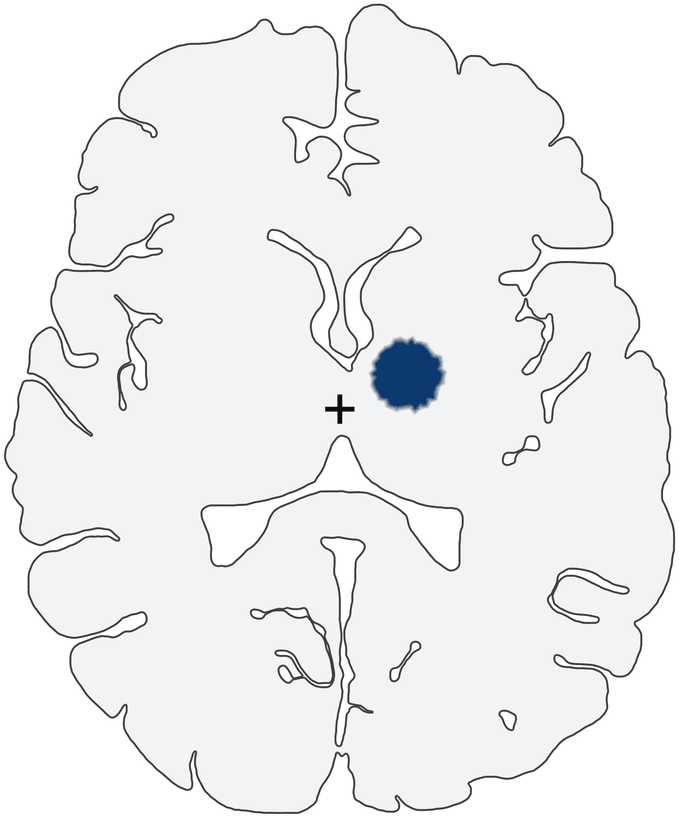} & \mapa{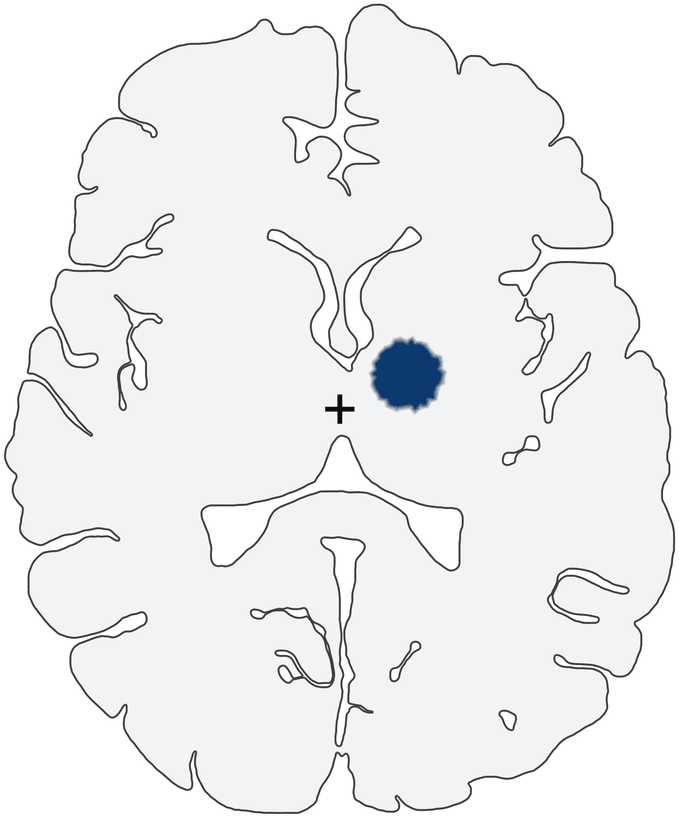} & \barra{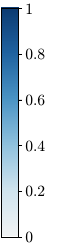} \\
\etiq{Random patches} & \mapa{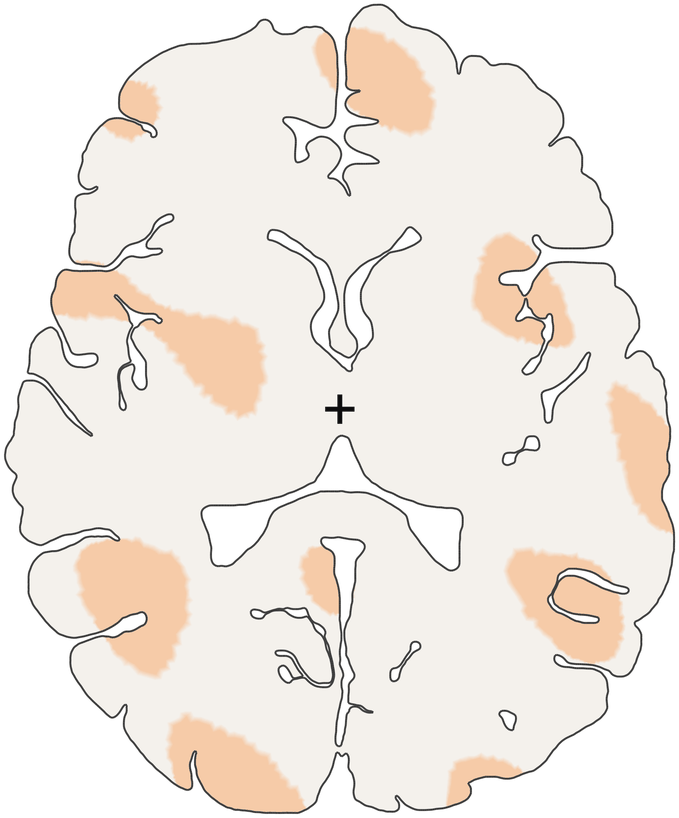} & \mapa{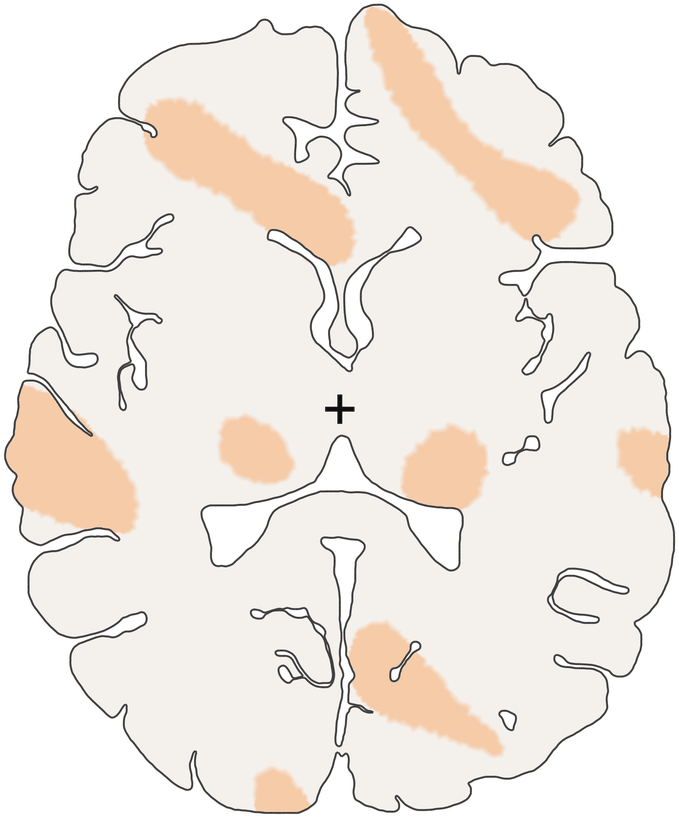} & \barra{barra_c_full} & \mapa{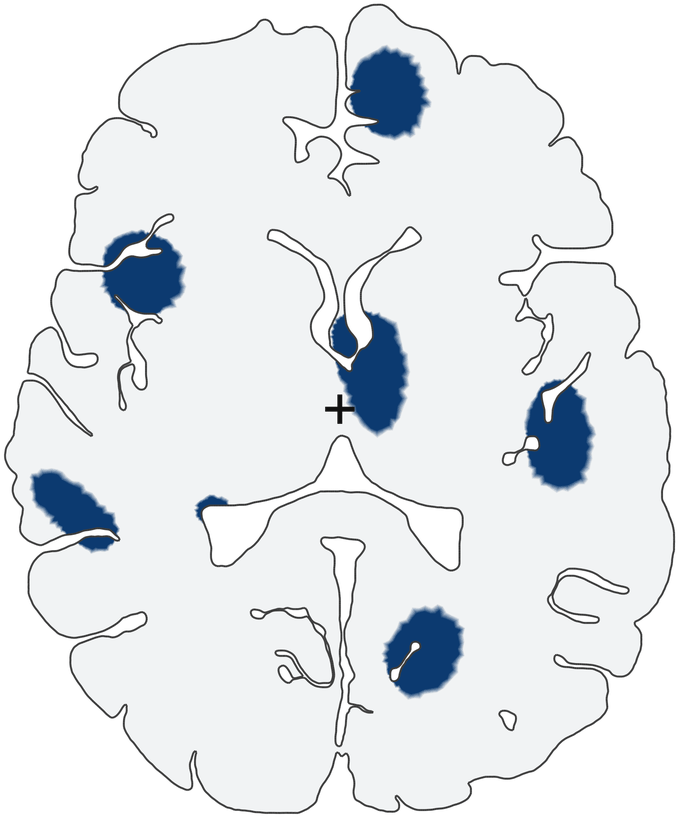} & \mapa{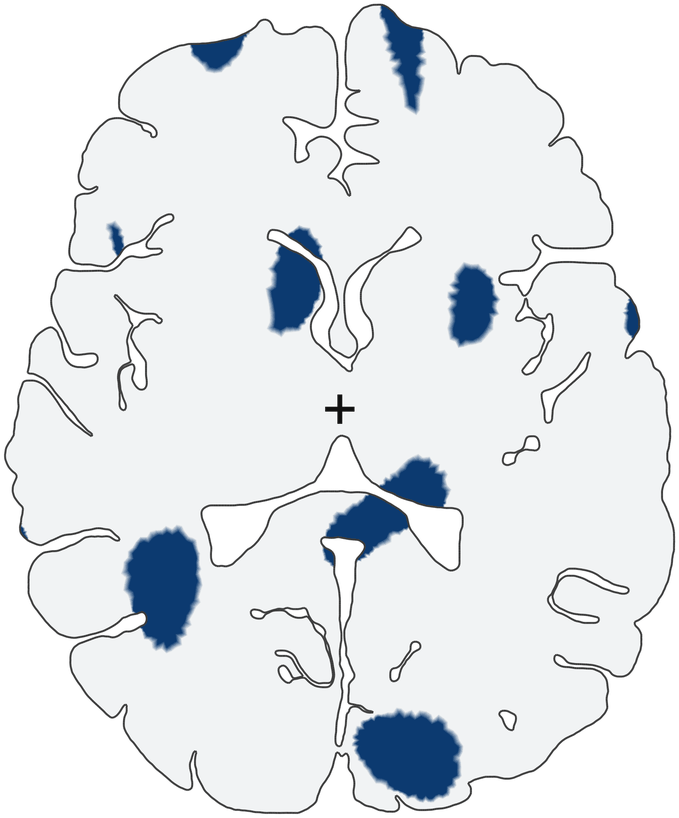} & \barra{barra_s_full} \\
\etiq{Disjoint discs} & \mapa{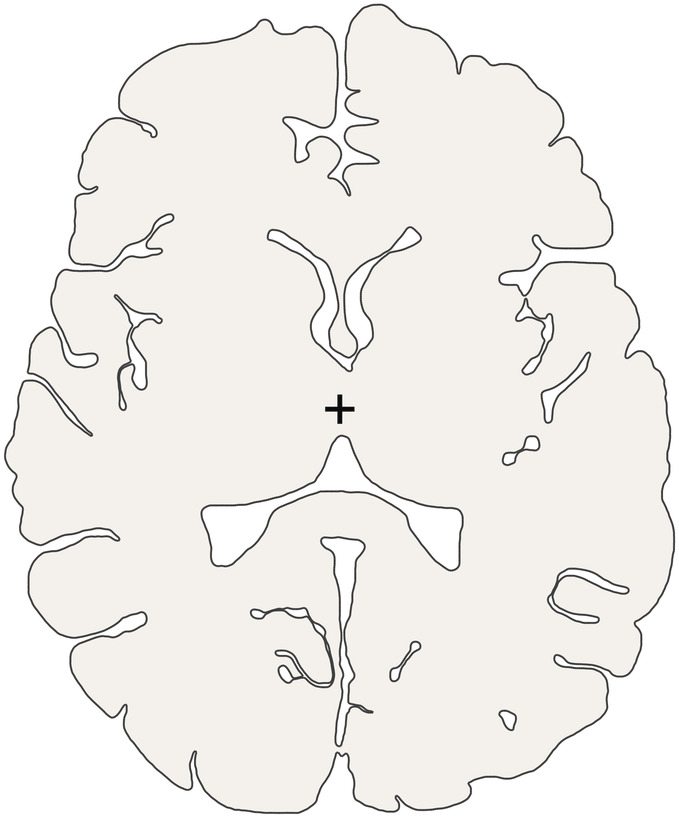} & \mapa{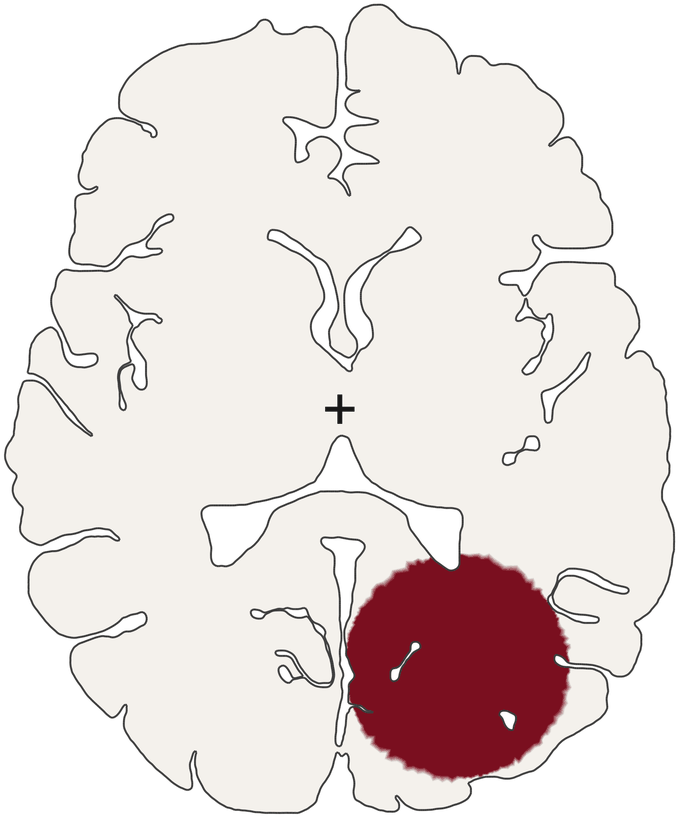} & \barra{barra_c_full} & \mapa{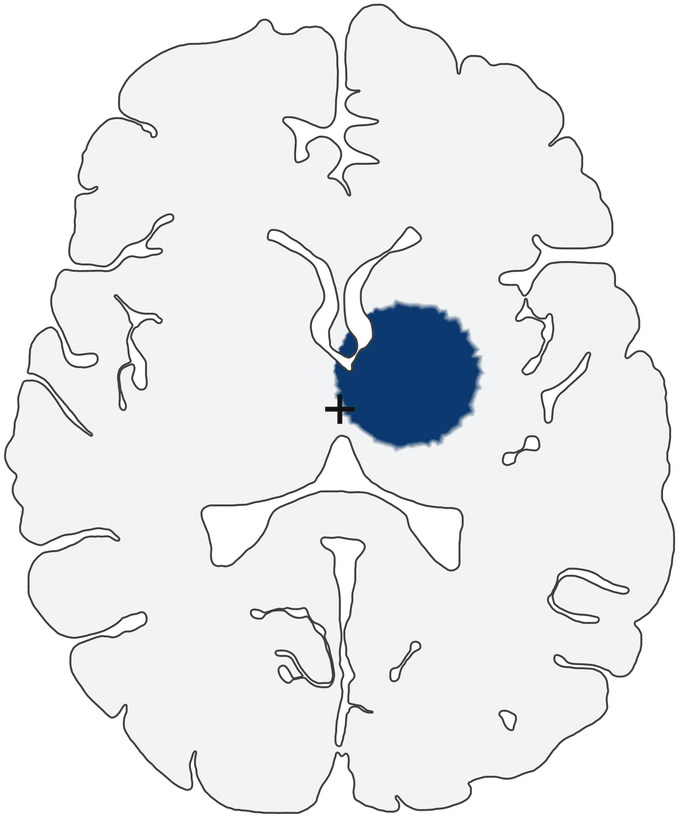} & \mapa{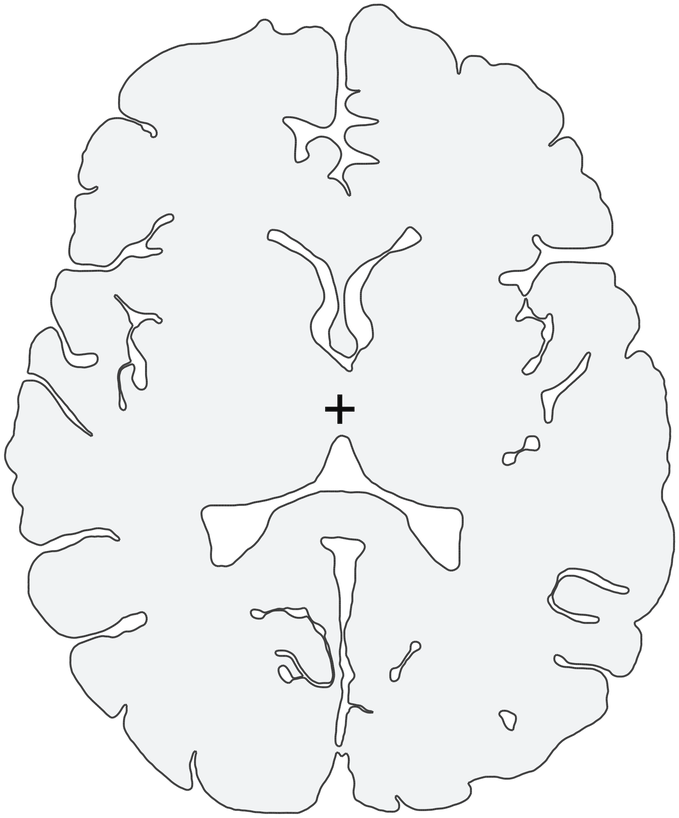} & \barra{barra_s_full} \\
\end{tabular}}
\caption{Nonzero initial controls after the projection onto $\mathcal U_{\mathrm{ad}}^{h,\Delta t}$ for $c_{\max}=0.09$. The cross marks the center of the initial tumor.}
\label{fig:iniciales}
\end{figure}

In this experiment, we analyze the dependence of the computed optimal control on the inital control. We take $k_3=k_4=0.1$, $l_1=l_2=1$ and $c_{\max}=0.09$, and we solve the problem from four initial controls, which are given by characteristic functions in space and time and are projected onto $\mathcal U_{\mathrm{ad}}^{h,\Delta t}$ before starting the algorithm: the zero control, $\ControlC_0=\ControlS_0=0$; the near-tumor discs, in which $\ControlC_0$ and $\ControlS_0$ act on two discs close to the tumor during the whole time interval; the random patches, in which both controls act on random patches that move slowly through the whole brain; and the disjoint discs, in which $\ControlC_0$ acts on a disc far from the tumor only for $t>1.5$, while $\ControlS_0$ acts on a disc close to the tumor only for $t\leq0.5$. Figure \ref{fig:iniciales} shows the three nonzero initial controls, where the projection reduces the values of $\ControlC_0$ in the near-tumor discs and in the random patches.

\begin{table}[p]
\centering\small\setlength{\tabcolsep}{4pt}
\begin{tabular}{ccccc}
\hline
\textbf{Initial control} & $J(\ControlC_0,\ControlS_0)$ & $k^*$ & $J^*$ & $\int_Q\ControlS^*dx\,dt$ \\ \hline
Zero & $0.22917$ & $275$ & $0.15549909$ & $0.04298$ \\
Near-tumor discs & $0.18903$ & $284$ & $0.15549913$ & $0.04293$ \\
Random patches & $0.23990$ & $289$ & $0.15549919$ & $0.04297$ \\
Disjoint discs & $0.23211$ & $281$ & $0.15549916$ & $0.04298$ \\ \hline
\end{tabular}
\caption{Results from the four initial controls, where $k^*$ is the number of iterations. In all of them, $\int_Q\ControlC^*dx\,dt=c_{\max}=0.09$.}
\label{tab:arranques}
\end{table}

\begin{figure}[!htbp]
\centering
\setlength{\tabcolsep}{1pt}
\begin{tabular}{cccccc}
& {\footnotesize $t=0.4$} & {\footnotesize $t=1$} & {\footnotesize $t=1.6$} & {\footnotesize $t=2$} & \\
\etiq{$\ControlC^*$} & \mapa{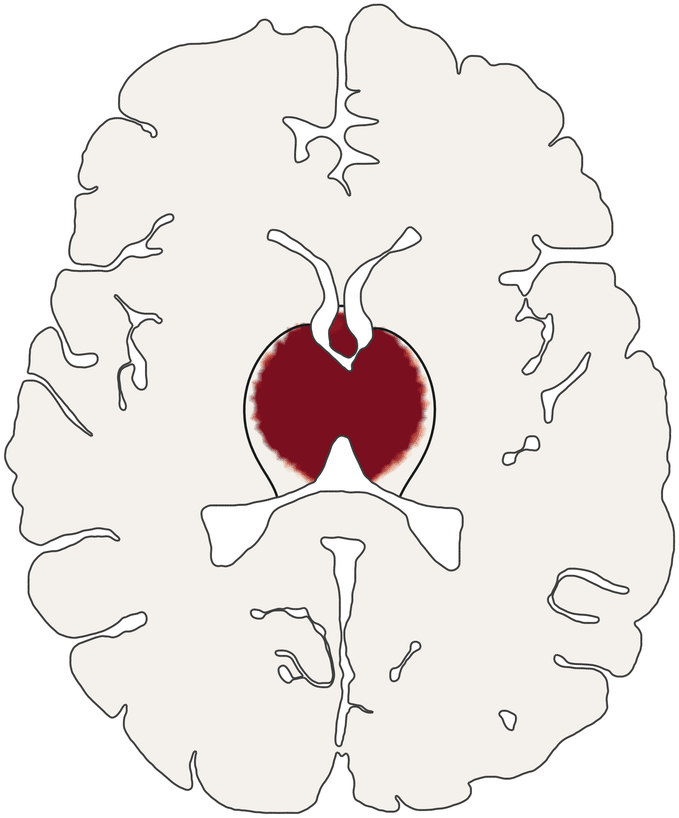} & \mapa{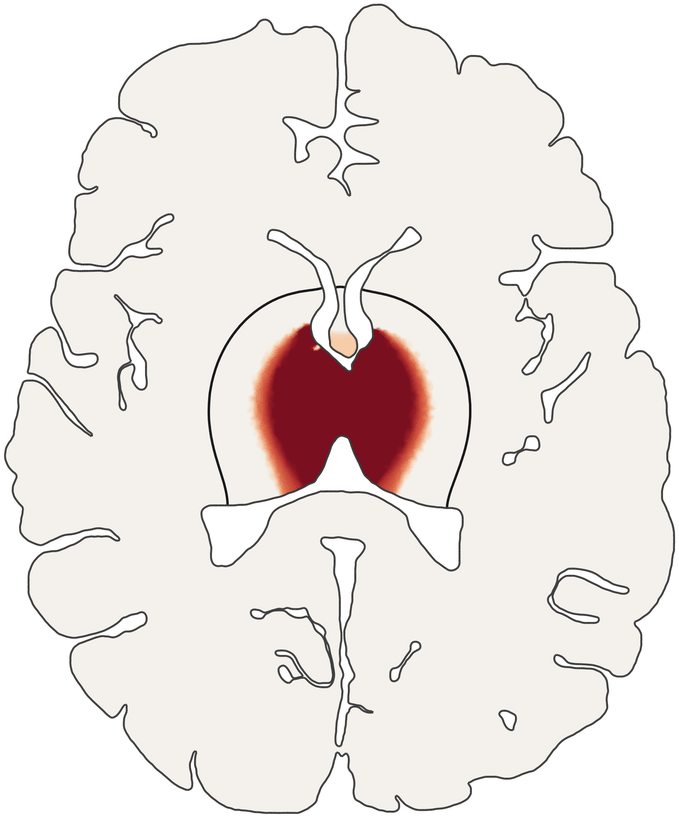} & \mapa{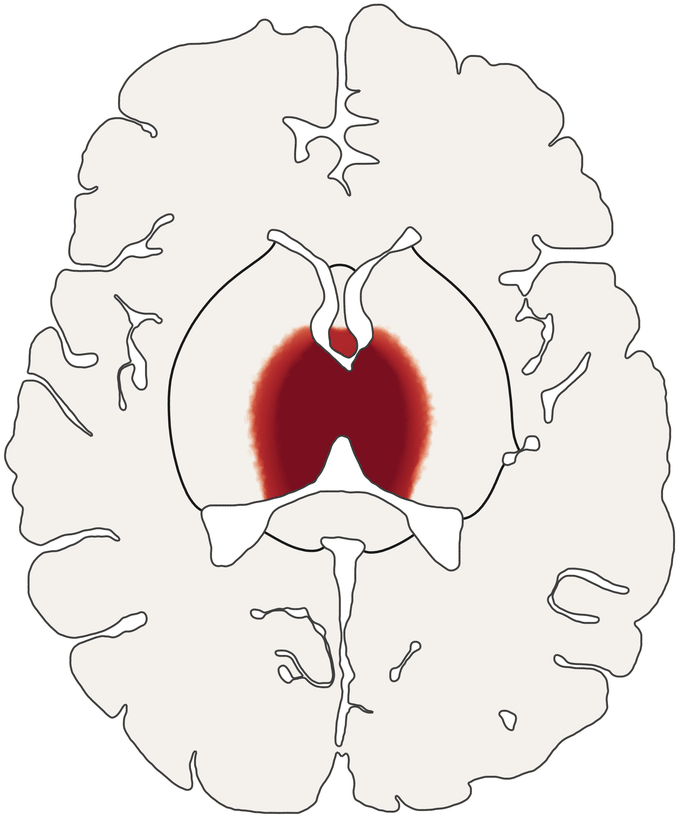} & \mapa{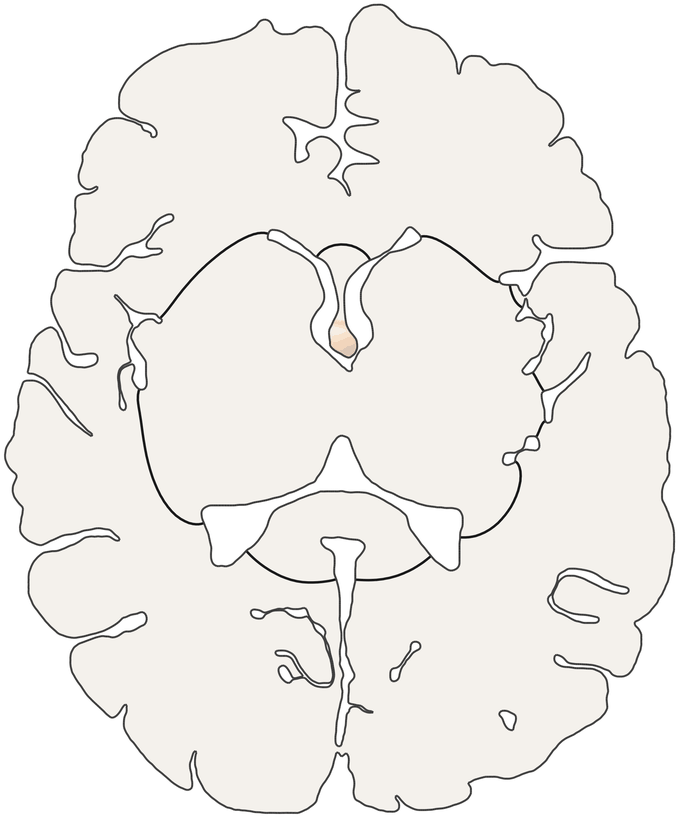} & \barra{barra_c_full} \\
\etiq{$\ControlS^*$} & \mapa{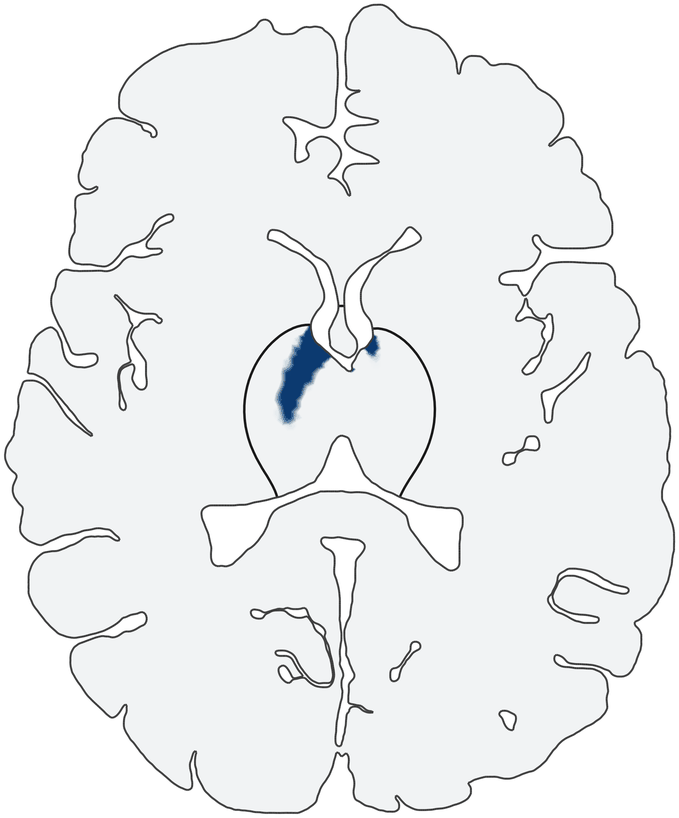} & \mapa{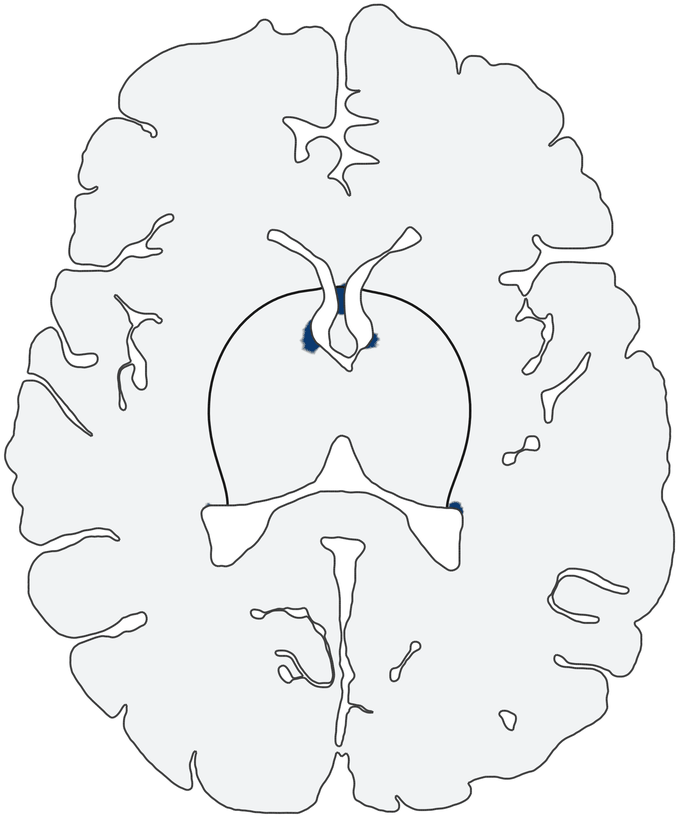} & \mapa{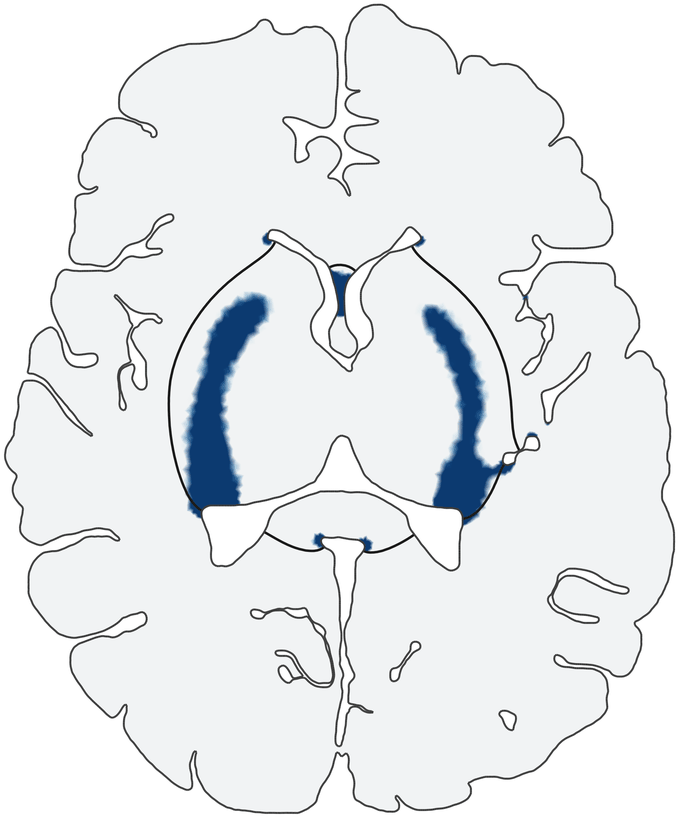} & \mapa{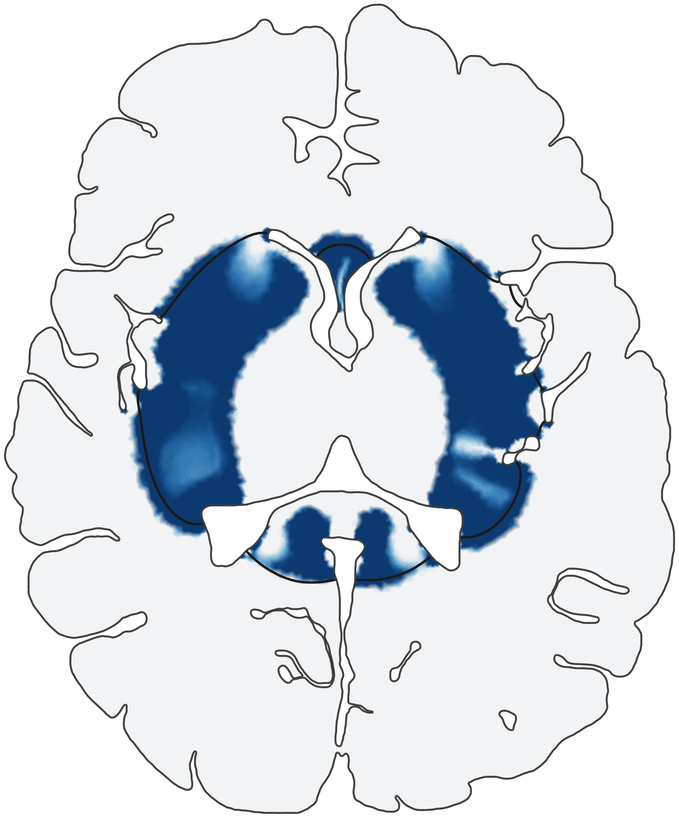} & \barra{barra_s_full} \\
\etiq{$u^*$} & \mapa{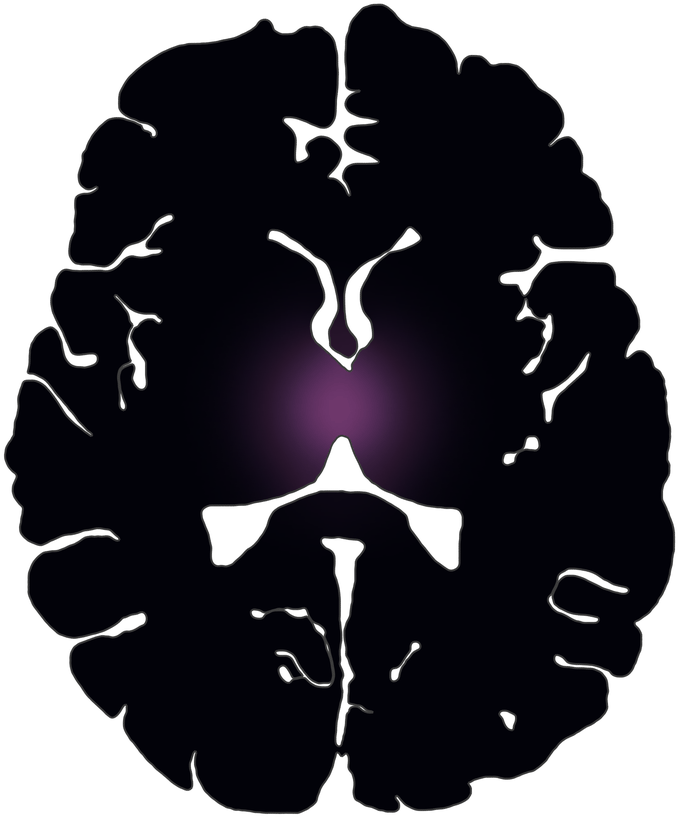} & \mapa{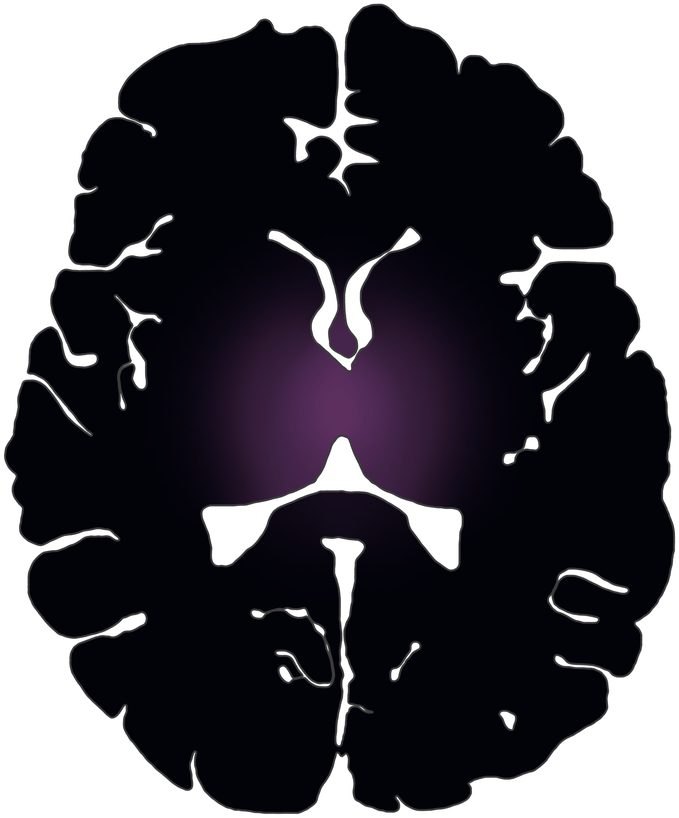} & \mapa{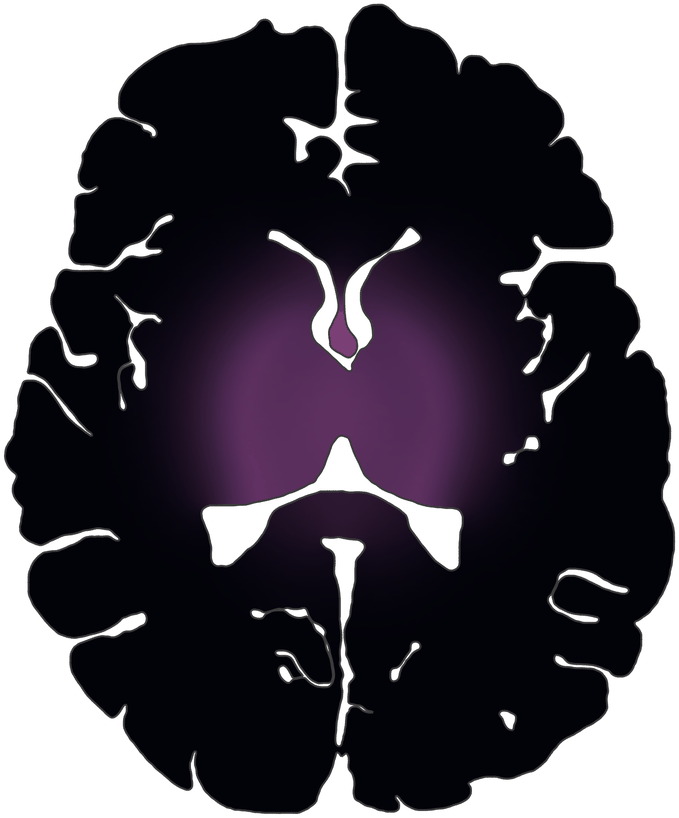} & \mapa{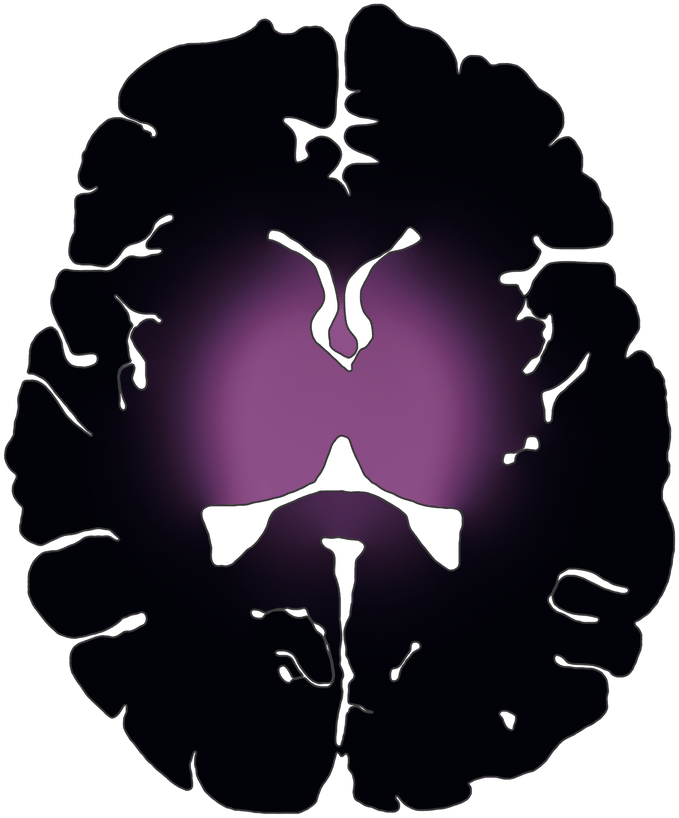} & \barra{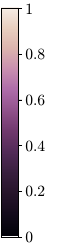} \\
\etiq{$\sigma^*$} & \mapa{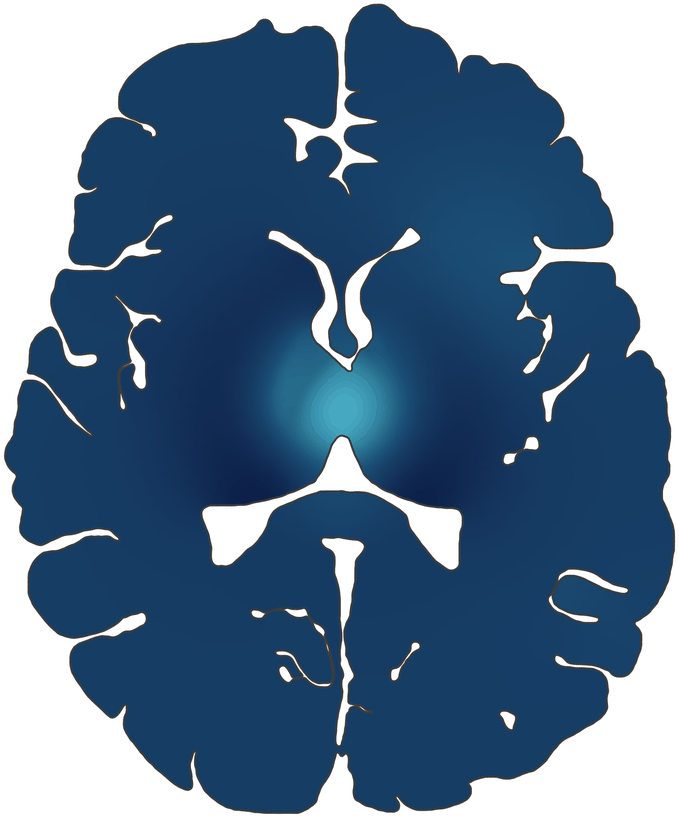} & \mapa{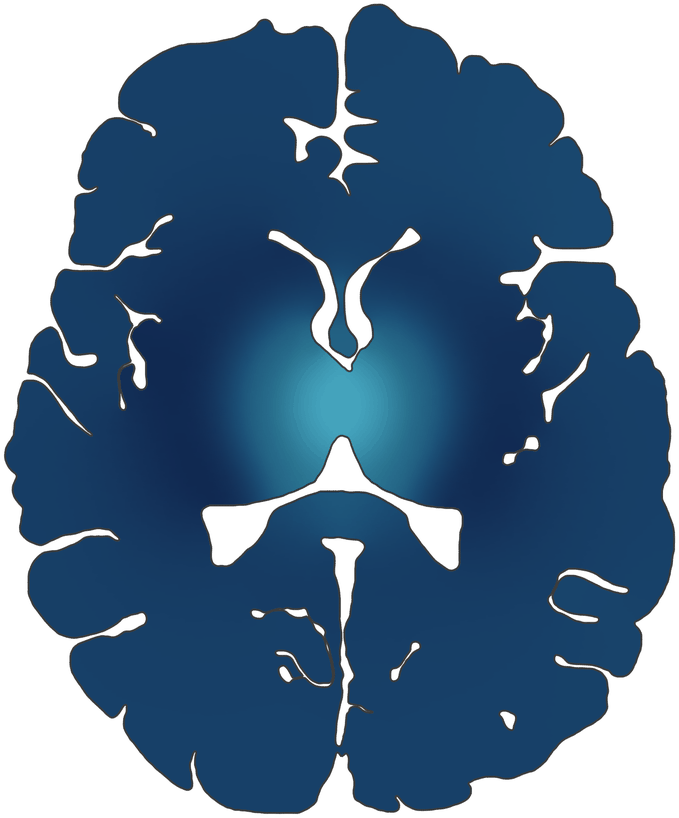} & \mapa{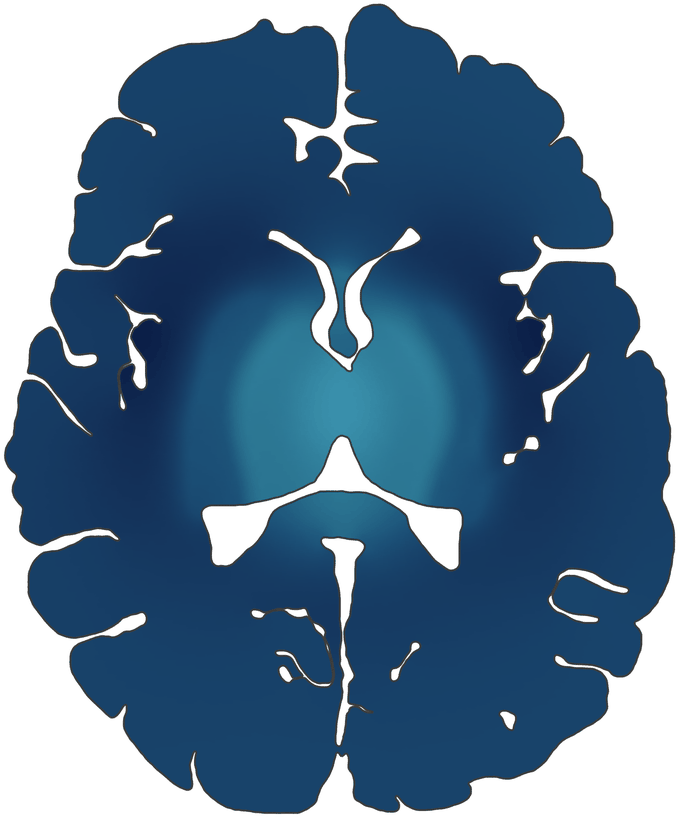} & \mapa{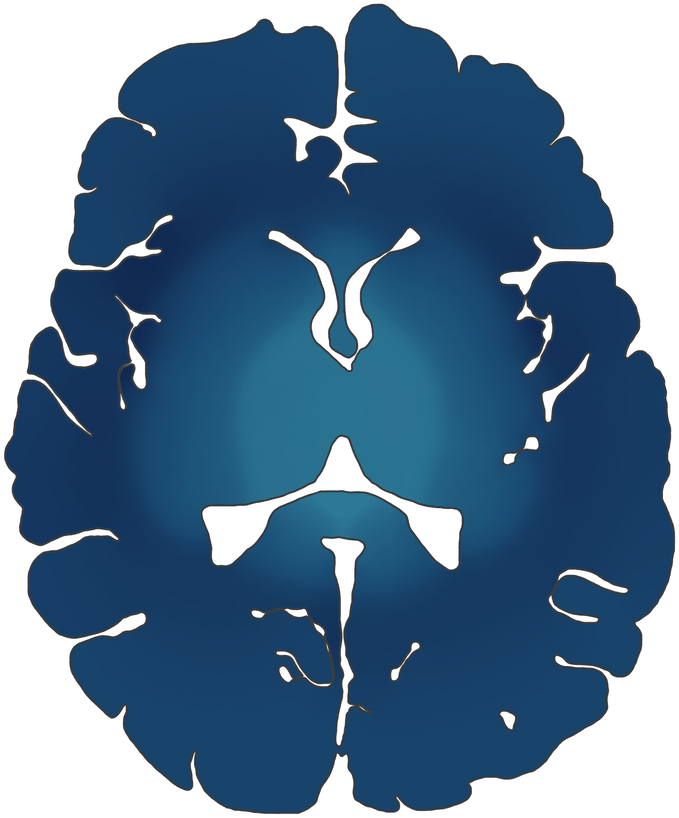} & \barra{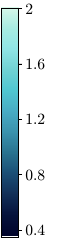} \\
\end{tabular}
\caption{Optimal controls and states obtained from the zero initial control. In the two first rows, the black curve is the level set $u^*=0.1$.}
\label{fig:casoA}
\end{figure}

\begin{figure}[!htbp]
\centering
\begin{subfigure}[b]{0.49\textwidth}\centering
\begin{tikzpicture}\begin{axis}[simuiter, ylabel={$J_k-J^*$}, ymode=log, ymin=5e-8, ymax=0.2, legend pos=north east, xmax=300]
\addplot[curvaI0] table[x=k,y=dJ]{figuras/datos/iter_A_I0.dat};\addlegendentry{Zero}
\addplot[curvaI1] table[x=k,y=dJ]{figuras/datos/iter_A_I1.dat};\addlegendentry{Near-tumor discs}
\addplot[curvaI2] table[x=k,y=dJ]{figuras/datos/iter_A_I2.dat};\addlegendentry{Random patches}
\addplot[curvaI3] table[x=k,y=dJ]{figuras/datos/iter_A_I3.dat};\addlegendentry{Disjoint discs}
\end{axis}\end{tikzpicture}
\caption{Functional, with $J^*=0.15549909$}\label{fig:arr_J}
\end{subfigure}\\[2mm]
\begin{subfigure}[b]{0.49\textwidth}\centering
\begin{tikzpicture}\begin{axis}[simu, ylabel={$\int_\Omega\ControlC^*(t)\,dx$}, ymin=0, ymax=0.09, legend pos=north east, legend columns=2]
\addplot[curvaI0] table[x=t,y=intc]{figuras/datos/perfil_A_I0.dat};\addlegendentry{Zero}
\addplot[curvaI1] table[x=t,y=intc]{figuras/datos/perfil_A_I1.dat};\addlegendentry{Near-tumor discs}
\addplot[curvaI2] table[x=t,y=intc]{figuras/datos/perfil_A_I2.dat};\addlegendentry{Random patches}
\addplot[curvaI3] table[x=t,y=intc]{figuras/datos/perfil_A_I3.dat};\addlegendentry{Disjoint discs}
\end{axis}\end{tikzpicture}
\caption{$\int_\Omega\ControlC^*(t)\,dx$}\label{fig:arr_perfilc}
\end{subfigure}\hfill
\begin{subfigure}[b]{0.49\textwidth}\centering
\begin{tikzpicture}\begin{axis}[simu, ylabel={$\int_\Omega\ControlS^*(t)\,dx$}, ymin=0, ymax=0.18, legend pos=north west]
\addplot[curvaI0] table[x=t,y=ints]{figuras/datos/perfil_A_I0.dat};\addlegendentry{Zero}
\addplot[curvaI1] table[x=t,y=ints]{figuras/datos/perfil_A_I1.dat};\addlegendentry{Near-tumor discs}
\addplot[curvaI2] table[x=t,y=ints]{figuras/datos/perfil_A_I2.dat};\addlegendentry{Random patches}
\addplot[curvaI3] table[x=t,y=ints]{figuras/datos/perfil_A_I3.dat};\addlegendentry{Disjoint discs}
\end{axis}\end{tikzpicture}
\caption{$\int_\Omega\ControlS^*(t)\,dx$}\label{fig:arr_perfils}
\end{subfigure}
\caption{Convergence of the algorithm from the four initial controls (first row), and distribution in time of the computed optimal controls (last row).}
\label{fig:arr_convergencia}
\end{figure}
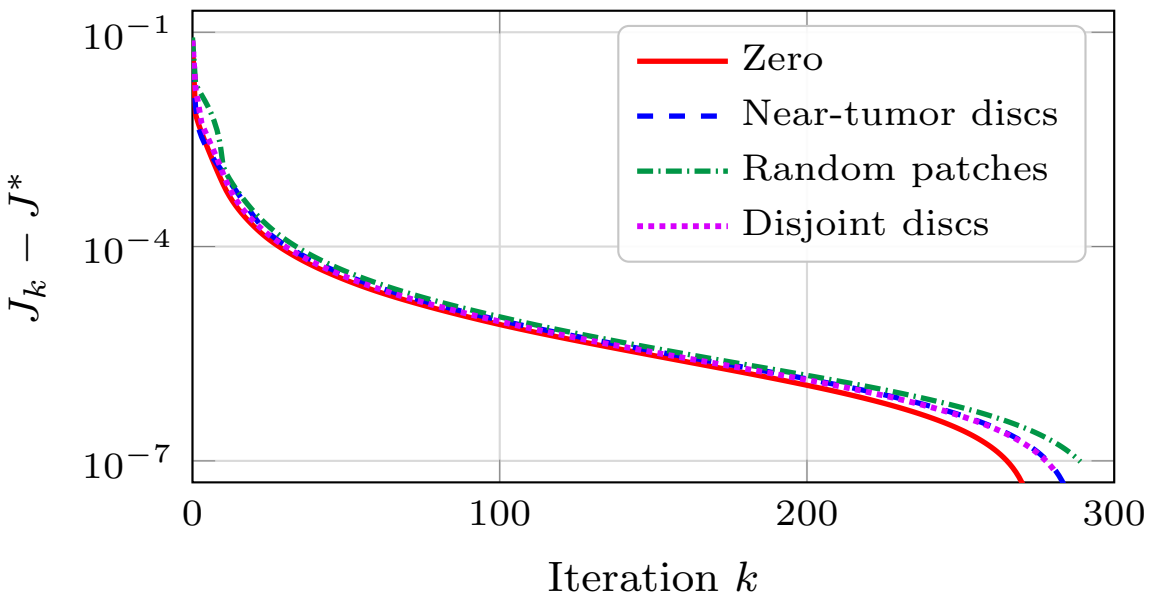
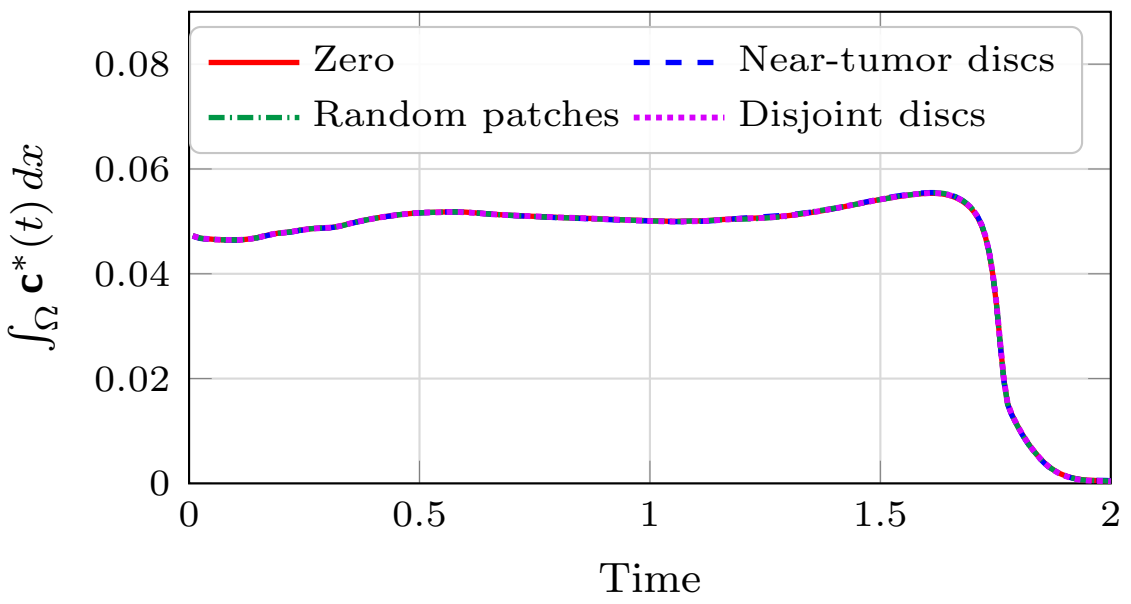
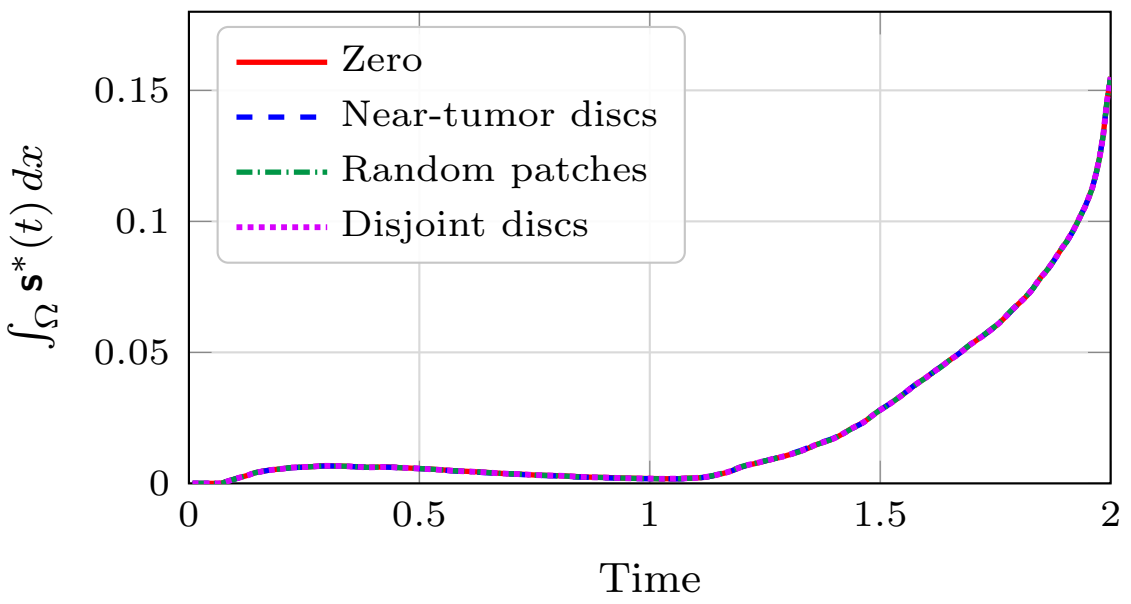

We first describe the solution obtained from the zero initial control, which is displayed in Figure \ref{fig:casoA}. The chemotherapy $\ControlC^*$ takes the value $1$ on a region around the center of the tumor, limited by the internal voids of the domain, with an area close to $0.05$. It is applied during most of the time interval, it decreases quickly after $t\approx1.7$ and it is practically off at $t\approx1.9$ (see Figure \ref{fig:arr_perfilc}). The therapy $\ControlS^*$ acts on a band around the region treated by $\ControlC^*$, in the outer part of the tumor, and it is mainly used at the end of the time interval, since $79\%$ of $\int_Q\ControlS^*dx\,dt$ is applied for $t>1.5$ (see Figure \ref{fig:arr_perfils}). With respect to the uncontrolled case $\ControlC=\ControlS=0$, at $t=T$ the volume decreases from $0.130$ to $0.098$, the maximum of $u$ from $0.92$ to $0.57$ and the maximum of $\sigma$ from $1.98$ to $1.02$, while the cost functional decreases by $32\%$.\\

\begin{figure}[!htbp]
\centering
\setlength{\tabcolsep}{1pt}
\resizebox{\textwidth}{!}{%
\begin{tabular}{ccccccc}
& {\footnotesize $\ControlC^*$, $t=0.4$} & {\footnotesize $\ControlC^*$, $t=1.6$} & & {\footnotesize $\ControlS^*$, $t=0.4$} & {\footnotesize $\ControlS^*$, $t=1.6$} & \\
\etiqz{Zero} & \mapa{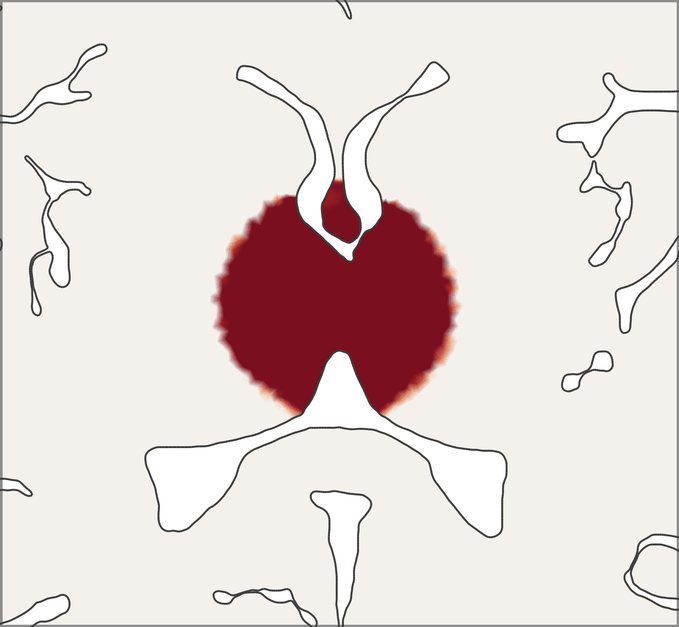} & \mapa{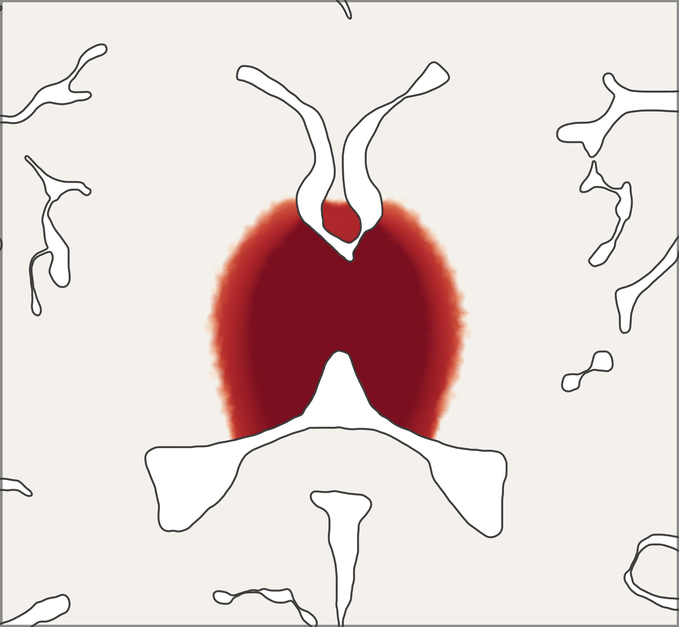} & \barra{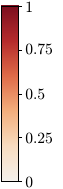} & \mapa{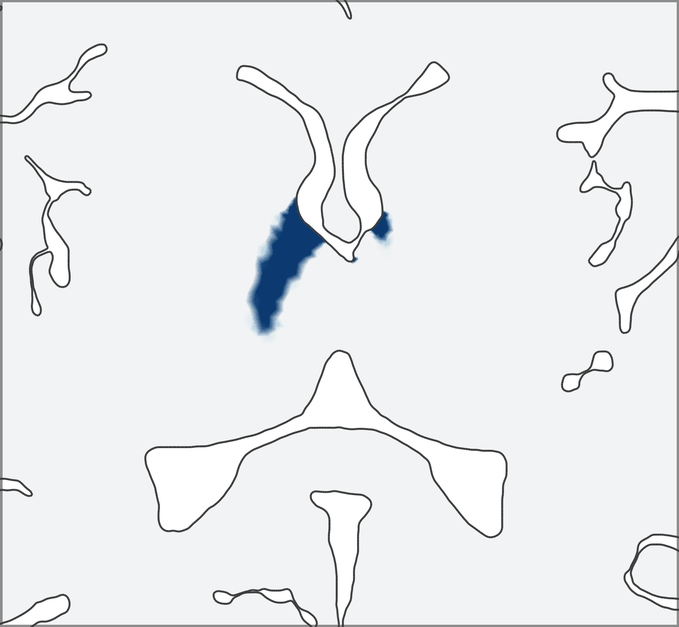} & \mapa{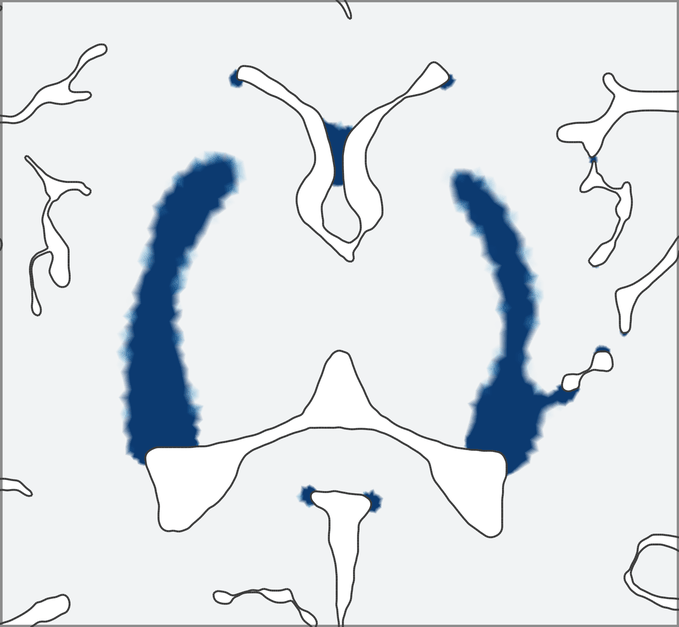} & \barra{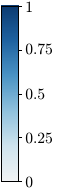} \\
\etiqz{Near-tumor discs} & \mapa{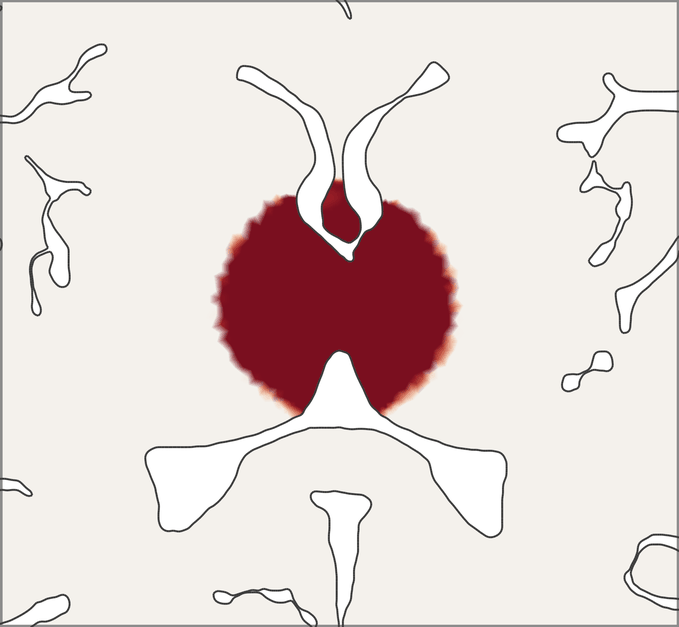} & \mapa{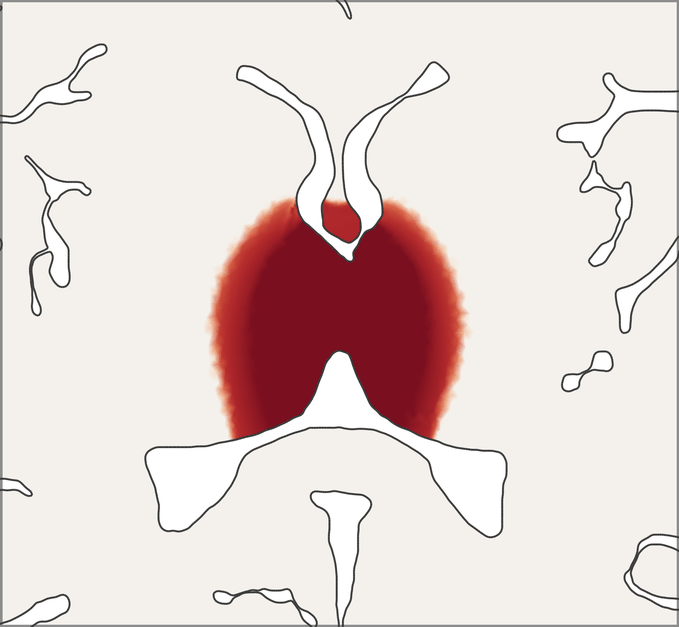} & \barra{barra_c_zoom} & \mapa{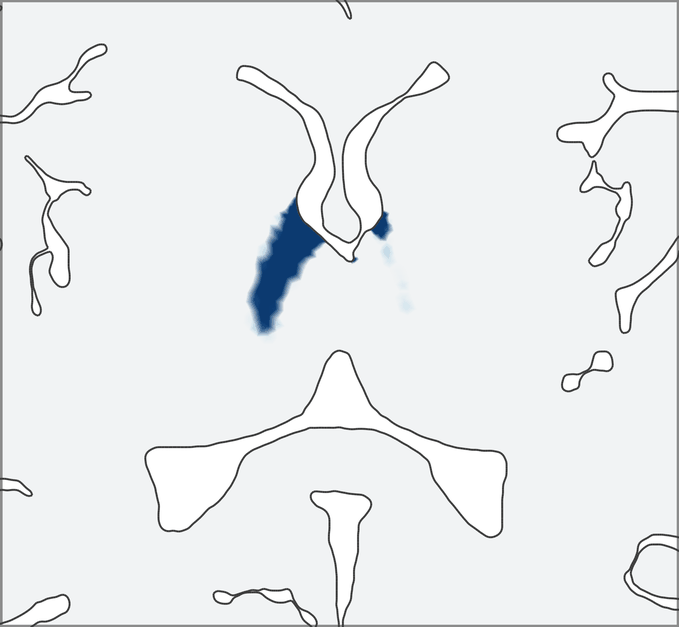} & \mapa{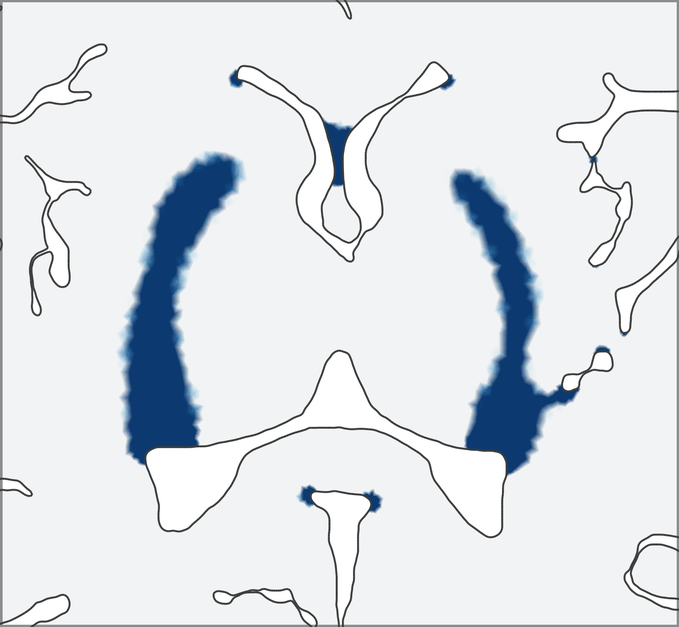} & \barra{barra_s_zoom} \\
\etiqz{Random patches} & \mapa{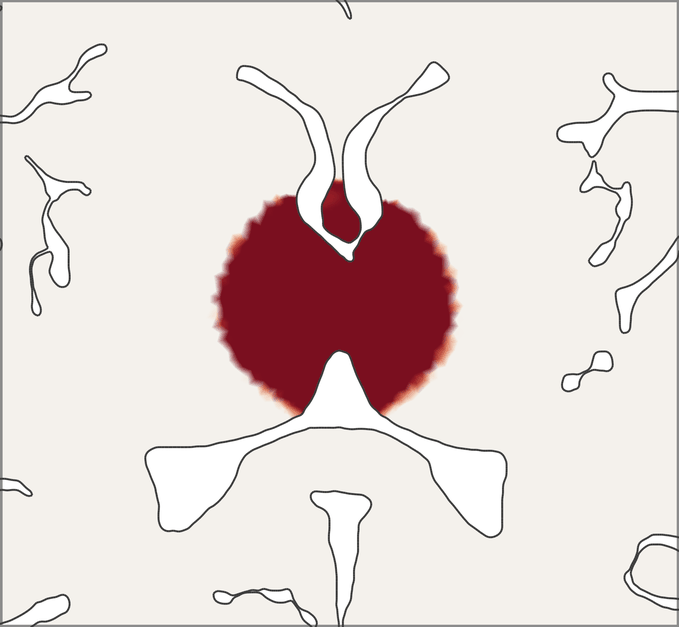} & \mapa{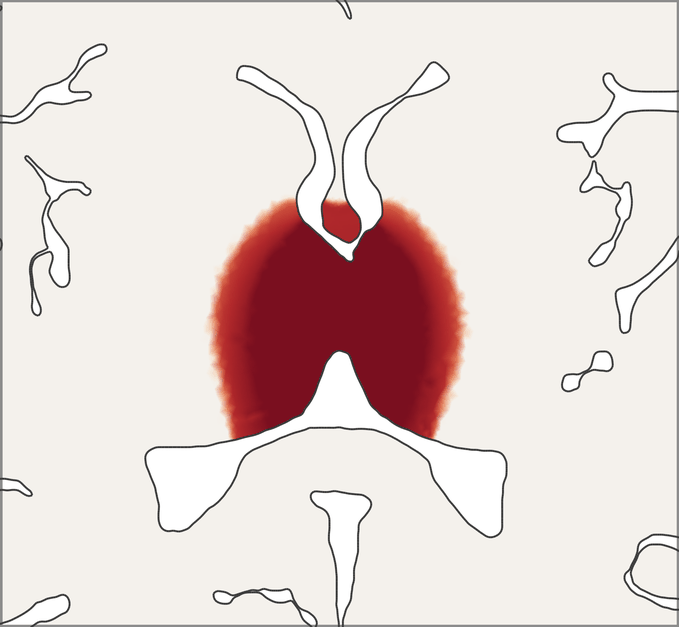} & \barra{barra_c_zoom} & \mapa{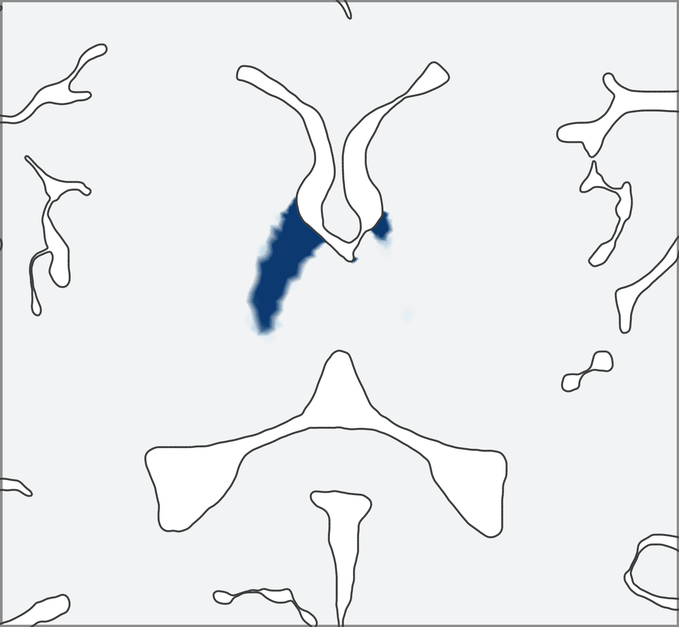} & \mapa{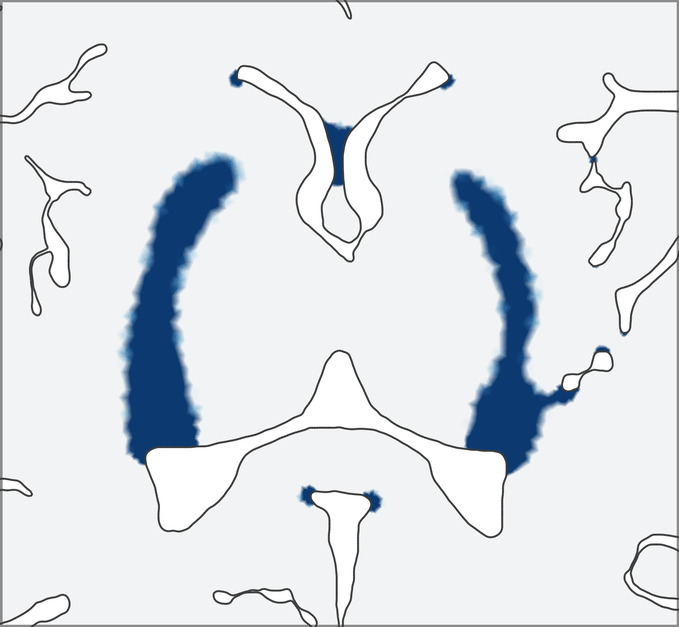} & \barra{barra_s_zoom} \\
\etiqz{Disjoint discs} & \mapa{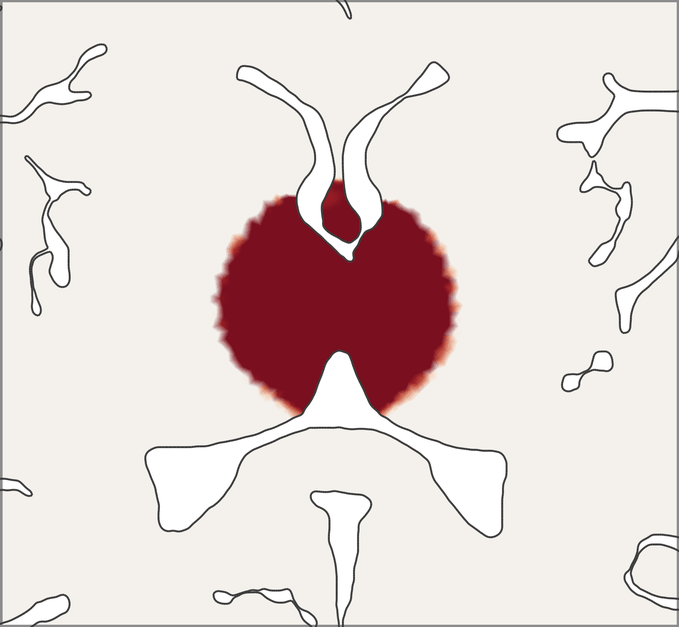} & \mapa{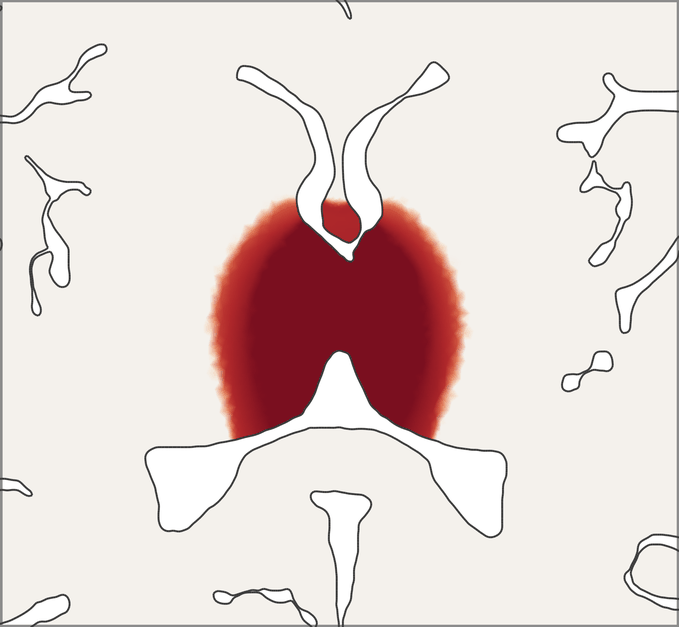} & \barra{barra_c_zoom} & \mapa{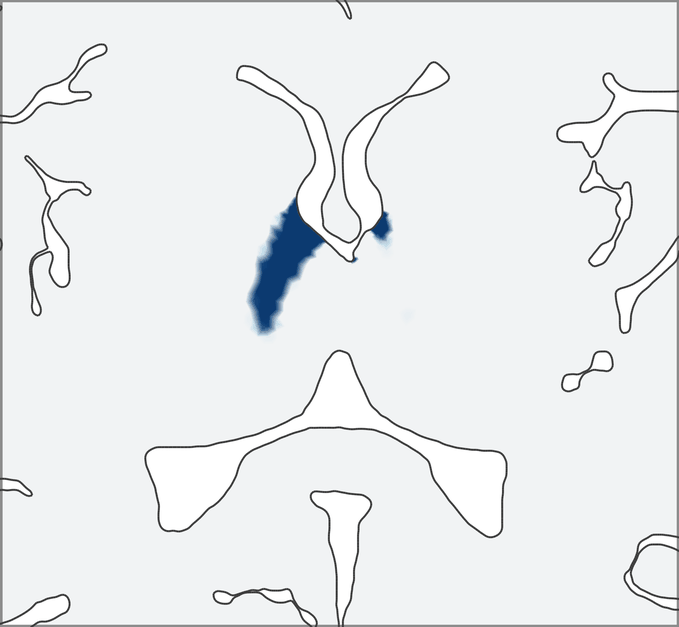} & \mapa{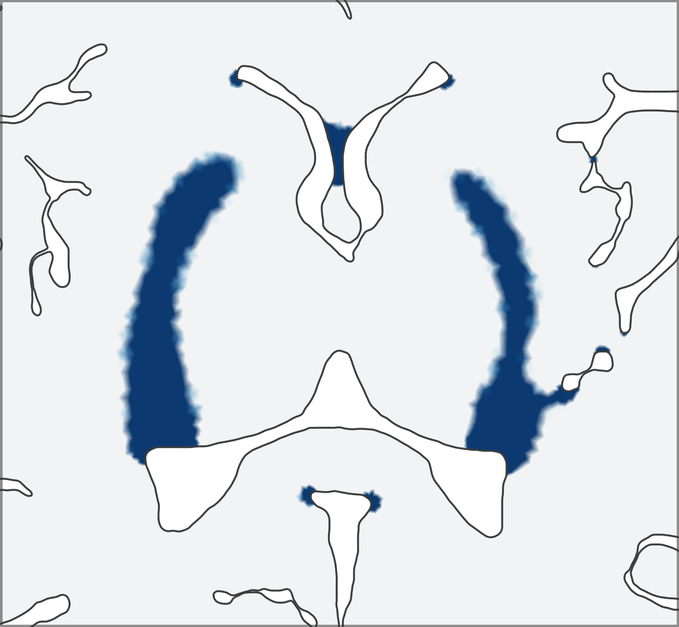} & \barra{barra_s_zoom} \\
\end{tabular}}
\caption{Optimal controls obtained from the four initial controls, with a zoom on the central region of the domain.}
\label{fig:arranques}
\end{figure}

Although the four initial controls are very different (see Figure \ref{fig:iniciales}), the four optimal controls are visually indistinguishable, as shown in Figure \ref{fig:arranques}. Table \ref{tab:arranques} confirms this observation: the values of $J^*$ differ by less than $10^{-7}$.

Moreover, Figure \ref{fig:arr_convergencia} shows that the histories of the functional from the four initial controls reach the same value, and that the four solutions distribute the two therapies in the same way over time.\\

Although $\mathcal J_{h,\Delta t}$ is not convex, the results indicate that, for this configuration, the algorithm converges to the same solution regardless of the initial control.

\subsection{Experiment 2: influence of the cost at the final time and the integral constrainted for the control $\ControlC$}\label{subsec:num-exp4}

\begin{figure}[!htbp]
\centering
\setlength{\tabcolsep}{1pt}
\resizebox{\textwidth}{!}{%
\begin{tabular}{ccccccc}
& {\footnotesize $\ControlC^*$, $t=0.8$} & {\footnotesize $\ControlC^*$, $t=1.6$} & & {\footnotesize $\ControlS^*$, $t=0.8$} & {\footnotesize $\ControlS^*$, $t=1.6$} & \\
\etiqz{$c_{\max}=0.09$, $l_j=1$} & \mapa{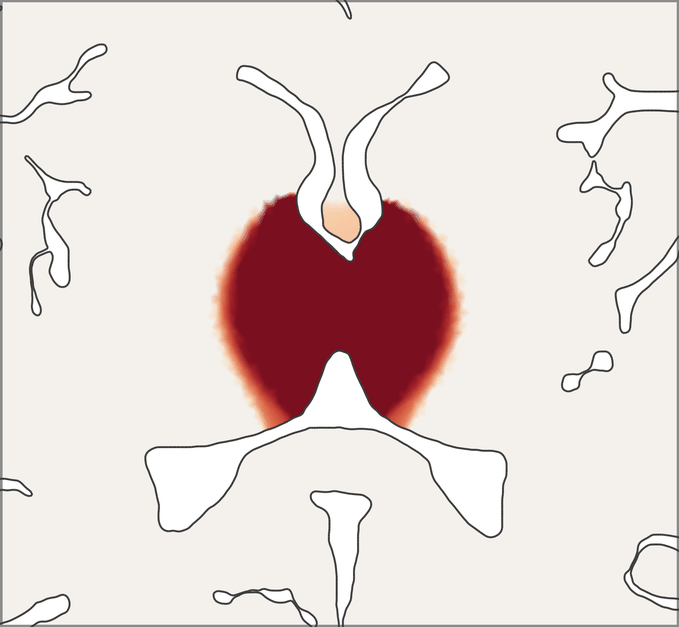} & \mapa{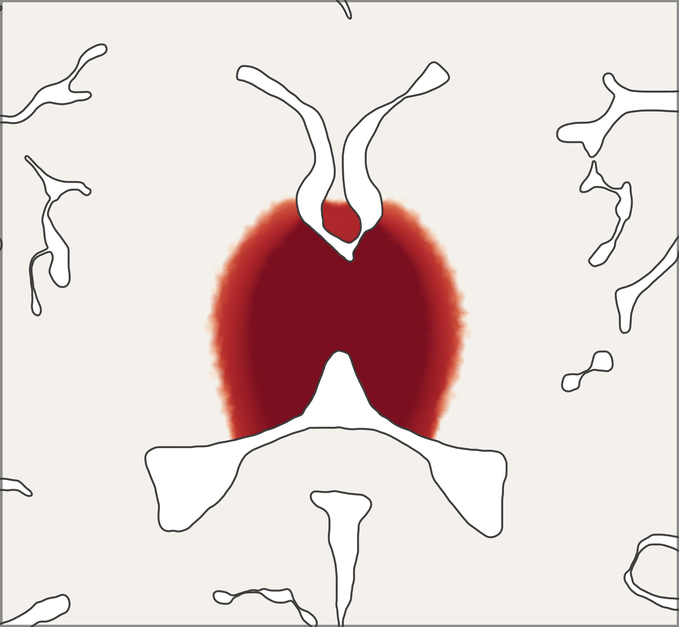} & \barra{barra_c_zoom} & \mapa{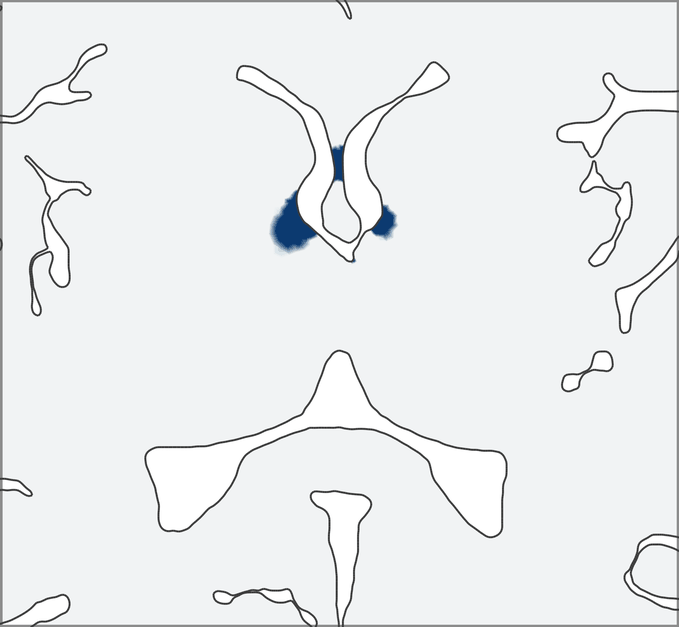} & \mapa{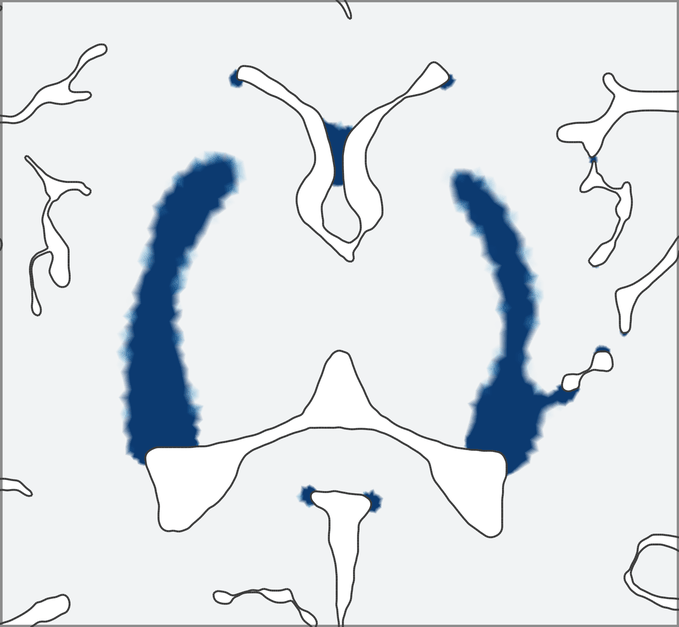} & \barra{barra_s_zoom} \\
\etiqz{$c_{\max}=0.09$, $l_j=0$} & \mapa{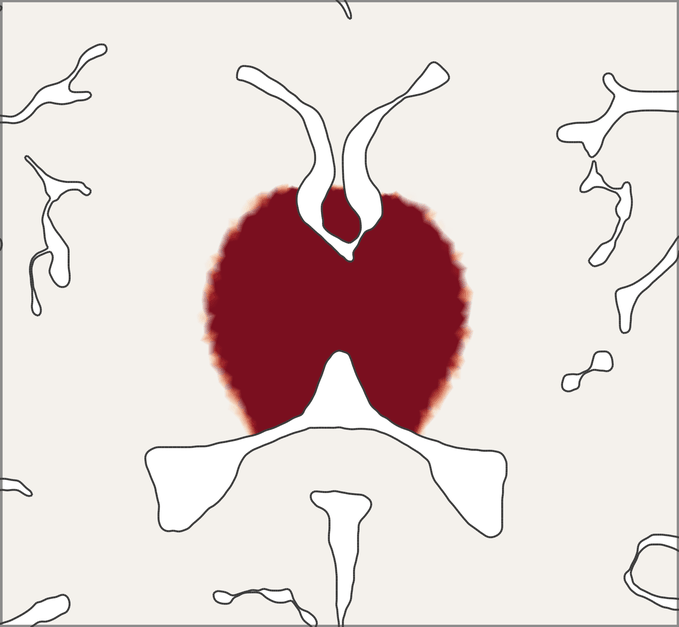} & \mapa{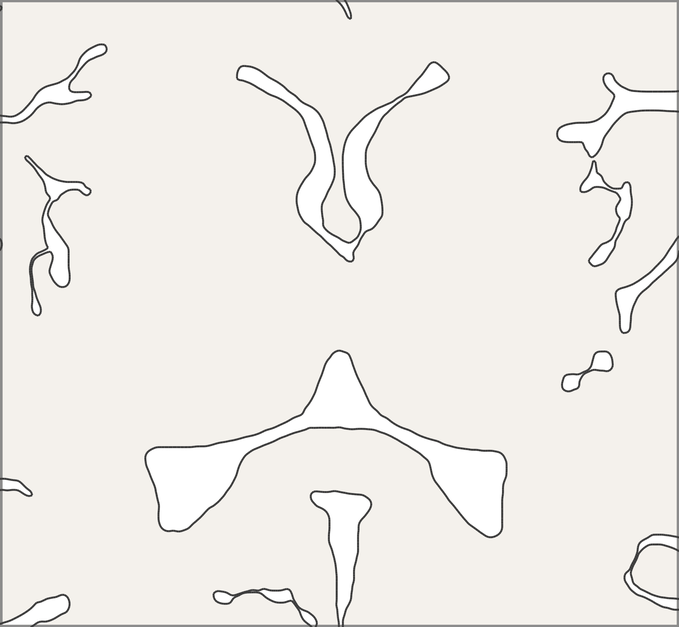} & \barra{barra_c_zoom} & \mapa{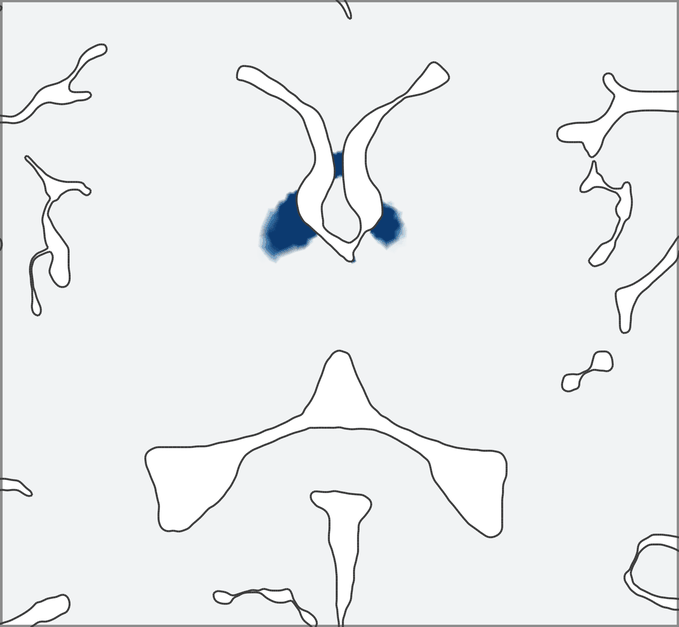} & \mapa{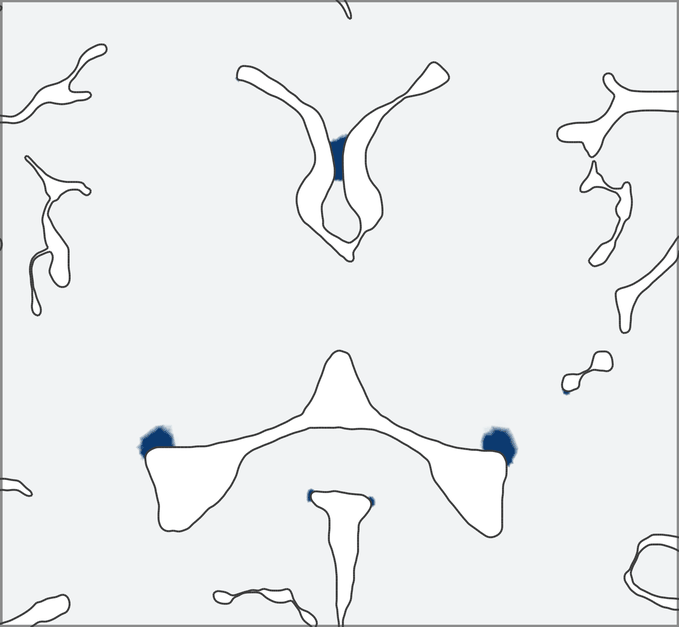} & \barra{barra_s_zoom} \\
\etiqz{$c_{\max}=0.03$, $l_j=1$} & \mapa{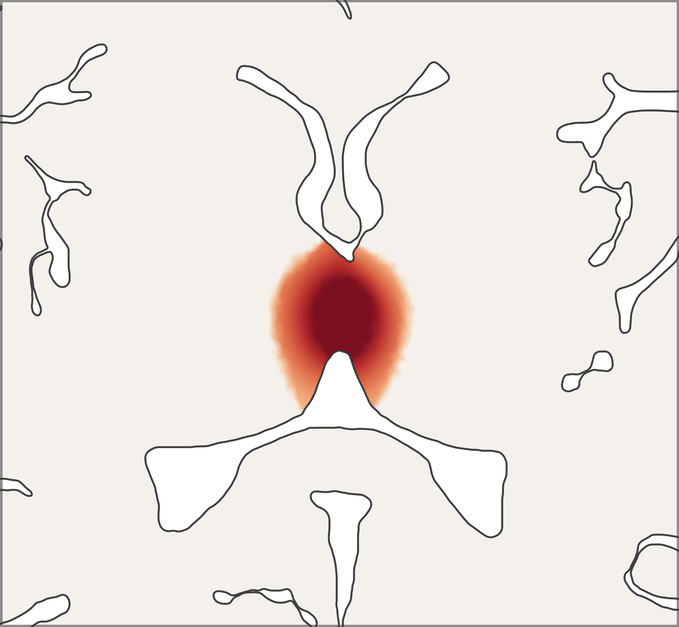} & \mapa{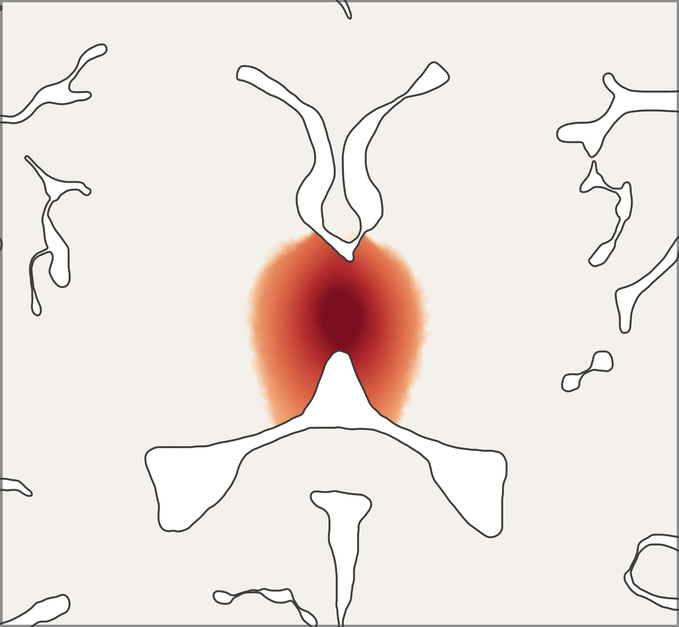} & \barra{barra_c_zoom} & \mapa{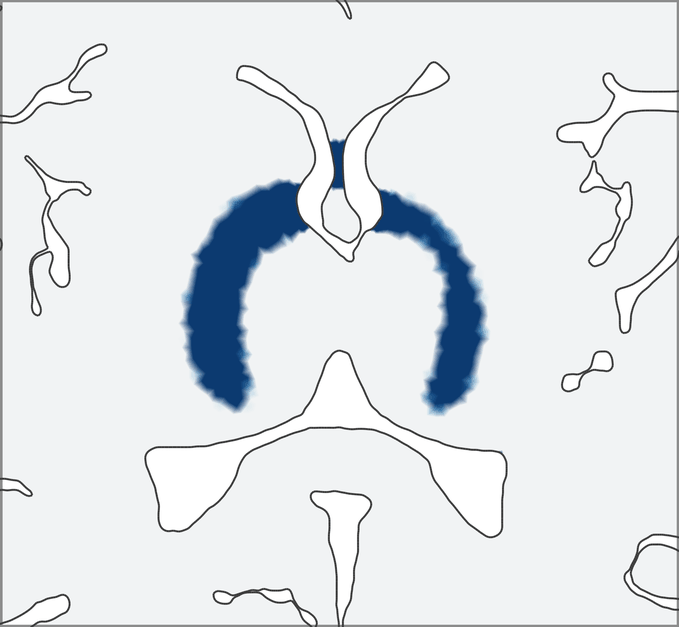} & \mapa{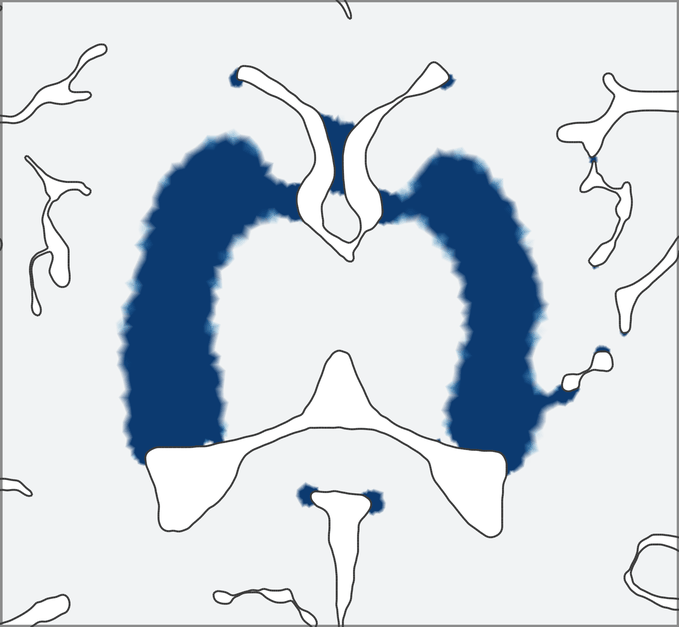} & \barra{barra_s_zoom} \\
\etiqz{$c_{\max}=0.03$, $l_j=0$} & \mapa{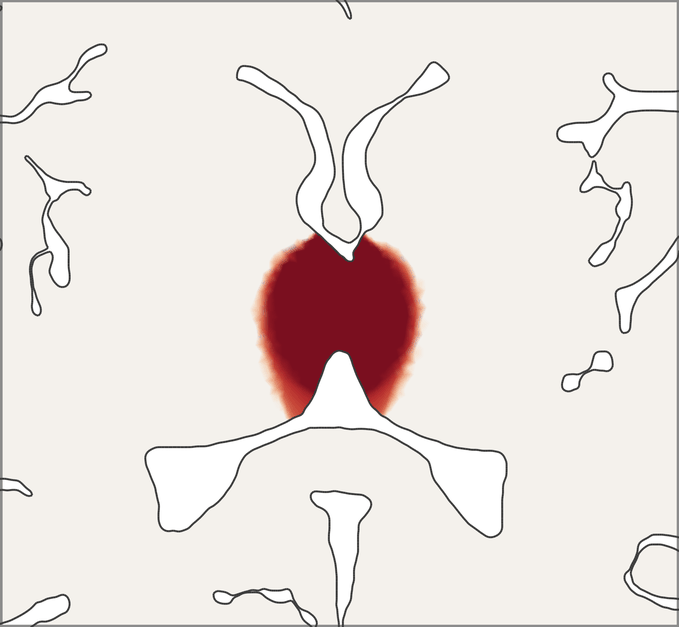} & \mapa{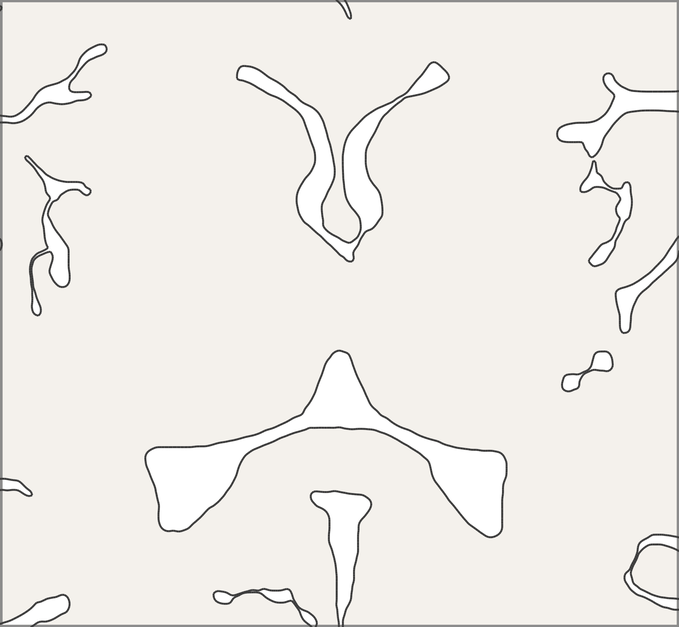} & \barra{barra_c_zoom} & \mapa{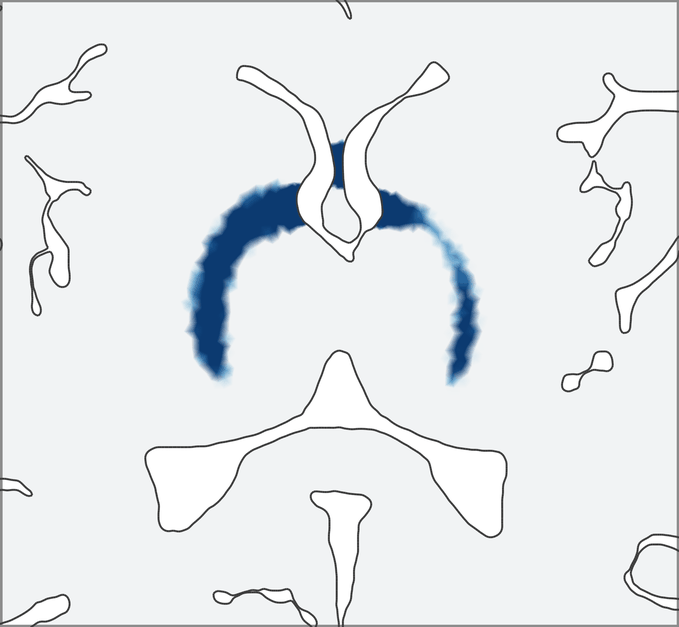} & \mapa{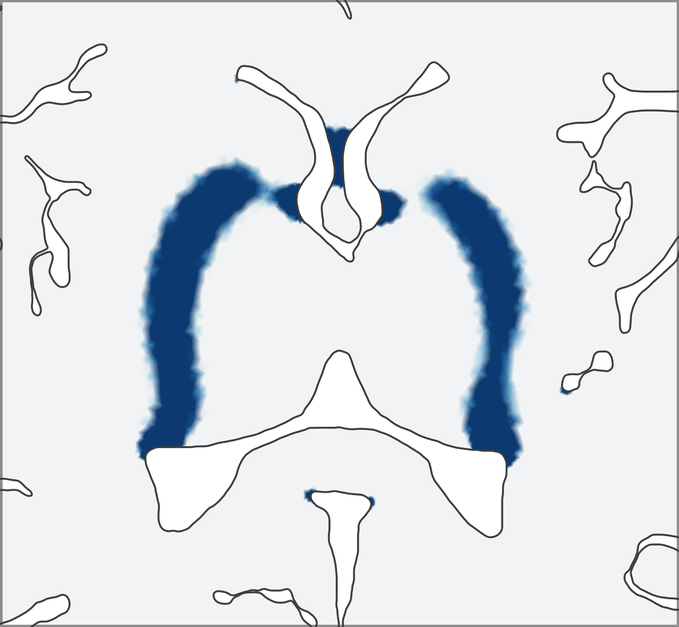} & \barra{barra_s_zoom} \\
\end{tabular}}
\caption{Optimal controls of the four configurations, with a zoom on the central region of the domain.}
\label{fig:terminales_mapas}
\end{figure}

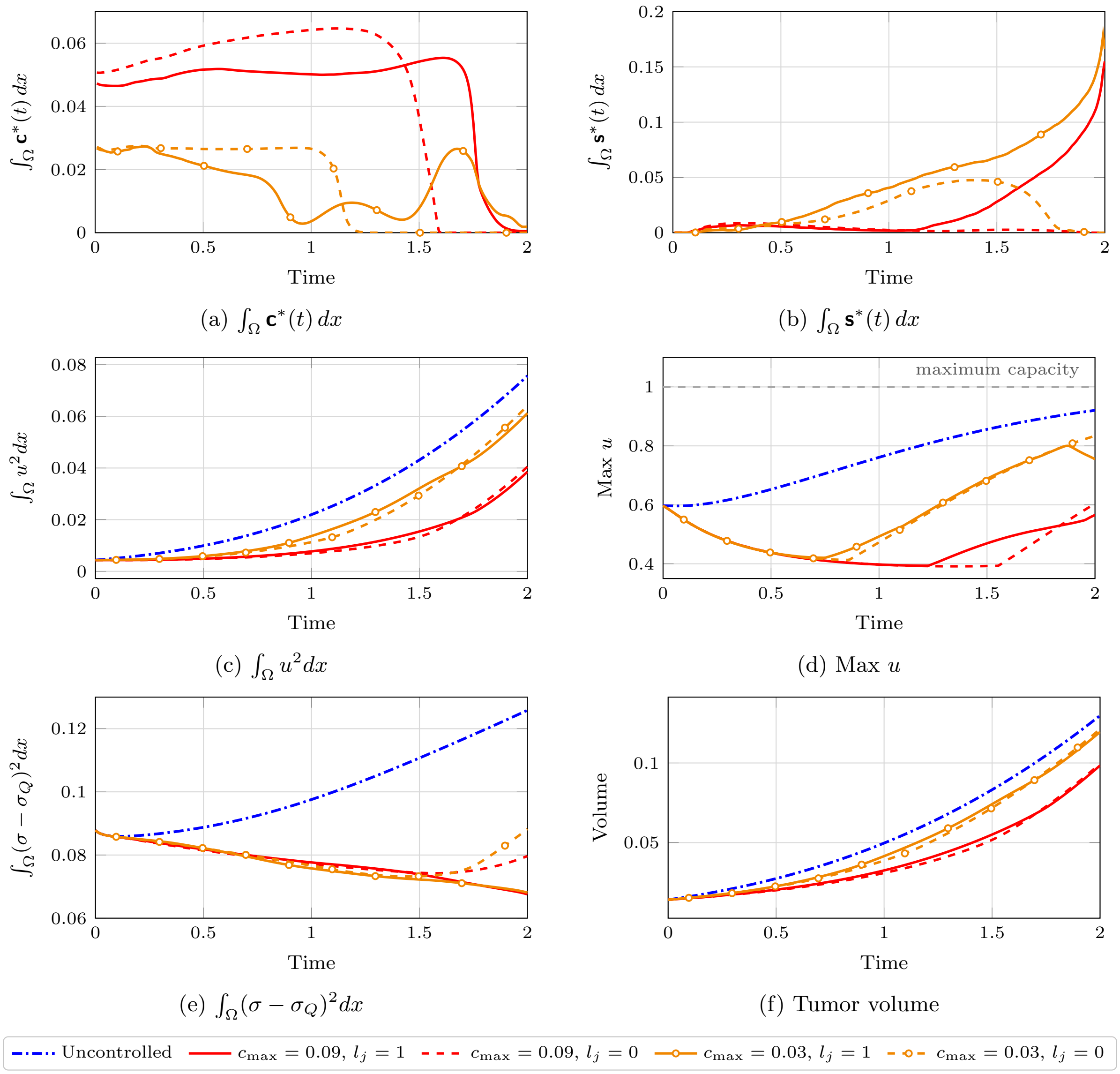
\begin{figure}[!htbp]
\centering
\begin{subfigure}[b]{0.49\textwidth}\centering
\begin{tikzpicture}\begin{axis}[simu, ylabel={$\int_\Omega\ControlC^*(t)\,dx$}, ymin=0, ymax=0.07]
\addplot[curvaAltoL1] table[x=t,y=intc]{figuras/datos/perfil_3300.dat};
\addplot[curvaAltoL0] table[x=t,y=intc]{figuras/datos/perfil_4400.dat};
\addplot[curvaBajoL1] table[x=t,y=intc]{figuras/datos/perfil_3500.dat};
\addplot[curvaBajoL0] table[x=t,y=intc]{figuras/datos/perfil_4500.dat};
\end{axis}\end{tikzpicture}
\caption{$\int_\Omega\ControlC^*(t)\,dx$}\label{fig:ter_perfilc}
\end{subfigure}\hfill
\begin{subfigure}[b]{0.49\textwidth}\centering
\begin{tikzpicture}\begin{axis}[simu, ylabel={$\int_\Omega\ControlS^*(t)\,dx$}, ymin=0, ymax=0.2]
\addplot[curvaAltoL1] table[x=t,y=ints]{figuras/datos/perfil_3300.dat};
\addplot[curvaAltoL0] table[x=t,y=ints]{figuras/datos/perfil_4400.dat};
\addplot[curvaBajoL1] table[x=t,y=ints]{figuras/datos/perfil_3500.dat};
\addplot[curvaBajoL0] table[x=t,y=ints]{figuras/datos/perfil_4500.dat};
\end{axis}\end{tikzpicture}
\caption{$\int_\Omega\ControlS^*(t)\,dx$}\label{fig:ter_perfils}
\end{subfigure}\\[2mm]
\begin{subfigure}[b]{0.49\textwidth}\centering
\begin{tikzpicture}\begin{axis}[simu, ylabel={$\int_\Omega u^2dx$}, legend to name=legTerminales, legend columns=5, legend style={/tikz/every even column/.append style={column sep=4pt}}]
\addplot[curvaSC] table[x=t,y=intu2]{figuras/datos/estados_sc.dat};\addlegendentry{Uncontrolled}
\addplot[curvaAltoL1] table[x=t,y=intu2]{figuras/datos/estados_3300.dat};\addlegendentry{$c_{\max}=0.09$, $l_j=1$}
\addplot[curvaAltoL0] table[x=t,y=intu2]{figuras/datos/estados_4400.dat};\addlegendentry{$c_{\max}=0.09$, $l_j=0$}
\addplot[curvaBajoL1] table[x=t,y=intu2]{figuras/datos/estados_3500.dat};\addlegendentry{$c_{\max}=0.03$, $l_j=1$}
\addplot[curvaBajoL0] table[x=t,y=intu2]{figuras/datos/estados_4500.dat};\addlegendentry{$c_{\max}=0.03$, $l_j=0$}
\end{axis}\end{tikzpicture}
\caption{$\int_\Omega u^2dx$}\label{fig:ter_intu}
\end{subfigure}\hfill
\begin{subfigure}[b]{0.49\textwidth}\centering
\begin{tikzpicture}\begin{axis}[simu, ylabel={Max $u$}, ymin=0.35, ymax=1.1, ytick={0.4,0.6,0.8,1}]
\addplot[curvaSC] table[x=t,y=maxu]{figuras/datos/estados_sc.dat};
\addplot[curvaAltoL1] table[x=t,y=maxu]{figuras/datos/estados_3300.dat};
\addplot[curvaAltoL0] table[x=t,y=maxu]{figuras/datos/estados_4400.dat};
\addplot[curvaBajoL1] table[x=t,y=maxu]{figuras/datos/estados_3500.dat};
\addplot[curvaBajoL0] table[x=t,y=maxu]{figuras/datos/estados_4500.dat};
\addplot[curvaRef, forget plot] coordinates {(0,1) (2,1)};
\node[anchor=south east, text=gray!70!black, font=\scriptsize] at (axis cs:1.97,1) {maximum capacity};
\end{axis}\end{tikzpicture}
\caption{Max $u$}\label{fig:ter_maxu}
\end{subfigure}\\[2mm]
\begin{subfigure}[b]{0.49\textwidth}\centering
\begin{tikzpicture}\begin{axis}[simu, ylabel={$\int_\Omega(\sigma-\sigma_Q)^2dx$}, ymin=0.06, ymax=0.13]
\addplot[curvaSC] table[x=t,y=ints2]{figuras/datos/estados_sc.dat};
\addplot[curvaAltoL1] table[x=t,y=ints2]{figuras/datos/estados_3300.dat};
\addplot[curvaAltoL0] table[x=t,y=ints2]{figuras/datos/estados_4400.dat};
\addplot[curvaBajoL1] table[x=t,y=ints2]{figuras/datos/estados_3500.dat};
\addplot[curvaBajoL0] table[x=t,y=ints2]{figuras/datos/estados_4500.dat};
\end{axis}\end{tikzpicture}
\caption{$\int_\Omega(\sigma-\sigma_Q)^2dx$}\label{fig:ter_ints}
\end{subfigure}\hfill
\begin{subfigure}[b]{0.49\textwidth}\centering
\begin{tikzpicture}\begin{axis}[simu, ylabel={Volume}]
\addplot[curvaSC] table[x=t,y=vol]{figuras/datos/estados_sc.dat};
\addplot[curvaAltoL1] table[x=t,y=vol]{figuras/datos/estados_3300.dat};
\addplot[curvaAltoL0] table[x=t,y=vol]{figuras/datos/estados_4400.dat};
\addplot[curvaBajoL1] table[x=t,y=vol]{figuras/datos/estados_3500.dat};
\addplot[curvaBajoL0] table[x=t,y=vol]{figuras/datos/estados_4500.dat};
\end{axis}\end{tikzpicture}
\caption{Tumor volume}\label{fig:ter_vol}
\end{subfigure}\\[2mm]
\pgfplotslegendfromname{legTerminales}
\caption{Distribution in time of the optimal controls and evolution of the states for the four configurations, where $l_j=l_1=l_2$.}
\label{fig:terminales_datos}
\end{figure}

In this experiment, we analyze the influence of the cost functional at the final time $T$ and the integral constrainted for the control $\ControlC$. We take $k_3=k_4=0.1$, as in Experiment 1, and we solve the problem from the zero initial control for the four combinations of $c_{\max}\in\{0.09,0.03\}$ and $l_1=l_2=l_j\in\{1,0\}$, where the configuration with $c_{\max}=0.09$ and $l_j=1$ is the one of Experiment 1. Thus, for each value of $c_{\max}$, the two problems differ only in the terms of the cost functional at the final time. Figure \ref{fig:terminales_mapas} shows the optimal controls of the four configurations and Figures \ref{fig:ter_perfilc}--\ref{fig:ter_perfils} show their distribution over time. Essentially, when the cost functional does not consider the final time $T$, the therapies act earlier and they are switched off before the end: for $l_j=0$, $\ControlC^*$ vanishes after $t\approx1.59$ for $c_{\max}=0.09$ and after $t\approx1.27$ for $c_{\max}=0.03$, and $\ControlS^*$ vanishes after $t\approx1.95$ in both cases. On the contrary, for $l_j=1$, $\ControlC^*$ is used up to $t\approx1.9$ for $c_{\max}=0.09$ and up to the final time for $c_{\max}=0.03$, and $\ControlS^*$ reaches its largest values at the end of the time interval. Moreover, for $l_j=0$ the therapy $\ControlS$ is used much less: $\int_Q\ControlS^*dx\,dt$ is $0.0071$ for $c_{\max}=0.09$ and $0.0397$ for $c_{\max}=0.03$, while it is $0.0430$ and $0.0931$, respectively, for $l_j=1$.\\

\begin{figure}[!htbp]
\centering
\setlength{\tabcolsep}{1pt}
\resizebox{\textwidth}{!}{%
\begin{tabular}{ccccccc}
& {\footnotesize Uncontrolled} & {\footnotesize $c_{\max}=0.09$, $l_j=1$} & {\footnotesize $c_{\max}=0.09$, $l_j=0$} & {\footnotesize $c_{\max}=0.03$, $l_j=1$} & {\footnotesize $c_{\max}=0.03$, $l_j=0$} & \\
\etiq{$u(T)$} & \mapa{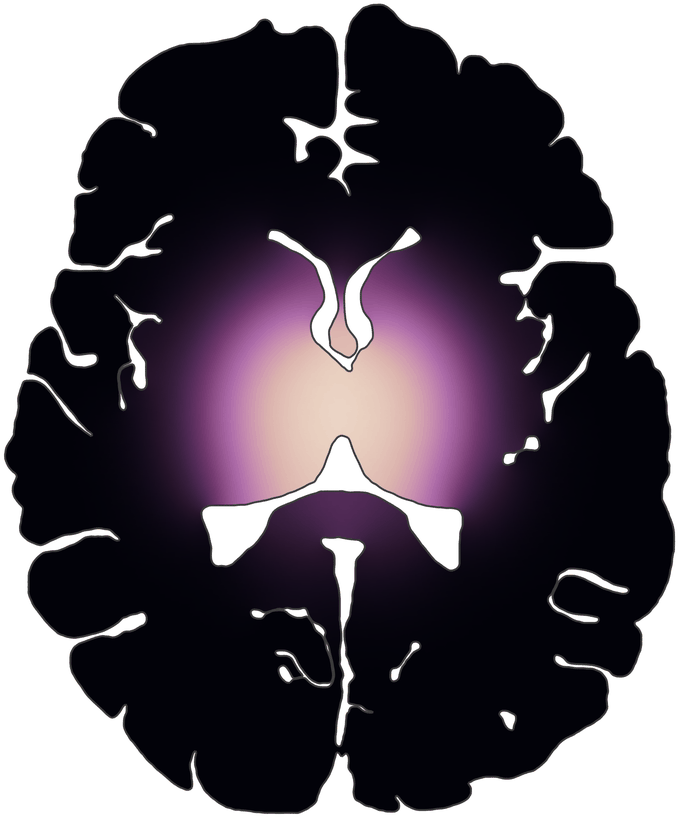} & \mapa{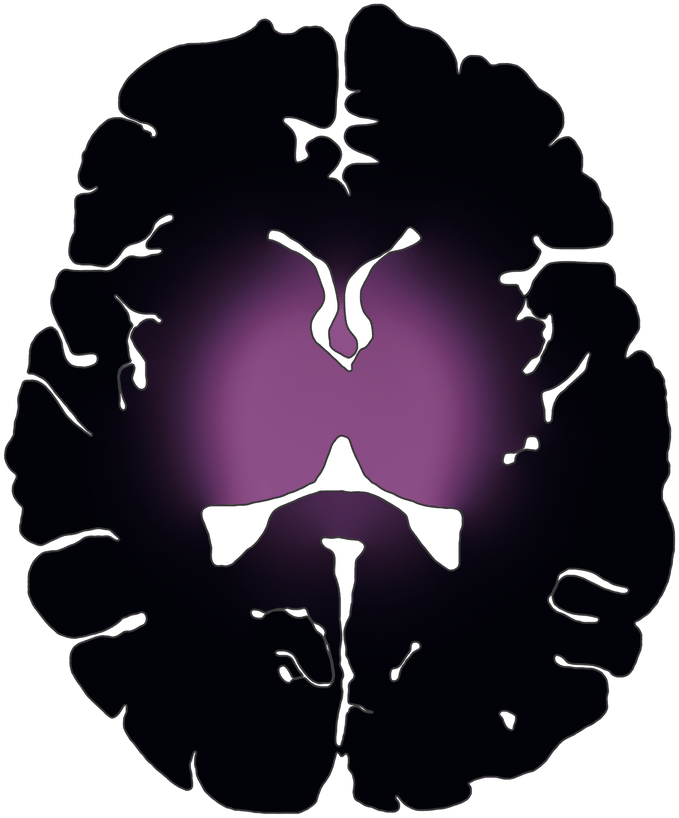} & \mapa{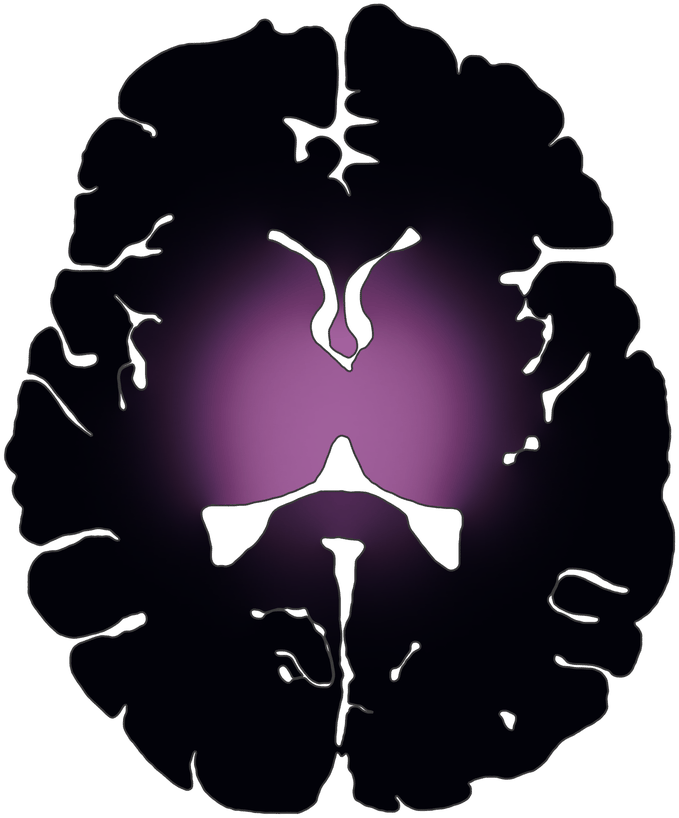} & \mapa{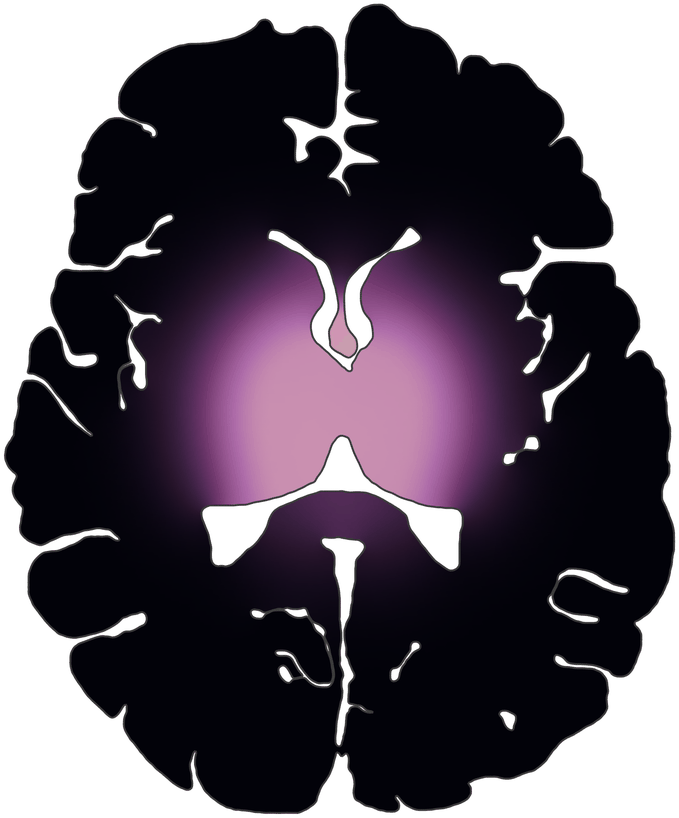} & \mapa{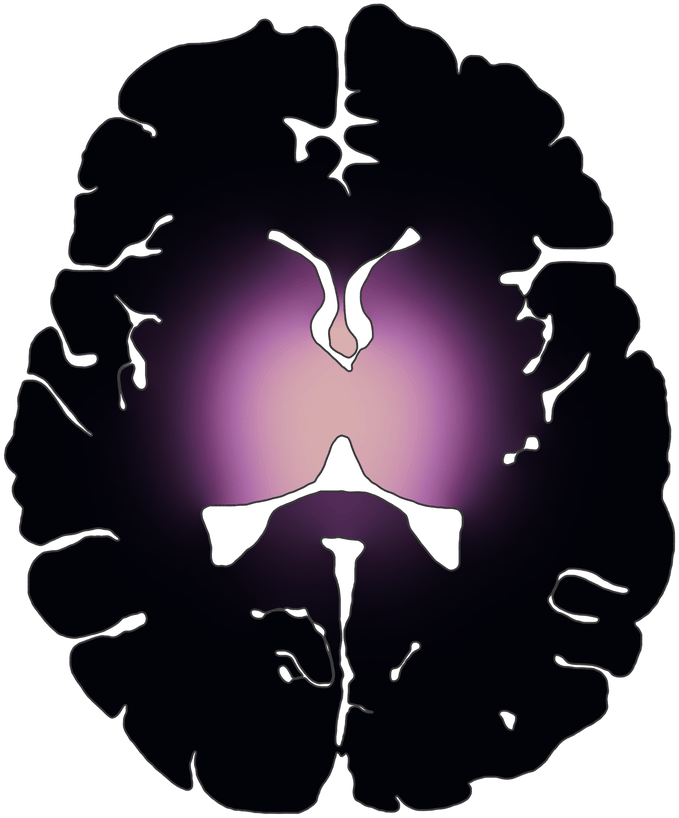} & \barra{barra_u_full} \\
\etiq{$\sigma(T)$} & \mapa{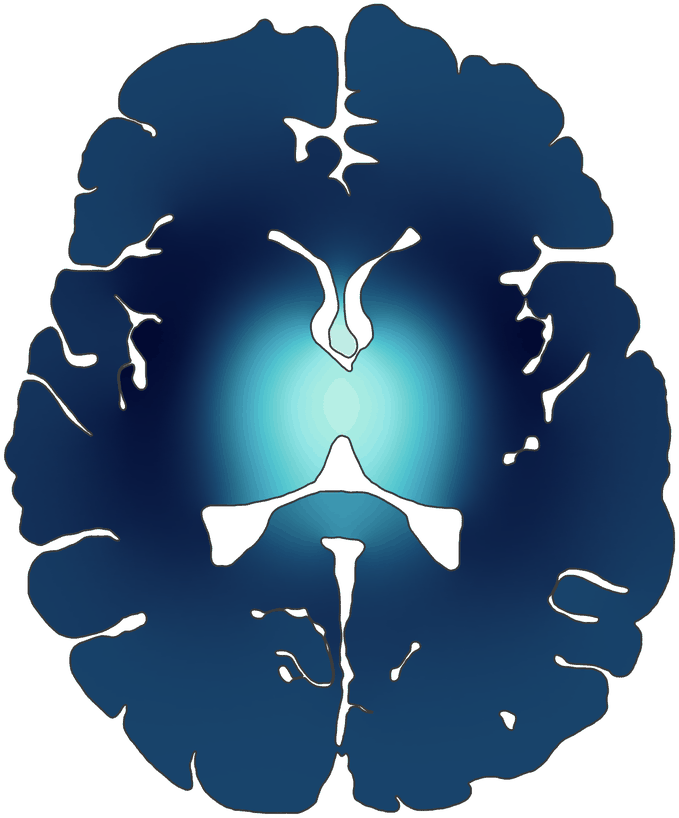} & \mapa{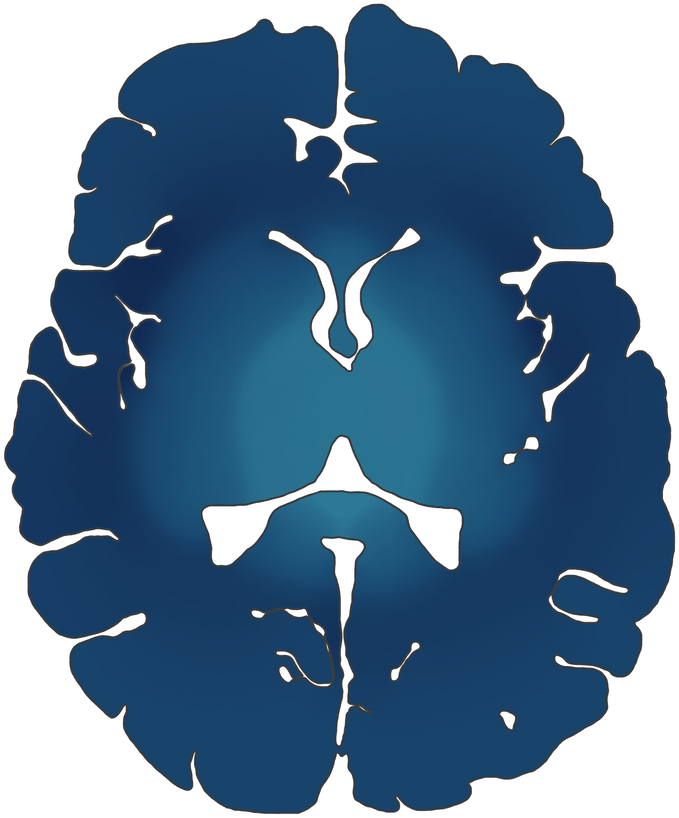} & \mapa{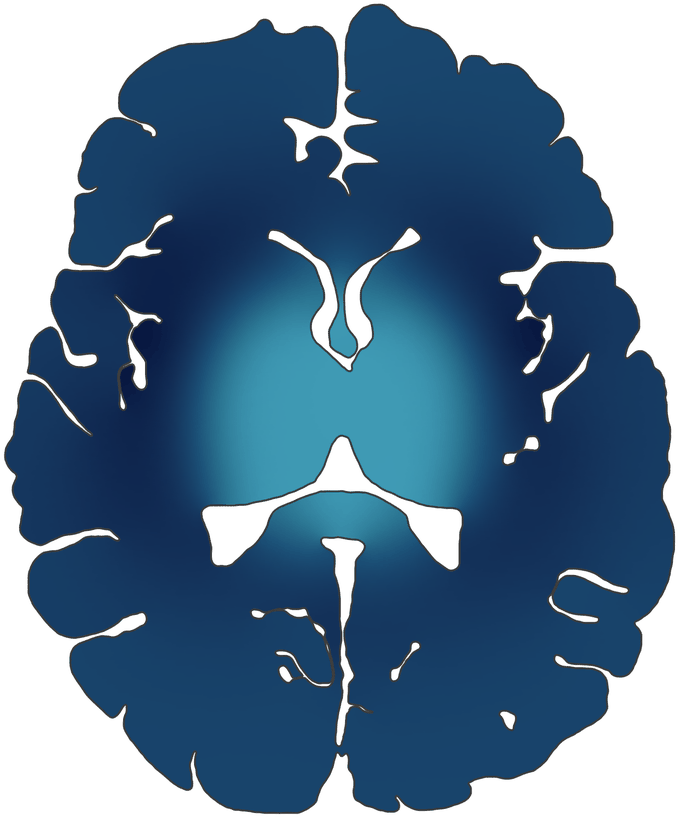} & \mapa{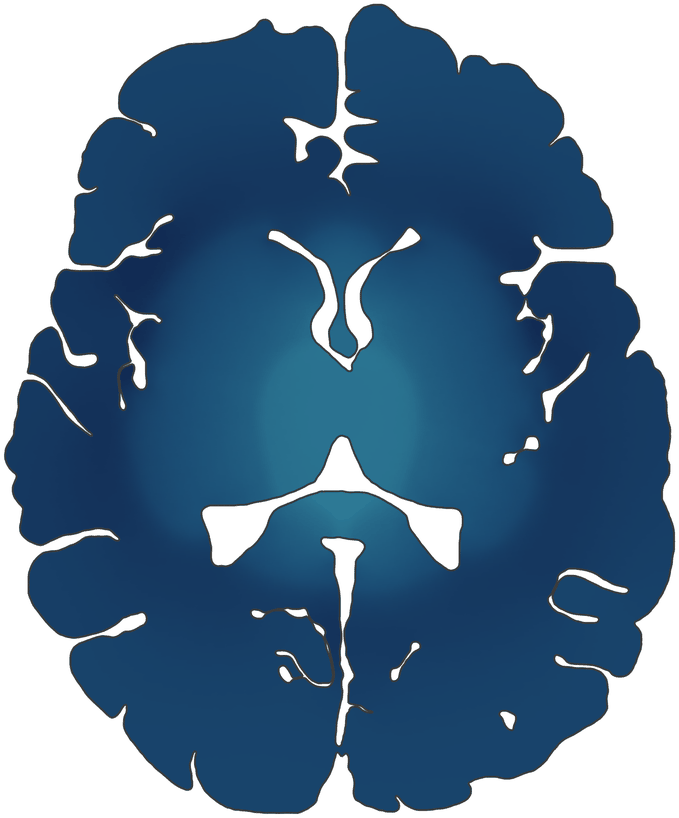} & \mapa{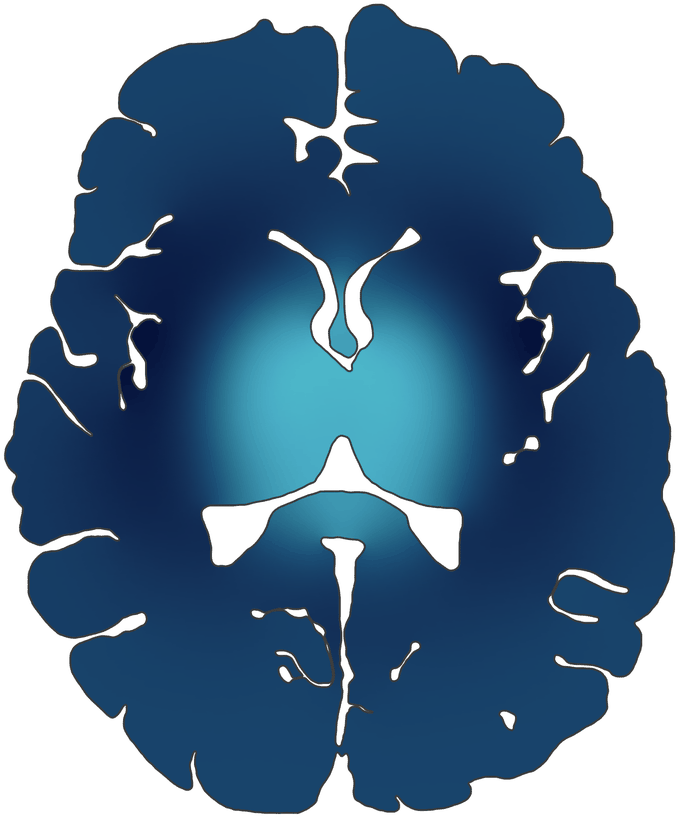} & \barra{barra_sigma_full} \\
\end{tabular}}
\caption{Tumor density and oxygen concentration at the final time $t=T$.}
\label{fig:final}
\end{figure}

Figures \ref{fig:ter_intu}--\ref{fig:ter_vol} and Table \ref{tab:terminales} show the consequence of this behavior. For both values of $c_{\max}$, the tumor is smaller for $l_j=0$ than for $l_j=1$ up to $t\approx1.7$, but once the therapies are switched off, it grows faster and the oxygen accumulates over it, so that at $t=T$ all the quantities of Table \ref{tab:terminales} are larger for $l_j=0$. This effect is clearer in the oxygen, since at $t=T$, $\int_\Omega(\sigma-\sigma_Q)^2dx$ is $0.080$ and $0.088$ for $l_j=0$, while it is $0.068$ for $l_j=1$ in both cases, and the maximum of $\sigma$ is $1.15$ and $1.31$ for $l_j=0$, compared with $1.02$ and $1.03$ for $l_j=1$ (see also Figure \ref{fig:final}). This is consistent with the fact that, for $l_j=0$, the cost functional does not penalize the final state, since the integral on $Q$ of the cost functional is smaller for $l_j=0$ than for $l_j=1$ ($0.0996$ versus $0.1025$ for $c_{\max}=0.09$, and $0.1054$ versus $0.1093$ for $c_{\max}=0.03$), but the final state is worse. This agrees with the behavior observed in \cite{ForeroOxytaxis} for the model with oxytaxis.

\begin{table}[!htbp]
\centering
\begin{tabular}{ccccccc}
\hline
$c_{\max}$ & $l_j$ & \textbf{Volume} & $\max u$ & $\int_\Omega u^2dx$ & $\int_\Omega(\sigma-\sigma_Q)^2dx$ & $\max\sigma$ \\ \hline
\multicolumn{2}{c}{Uncontrolled} & $0.1298$ & $0.9206$ & $0.0757$ & $0.1258$ & $1.9793$ \\
$0.09$ & $1$ & $0.0984$ & $0.5653$ & $0.0385$ & $0.0676$ & $1.0212$ \\
$0.09$ & $0$ & $0.0995$ & $0.6041$ & $0.0405$ & $0.0797$ & $1.1457$ \\
$0.03$ & $1$ & $0.1195$ & $0.7547$ & $0.0612$ & $0.0681$ & $1.0256$ \\
$0.03$ & $0$ & $0.1212$ & $0.8339$ & $0.0641$ & $0.0882$ & $1.3067$ \\ \hline
\end{tabular}
\caption{Values of the states at the final time $t=T$.}
\label{tab:terminales}
\end{table}

\medskip
\noindent
{\footnotesize
\textbf{Acknowledgements. }The first author was supported by the Vicerrector\'ia Acad\'emica of the Universidad Industrial de Santander. Second author thanks Grant I+D+I PID2023-149182NB-I00 funded by MICIU/AEI/10.13039/501100011033 and ERDF/EU and IMUS-Maria de Maeztu grant CEX2024-001517-M - Apoyo a Unidades de Excelencia María de Maeztu, funded by MICIU/AEI/ 10.13039/501100011033.  The third author was supported by the Vicerrector\'ia de Investigaci\'on y Extensi\'on of the Universidad Industrial de Santander, Proyecto 4838: ``Modelado matematico del crecimiento de tumores cerebrales, via el control parametrico y optimizacion de formas de sistemas parabólicos". 
}

\FloatBarrier

\end{document}